\documentclass[11pt,reqno]{amsart}
\usepackage{amsmath,amssymb}
\usepackage{iftex}
\usepackage{tabularray}
\usepackage{subcaption}
\usepackage{amsthm,amsmath,amssymb,amsfonts}
\usepackage{txfonts}
\usepackage{booktabs}
\usepackage{float}
\usepackage{graphicx}
\usepackage{graphics}
\usepackage{bm}
\usepackage{mathtools,array,needspace,placeins}
\usepackage[colorlinks=true,allcolors=blue]{hyperref}
\usepackage{url}
\usepackage{enumitem}

\newcommand{\R}{\mathbb{R}}

\newcommand{\bE}{\mathbb{E}}
\newcommand{\bP}{\mathbb{P}}

\renewcommand{\le}{\leqslant}
\renewcommand{\ge}{\geqslant}

\newcommand{\cvp}{\stackrel{\bP}{\rightarrow}}
\newcommand{\cvd}{\stackrel{d}{\rightarrow}}

\usepackage{color}

\usepackage{comment}
\DeclareMathOperator{\Var}{Var}
\DeclareMathOperator{\Cov}{Cov}

\theoremstyle{definition}\newtheorem{problem}{Problem}[section]
\theoremstyle{definition}
\theoremstyle{remark}\newtheorem{assumption}{Assumption}

\theoremstyle{remark}\newtheorem{remark}[problem]{Remark}
\theoremstyle{definition}
\theoremstyle{plain}\newtheorem{theorem}[problem]{Theorem}
\theoremstyle{plain}
\theoremstyle{plain}\newtheorem{lemma}[problem]{Lemma}
\theoremstyle{plain}\newtheorem{proposition}[problem]{Proposition}
\theoremstyle{plain}\newtheorem{corollary}[problem]{Corollary}
\theoremstyle{plain}
\theoremstyle{remark}
\theoremstyle{remark}\newtheorem{mainremark}{Remark}[section]

\allowdisplaybreaks
\numberwithin{equation}{section}
\newcommand{\Pp}{\bP}
\newcommand{\E}{\bE}
\DeclareMathOperator{\TraceOp}{tr}
\DeclareMathOperator{\diag}{diag}
\DeclareMathOperator{\supp}{supp}
\DeclareMathOperator{\sign}{sign}
\DeclareMathOperator{\soft}{soft}
\DeclareMathOperator{\col}{col}
\newcommand{\op}{\mathrm{op}}
\newcommand{\F}{\mathrm{F}}
\newcommand{\Exp}{\operatorname{Exp}}
\newcommand{\Unif}{\operatorname{Unif}}
\newcommand{\TV}{d_{\mathrm{TV}}}
\newcommand{\dto}{\cvd}
\newcommand{\pto}{\cvp}
\newcommand{\ind}{\mathbf 1}
\newcommand{\dd}{\mathrm{d}}
\newcommand{\cG}{\mathcal G}
\newcommand{\cH}{\mathcal H}

\newcommand{\cR}{\mathcal R}
\newcommand{\eps}{\varepsilon}
\newcommand{\oP}{o_{\Pp}}
\newcommand{\BL}{\mathrm{BL}}
\newcommand{\cF}{\mathcal F}

\newcommand{\dist}{\operatorname{dist}}
\newcommand{\AppendixSentence}{Appendices~\ref{sec:gap-proof}--\ref{app:active-only} contain the remaining proofs.}
\makeatletter
\renewcommand*{\toclevel@paragraph}{3}
\renewcommand{\paragraph}{\@startsection{paragraph}{4}%
  \z@\z@{-\fontdimen2\font}{\normalfont\itshape}}
\makeatother
\AddToHook{env/table/begin}{\small\centering}
\hypersetup{pdftitle={Poisson geometry of selective inference in proportional dimensions},
 pdfauthor={Hirofumi Ota},pdfkeywords={Selective inference, Lasso, confidence interval length, Marchenko-Pastur law, Poisson point process, proportional asymptotics},bookmarksnumbered=true}
\title[Poisson geometry of selective inference]{Poisson geometry of selective inference in~proportional~dimensions}
\author[H. Ota]{Hirofumi Ota}
\address[H. Ota]{Komaba Institute for Science, Graduate School of Arts and Sciences, The University of Tokyo.}
\email{hirofumi-ota@g.ecc.u-tokyo.ac.jp}
\begin{document}
\begin{abstract}
In Gaussian linear regression models, we study confidence intervals
for projection coefficients after Lasso selection as the dimension
\(p\) grows proportionally to the sample size \(n\).

We represent individual truncation intervals as slices of a common
selection region of fixed dimension. For Gaussian designs, this region,
centered at the least-squares estimates and rescaled, converges in
distribution to the cell containing the origin in an isotropic Poisson
hyperplane tessellation. To determine its scale,
we prove a Marchenko--Pastur law of independent interest that holds
uniformly over all nonempty subsets of the design columns.

For a typical target, the conditional law of the least-squares estimate
becomes nearly uniform on a shrinking interval. The ratio of equal-tailed
to unadjusted interval length is then of order \(\sqrt n\).

Although each interval has exact conditional coverage, shared boundaries
induce dependence across targets. The fraction of targets covered in
one sample has a nondegenerate limiting law depending only on the
confidence level. Yet near uniformity allows us to estimate this
fraction consistently from the relative positions of the estimates
within their truncation intervals.

Given only the design, active set and target index, exact coverage for
every regression vector precludes a length ratio of \(\oP(\sqrt n)\).
With known noise variance, we attain at least nominal coverage under
the same conditioning with finite expected length at every sample size.
Under our normalization, this expectation is \(O(\log n)\) for
\(p/n\to\kappa\in(0,1)\).
\end{abstract}
\maketitle
\section{Introduction}
\label{sec:intro}

\subsection{The inferential problem}
\label{sec:overview}
In Gaussian linear regression, suppose we use the same data to select
covariates with the Lasso~\cite{Tib96} and to fit the selected model
by least squares. The targets of inference are the coefficients of the
projection of the mean response onto the span of the selected covariates.

Lee et~al.~\cite{LSST16} condition on the design, active set and signs,
fixing for each target the component of the response orthogonal to
its least-squares weight vector. Inverting the resulting Gaussian law
of the estimate, truncated to the interval compatible with selection,
gives an equal-tailed interval with exact conditional coverage.

For almost every design, this interval has infinite expected length
given any nonempty active set and sign pattern selected with positive
probability \cite{KL21}. Since rare, extremely long intervals could
account for an infinite mean, we study fixed quantiles of length for
a variable drawn uniformly from the active set.

When intervals are reported for all selected variables, the expected
proportion covering their targets equals the nominal level given the
design and a nonempty active set. We study this proportion under a
Gaussian design as the sample size \(n\) and dimension \(p\) grow with
\(p/n\to\kappa\in(0,\infty)\) (Assumption~\ref{ass:proportional}).
We show that the realized proportion does not concentrate at the
nominal level as the active set grows, yet can be estimated
consistently from the same data.

\subsection{Contributions}
\label{sec:contributions}
Our main result is that the centered and rescaled Lasso selection
region converges in distribution to the cell containing the origin in
a stationary isotropic Poisson hyperplane tessellation
(Theorem~\ref{thm:cell}). For a fixed number of variables drawn
uniformly without replacement from the active set, the region consists
of the least-squares estimates compatible with the observed active
set and signs, with the orthogonal component of the response held fixed.
We center at the observed estimates and scale by \(\sqrt n\).
Each truncation interval is a slice of the region, so the same random
cell determines the joint limit of the endpoint distances.

\begin{itemize}
\item \emph{Interval length.}
For one target, the distances from the estimate to the two truncation
endpoints, scaled by \(\sqrt n\), have independent exponential limits.
On the shrinking interval the conditional density becomes nearly
uniform and changes little under bounded shifts in the mean.
Inverting the conditional distribution gives an equal-tailed interval
whose length divided by \(\sqrt n\) has an explicit limiting law
with infinite mean (Theorem~\ref{thm:ci-length}).

\item \emph{Variation and estimation of the proportion covered.}
Shared boundaries induce dependence across targets. The proportion
covered in one sample has a nondegenerate limiting law depending only
on the confidence level. The same near uniformity that makes the
intervals long lets us estimate this proportion from the relative
positions of the estimates within their truncation intervals, with
vanishing mean absolute error (Corollary~\ref{cor:coverage-fraction}).

\item \emph{Conditioning on signs.}
With the orthogonal component fixed, dropping sign conditioning can
enlarge the truncation set~\cite{LSST16,LDT21,LDT22}. Yet with probability
tending to one, the truncation sets and equal-tailed intervals remain
unchanged for all selected variables (Theorem~\ref{thm:signs}).
If we retain the signs and average over the orthogonal component,
even a coverage lower bound of \(1-\alpha\) for every regression vector
rules out length \(\oP(\sqrt n)\) (Theorem~\ref{thm:conservative}\textup{(a)}).

\item \emph{Exact and conservative conditional coverage.}
Given only the design, active set and target index, exact coverage for
every regression vector forces infinite expected length given the design
for \(n,p\ge2\) (Theorem~\ref{thm:active-only}\textup{(a)}). We determine and attain the largest proportional
reduction in equal-tailed length possible with probability tending to
one (Theorem~\ref{thm:sharp-length} and Corollary~\ref{cor:relative-length}).
Allowing excess coverage under the same conditioning permits finite
expected length at every sample size when the noise variance is known,
with unconditional expectation \(O(\log n)\) for \(0<\kappa<1\)
(Theorem~\ref{thm:active-only}\textup{(b)}).

\item \emph{Local and spectral estimates.}
The limiting empirical law of the Lasso coefficients does not resolve
the \(n^{-1}\) scale near zero. By deleting several columns at once, we
approximate the joint law of small active coefficients and their rates
of change as the least-squares estimates vary (Theorem~\ref{thm:local-limit}).
This yields a Poisson limit for the locations and orientations of
nearby hyperplanes (Theorem~\ref{thm:poisson}).
To determine the scale of the cell after selection, we prove a
Marchenko--Pastur law controlling diagonal entries of continuous
functions of the Gram matrix in mean square, uniformly over all
nonempty column sets (Theorem~\ref{thm:uniform}).
\end{itemize}

\subsection{Related work}
\label{sec:intro-related}
Selective inference conditions on the event determining the target
\cite{BY05,LP05,TT15,KKK22,FST14,TTLT16}. Proximity to a boundary
affects both interval location \cite{DOW25} and length. For a fixed
truncation set bounded on at least one side, upper quantiles of length
grow at least as fast as the reciprocal tail probability \cite{KL21}.
We study fixed quantiles of confidence interval length as the truncation
interval shrinks. Earlier work limits the rate of shrinkage under
non-Gaussian errors \cite{TT17} or assumes a positive lower bound on
the truncation width \cite{ZSE22}.

The false coverage-statement rate \cite{BY05} is the expected fraction
of reported intervals missing their targets. For debiased Lasso intervals
\cite{ZZ14,vdGBRD14,JM14}, the realized fraction concentrates across
all \(p\) full-model coefficients \cite{CMW23}. For selective intervals
with a cross-validated penalty, Harris and Breheny~\cite{HB25}
observe substantial variation across samples. Corollary~\ref{cor:coverage-fraction}
explains why such variation persists even at a fixed penalty and how
to estimate the proportion covered in each sample.

Dropping sign conditioning can leave intervals long \cite{LMT18},
whereas averaging over the orthogonal component may shorten them
\cite{KL21}. A similar dependence on the conditioning event
arises for the mean corresponding to the largest of several independent
Gaussian observations. By completeness, exact coverage given the selected
index forces infinite conditional expected length \cite{HT25}.
Even under conservative coverage the conditional probability of length exceeding
\(x\) is at least \(c/x\) for some \(c>0\) and all large \(x\)
\cite{QBSL26}. We obtain this bound for the Lasso given the design,
active set, target index and target sign, whereas dropping the sign
permits finite expected length under conservative coverage
(Theorem~\ref{thm:active-only}\textup{(b)}).

While Woody et~al.~\cite{WMS22} allocate tail probabilities to
minimize prior-averaged expected length, Corollary~\ref{cor:relative-length}
compares lengths on the same data and target without a prior.
Data carving and randomized selection \cite{FST14,TT18} can yield
deterministic length bounds \cite{KL24}, with Gaussian randomization
\cite{RY23,LDWR25} permitting exact pivots \cite{PFT24} or approximate
likelihoods \cite{PT23}. Simultaneous and hybrid intervals impose
different coverage requirements \cite{BBB13,BBN18,AKM24,McC24}.

Our local analysis complements empirical limits for the Lasso from
approximate message passing \cite{DMM09,BM11,BM12} and Gaussian
comparison \cite{TAH18,MM21,CMW23}, with extensions to
non-Gaussian designs \cite{HS23}. Hu and Lu~\cite{HL20} use column
deletion to derive a Poisson limit for the error count in box-relaxation
decoding. Locating the endpoints of a Lasso truncation interval also
requires the orientations of nearby hyperplanes.

\subsection{Organization}
\label{sec:intro-organization}
Section~\ref{sec:target} derives the Poisson limit for the Lasso
selection region and examines sign conditioning. Section~\ref{sec:inference}
studies coverage and attainable length, and Section~\ref{sec:techniques}
gives the spectral and local estimates. Section~\ref{sec:discussion} concludes.
\AppendixSentence

\subsection{Notation}
\label{sec:notation}
For a matrix \(M\), write \(\col(M)\) for its column space and
\(M_{\cdot j}\) for its \(j\)th column. For \(J=(j_1,\ldots,j_k)\), \(M_{\cdot J}\)
contains columns \(j_1,\ldots,j_k\) in that order, and \(M_{JJ}\)
is the submatrix with both rows and columns indexed by \(J\).

For \(A\subseteq[p]=\{1,\ldots,p\}\), \(X_A\) consists of the
columns \(X_j\) with \(j\in A\), in increasing order of their
original labels, and \(X_{-A}\) contains the remaining columns.
For an ordered tuple \(S\), \(X_S\) and \(\beta_S\) follow the tuple order.
We index \(K_A=X_A^\top X_A\) and its inverse by the original labels
in \(A\). We denote the orthogonal projection
onto \(\col(X_A)\) by \(P_A\), with \(P_\varnothing=0\).
Matrix square roots are symmetric and positive semidefinite.
We use Euclidean vector norms and denote the operator norm by \(\|\cdot\|_{\op}\).

Unless otherwise specified, limits are taken as \(n\to\infty\).
For numerical sequences, including probabilities and expectations,
\(\to\) denotes ordinary convergence.
The symbols \(\pto\) and \(\dto\) denote convergence in probability
and in distribution, while \(O_{\Pp}(1)\) and \(o_{\Pp}(1)\) denote
boundedness and convergence to zero in probability, respectively.
We write \(\ind_A\) for the indicator of \(A\), \(\delta_x\) for
the point mass at \(x\), \(\varphi\) for the standard normal density
and \(\gamma_k\) for the standard Gaussian law on \(\R^k\).
Exponential and gamma laws use rate parameters. We write \(C_c\)
for the space of continuous functions of compact support.
Constants \(c,C>0\) are independent
of \(n\) and may vary between occurrences.
\section{Poisson geometry of the selection event}
\label{sec:target}

We derive the limiting shape of the region in which least-squares estimates can
vary without changing the active set and signs, then examine the
effect of dropping sign conditioning.

\Needspace{10\baselineskip}
\subsection{Model and assumptions}
\label{sec:assumptions}
For each \(n\), let \(\beta\in\R^p\) be deterministic and let \(\lambda>0\).
With random design \(X\in\R^{n\times p}\) and errors \(\varepsilon\in\R^n\), let
\[
 Y=X\beta+\varepsilon,\qquad
 \widehat b\in\arg\min_{b\in\R^p}
 \left\{\tfrac12\|Y-Xb\|^2+\lambda\|b\|_1\right\}.
\]
Write \(E=\{j:\widehat b_j\ne0\}\) for the active set,
\(s_E=\sign(\widehat b_E)\) for its signs and \(r=Y-X\widehat b\)
for the residual.

\Needspace{10\baselineskip}
\begin{assumption}
\label{ass:proportional}
\leavevmode
\begin{enumerate}
\item[(a)] The entries \(X_{ij}\) are independent \(N(0,1/n)\) variables
 and \(p\le\bar\kappa n\) for a fixed \(\bar\kappa<\infty\).
\item[(b)] The noise \(\varepsilon\sim N(0,\sigma^2 I_n)\) is independent
 of \(X\). The error standard deviation \(\sigma>0\) and penalty parameter \(\lambda>0\) are fixed.
\item[(c)] As \(n\to\infty\), \(p/n\to\kappa\in(0,\infty)\). For a fixed
 probability measure \(\Pi\) on \(\R\) with finite second moment,
 the deterministic vectors \(\beta\) satisfy
 \[
  \lim_{n\to\infty}W_2\left(\frac1p\sum_{j=1}^p\delta_{\beta_j},\Pi\right)=0,
 \]
 where \(W_2\) is the \(2\)-Wasserstein distance.
\end{enumerate}
\end{assumption}

For exact inference we take \(\sigma\) to be known.
If \(X\) has a Lebesgue density, as in part~\textup{(a)}, then
almost surely the Lasso solution is unique and the active columns are
linearly independent for every response and \(\lambda>0\) \cite{Tib13}.

\subsection{Projection coefficients and the selection region}
\label{sec:experiment}
The expected proportion covered equals the coverage probability for
one uniformly sampled target, while its variation across samples depends on joint
coverage for two targets from the same fit.

For fixed \(k\ge1\), given \(X,Y\) with \(|E|\ge k\), draw
\(J=(J_1,\ldots,J_k)\) uniformly without replacement from \(E\).
Unless stated otherwise, probabilities average over this draw and
\(X,\varepsilon\) with \(\beta\) fixed.

For \(j\in E\), let \(T(j)\) be the least-squares coefficient of
\(X_j\) in the regression of \(Y\) on \(X_E\). The columns of
\(\eta_E\) are the weights for the sampled coefficients, and \(V_E\)
is their Gram matrix.
\begin{equation}
 \eta_E=X_E(K_E^{-1})_{\cdot J},\qquad
 V_E=\eta_E^\top\eta_E=(K_E^{-1})_{JJ}.
 \label{eq:frame}
\end{equation}
Regressing \(Y\) and \(X\beta\) on the selected columns gives the
estimates and target projection coefficients, respectively,
\[
 T=(T(J_1),\ldots,T(J_k))^\top=\eta_E^\top Y,\qquad
 \theta=\eta_E^\top X\beta .
\]
We use the Lasso coefficients \(\widehat b\) for selection and \(T\)
for inference on \(\theta\), which depends on \(X,E,J\) and may differ
from \(\beta_J\). For \(k=1\), write \(J=J_1\) and use a parenthetical
index \((j)\) to indicate the value at \(J=j\), as in \(T(j)\).

Fix the observed weights and the component
\(\Gamma=Y-\eta_EV_E^{-1}T\) of \(Y\) orthogonal to the columns of
\(\eta_E\). Each possible estimate \(t\) then determines a unique response,
\begin{equation}
 y(t)=\Gamma+\eta_EV_E^{-1}t,\qquad t\in\R^k,\qquad y(T)=Y .
 \label{eq:line}
\end{equation}
The \emph{selection region} \(\mathcal A_E\) is the closure of the set of
\(t\) for which the Lasso at \(y(t)\) selects \(E,s_E\). We suppress
its dependence on \(s_E,J,\Gamma\).
If \(|E|<k\), set \(J=\mathcal A_E=\varnothing\) and, unless otherwise
specified, set statistics requiring \(k\) targets to zero.

\paragraph*{Conditional law}
For prespecified \(E,J\) and given \(X\), \(T\) would follow
\(N(\theta,\sigma^2V_E)\) independently of \(\Gamma\).
The probability of drawing \(J\) is constant across responses
selecting \(E\) and thus cancels upon conditioning on
\(\mathcal G=\sigma(X,E,s_E,J,\Gamma)\), yielding the density
\begin{equation}
 p_\theta(t\mid\mathcal G)\propto
 \exp\left\{-\frac{(t-\theta)^\top V_E^{-1}(t-\theta)}{2\sigma^2}\right\}
 \ind_{\mathcal A_E}(t).
 \label{eq:conditional-law}
\end{equation}
For known \(\sigma\), only \(\theta\) is unknown.

\paragraph*{Sign constraints}
Along \eqref{eq:line} we vary the response at fixed \(\lambda\),
whereas the usual Lasso path varies \(\lambda\) at fixed response
\cite{LTTT14,SBC17}. For \(E,s_E\), the Karush--Kuhn--Tucker
(KKT) equalities give candidate coefficients
\(K_E^{-1}(X_E^\top y(t)-\lambda s_E)\). Writing
\(\omega_i=V_E^{-1}(K_E^{-1})_{Ji}\), we obtain for entry \(i\)
\begin{equation}
 \widehat b_i+\omega_i^\top(t-T),\qquad i\in E.
 \label{eq:coefficient-path}
\end{equation}
For these signs the candidate residual
\((I_n-P_E)y(t)+\lambda X_EK_E^{-1}s_E\) stays equal to \(r\)
since \(y(t)-Y\in\col(X_E)\). The inactive inequalities
\(|X_j^\top r|\le\lambda\), \(j\notin E\), therefore remain satisfied
\cite[Proposition~4.2]{LSST16}, so the Lasso selects \(E,s_E\)
precisely when every coefficient in \eqref{eq:coefficient-path}
retains its sign.

For \(k=1\), write \(\mathcal A_E=[L_n,U_n]\) and
\(W_n=U_n-L_n\) \cite[Theorem~5.2]{LSST16}.
The candidate coefficients vanish at
\begin{equation}
 t=T-\frac{\widehat b_i}{\omega_i},
 \qquad i\in E,\quad \omega_i\ne0.
 \label{eq:endpoints}
\end{equation}
In either direction from \(T\), the first zero gives the endpoint,
which is infinite if no zero occurs. The slope
\(\omega_i=(K_E^{-1})_{iJ}/(K_E^{-1})_{JJ}\) equals one for \(i=J\).

For any \(k\), all sign inequalities are strict at \(T\), so allowing equality
gives the closure. Almost surely on \(\{|E|\ge k\}\),
\begin{equation}
 \mathcal A_E=\bigl\{t\in\R^k:\ |\widehat b_i|+s_i\omega_i^\top(t-T)\ge0
 \ \text{ for all }i\in E\bigr\}.
 \label{eq:cell-closed}
\end{equation}
For each target, intersecting \(\mathcal A_E\) with a line through \(T\)
gives its truncation interval (Section~\ref{sec:geometry}). To study confidence
interval length and coverage, we need the joint law of the distances
from the estimates to both endpoints. We therefore seek the limiting
distribution of \(\sqrt n(\mathcal A_E-T)\).

\subsection{Poisson limits for the constraints and the selection region}
\label{sec:main-results}
Centering at \(T\) and setting \(z=\sqrt n V_E^{-1/2}(t-T)\)
reduces each inequality in \eqref{eq:cell-closed} to
\(g^\top z\le a\) with offset \(a>0\) and normal \(g\).
Together they determine the hyperplane's distance \(a/\|g\|\)
from the origin when \(g\ne0\).
For \(j\in E\setminus J\), multiplying \eqref{eq:cell-closed} by
\(n/(K_E^{-1})_{jj}\) gives \(g_{n,j}^\top z\le a_{n,j}\) with
\begin{equation}
 a_{n,j}=\frac{n|\widehat b_j|}{(K_E^{-1})_{jj}},\qquad
 g_{n,j}=-\frac{\sqrt n s_j V_E^{1/2}\omega_j}{(K_E^{-1})_{jj}}.
 \label{eq:observed-marks}
\end{equation}
The first counting measure below records the offsets and normals of
the nontarget active variables. The second marks each point with the
sign \(s_j\) and signal \(\beta_j\) of the corresponding variable.
\[
 N_n=\sum_{j\in E\setminus J}\delta_{(a_{n,j},g_{n,j})},\qquad
 N_n^{\rm m}=\sum_{j\in E\setminus J}\delta_{(a_{n,j},g_{n,j},s_j,\beta_j)} .
\]
They are defined on \((0,\infty)\times\R^k\) and
\((0,\infty)\times\R^k\times\{-1,1\}\times\R\), respectively,
and are both zero if \(|E|<k\).
The \(k\) target constraints remain in \(\mathcal A_E\), but their
hyperplanes miss any fixed ball \(B_R=\{z:\|z\|\le R\}\) with
probability tending to one (Section~\ref{sec:heuristics}).

To interpret the denominator in \eqref{eq:observed-marks}, refit
without column \(j\) at fixed \(Y\) and denote the residual by
\(r^{[-j]}\). The original score \(X_j^\top r=s_j\lambda\) lies at
threshold, so if the other selections and signs are unchanged,
\(a_{n,j}=n(|X_j^\top r^{[-j]}|-\lambda)\) (Section~\ref{sec:local-comparison}).
The density of the refitted score at the two thresholds determines
the limiting offset intensity.

Draw \(B\) from the limiting empirical law \(\Pi\) of the coefficients
and \(Z\sim N(0,1)\) independently. For \(c\ge0\), write
\(\soft(w;c)=\sign(w)(|w|-c)_+\), applied coordinatewise.
Let \(\tau,\vartheta>0\) be the unique solution of the state evolution equations
\begin{equation}
 \begin{gathered}
 \tau^2=\sigma^2+\kappa\E[(\soft(B+\tau Z;\vartheta)-B)^2],\\
 \lambda=\vartheta\bigl[1-\kappa\Pp\{|B+\tau Z|>\vartheta\}\bigr].
 \end{gathered}
 \label{eq:state}
\end{equation}
With \(\rho=\kappa\Pp\{|B+\tau Z|>\vartheta\}\) and \(v=(1-\rho)^{-1}\),
we have \(|E|/n\pto\rho\) and \(V_E\pto vI_k\), giving a limiting
untruncated variance of \(\sigma^2v\).

For deterministic \(j=j_n\) with \(\beta_j\to b\), the refitted score
converges in distribution to \((b+\tau Z)/v\) with density
\(f_b(u)=(v/\tau)\varphi((vu-b)/\tau)\) (Section~\ref{sec:macro}).
The limiting offset intensity and the rate of the limiting exponential
law for the rescaled endpoint distances are given by
\begin{equation}
 \Lambda=\kappa\int\{f_b(\lambda)+f_b(-\lambda)\}\Pi(\dd b),
 \qquad c_\Lambda=\frac{\Lambda}{\sqrt{2\pi v}} .
 \label{eq:intensities}
\end{equation}

A random counting measure \(N\) is a Poisson point process with
intensity measure \(\mu\) if, for any finite family of disjoint
measurable sets \(A_i\) of finite \(\mu\)-measure, the counts
\(N(A_i)\) are independent Poisson variables with means \(\mu(A_i)\).
We use the vague topology, defined by integration against functions
in \(C_c\) on the respective spaces~\cite[Ch.~4]{Kal17}.

\Needspace{10\baselineskip}
\begin{theorem}[Poisson point process limit]
\label{thm:poisson}
Fix \(k\) and suppose Assumption~\ref{ass:proportional} holds. Then
\begin{equation}
 N_n\dto N,\qquad N_n^{\rm m}\dto N^{\rm m}
 \qquad (n\to\infty).
 \label{eq:fullPPP}
\end{equation}
The limits are Poisson point processes with respective intensity measures
\[
\begin{aligned}
 \mu(\dd x,\dd g)&=\Lambda\,\dd x\,\gamma_k(\dd g),\\
 \mu^{\rm m}(\dd x,\dd g,\{e\},\dd b)&=
   \kappa f_b(e\lambda)\,\dd x\,\gamma_k(\dd g)\,\Pi(\dd b),
   \qquad e\in\{-1,1\}.
\end{aligned}
\]
\end{theorem}

By \eqref{eq:intensities}, the two intensities satisfy
\[
 \sum_{e=\pm1}\int_{\R}\mu^{\rm m}(\dd x,\dd g,\{e\},\dd b)
 =\underbrace{\kappa\!\int_{\R}\!\{f_b(\lambda)+f_b(-\lambda)\}\,\Pi(\dd b)}_{\Lambda}
   \,\dd x\,\gamma_k(\dd g)
 =\mu(\dd x,\dd g).
\]
The half-spaces containing the origin define the random cell
\[
 \mathcal Z=\bigcap_{(x,g)\in N}\{z\in\R^k:g^\top z\le x\}.
\]
On \(\mathcal C_n=\{|E|\ge k,\ \mathcal A_E\text{ is bounded}\}\),
let \(\mathcal Z_n=\sqrt n V_E^{-1/2}(\mathcal A_E-T)\).%
\footnote{For Hausdorff convergence, we use the unit ball \(B_1\)
for both sample sets on \(\mathcal C_n^c\), whose probability tends
to zero. In \eqref{eq:rawendpoint} we retain infinite distances and
widths, setting all three quantities to zero if \(E=\varnothing\).}
On the coefficient scale we obtain
\(\sqrt n(\mathcal A_E-T)=V_E^{1/2}\mathcal Z_n\), which for \(k=1\)
is an interval of length \(\sqrt n W_n\).

\Needspace{8\baselineskip}
\begin{theorem}[Limiting distribution of the selection region]
\label{thm:cell}
Under Assumption~\ref{ass:proportional}, for fixed \(k\) we have
\(\lim_{n\to\infty}\Pp(\mathcal C_n)=1\). The region \(\mathcal Z\) is almost
surely compact. As \(n\to\infty\), in the Hausdorff metric,
\begin{equation}
 \mathcal Z_n\dto\mathcal Z,\qquad
 \sqrt n(\mathcal A_E-T)\dto\sqrt v\mathcal Z .
 \label{eq:rawcell}
\end{equation}
For \(k=1\), the distances from \(T\) to the two endpoints and
the width of the truncation interval satisfy
\begin{equation}
 \begin{gathered}
 (\sqrt n(T-L_n),\sqrt n(U_n-T))
 \dto(\Delta^-,\Delta^+),\qquad
 \Delta^-,\Delta^+\stackrel{\rm iid}{\sim}\Exp(c_{\Lambda}),\\
 \sqrt nW_n\dto\operatorname{Gamma}(2,c_{\Lambda}).
 \end{gathered}
 \label{eq:rawendpoint}
\end{equation}
\end{theorem}

\begin{mainremark}[Local geometry of selection]
\label{rem:local-geometry}
In Theorem~\ref{thm:poisson}, the limiting offsets form a Poisson
process \(\Xi\) of rate \(\Lambda\). Given \(\Xi\), the normals are
independent standard Gaussian vectors. These hyperplanes form a stationary
isotropic Poisson tessellation. By Theorem~\ref{thm:cell}, \(\mathcal Z_n\)
converges in distribution to its zero cell, the cell containing the
origin~\cite{SW08,HugSchneider19,HugSchneider24}.

The model affects the limit of \(\sqrt n(\mathcal A_E-T)\) only
through the scale \(\sqrt v/\Lambda\). Indeed, replacing \(x\) by
\(u=\Lambda x\) gives intensity \(\dd u\,\gamma_k(\dd g)\) and dilates
the cell by \(\Lambda\), since \(g^\top z\le x\) is equivalent to
\(g^\top(\Lambda z)\le u\). Thus by \eqref{eq:rawcell},
\(\Lambda\sqrt{n/v}\,(\mathcal A_E-T)\dto\Lambda\mathcal Z\),
and the law of \(\Lambda\mathcal Z\) depends only on \(k\).
\end{mainremark}

\subsection{Truncation intervals as slices of the selection region}
\label{sec:geometry}
\begin{figure}[!htbp]
\centering
\includegraphics[width=0.98\textwidth]{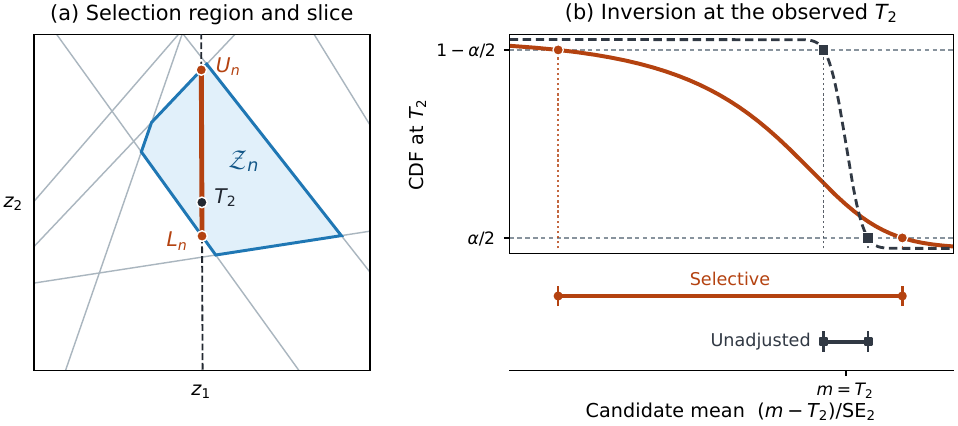}
\caption{From a truncation interval to an equal-tailed confidence interval.
(a)~The origin represents the observed estimates. The highlighted segment
gives the truncation interval for \(T_2\). One unit along the segment in
\(z\)-coordinates corresponds to a change of \(\sqrt{(V_E)_{22}/n}\) in \(t_2\).
(b)~The Gaussian CDF at the observed \(T_2\) as a function of the candidate
mean \(m\), with truncation (solid) and without (dashed). The bars span
the means for which the CDF lies between \(\alpha/2\) and \(1-\alpha/2\),
in units of \(\mathrm{SE}_2=\sigma\sqrt{(V_E)_{22}}\).}
\label{fig:cell}
\end{figure}

The highlighted segment in Figure~\ref{fig:cell}(a) gives the truncation
interval for \(T_2\). Its direction depends on what we hold fixed.
For target \(J_i\), we hold fixed the component of \(Y\) orthogonal to
\((\eta_E)_{\cdot i}\). Changing \(T_i=T(J_i)\) by \(h\) then adds
\(h(\eta_E)_{\cdot i}/(V_E)_{ii}\) to \(Y\) and hence
\(h(V_E)_{\cdot i}/(V_E)_{ii}\) to \(T=\eta_E^\top Y\). It follows that
\[
 [L_n(J_i),U_n(J_i)]
 =\left\{T_i+h:\ T+h\frac{(V_E)_{\cdot i}}{(V_E)_{ii}}\in\mathcal A_E\right\}.
\]
Since \(V_E\pto vI_k\), the line becomes parallel to the \(i\)th
coordinate axis in the limit. For compact convex sets containing the
origin in their interior, radial distances vary continuously with the
set and direction. Thus \eqref{eq:rawcell} gives the joint limit of the
\(2k\) endpoint distances multiplied by \(\sqrt n\). They are the
distances from the origin to the boundary of a single cell
\(\sqrt v\mathcal Z\) along the positive and negative coordinate axes.

\FloatBarrier
\Needspace{8\baselineskip}
\subsection{Truncation width and the relative position of the estimate}
\label{sec:heuristics}
As Section~\ref{sec:ci-length} shows, both the width of a slice
and the relative position of the estimate determine the limiting
normalized length. From the relative position alone we can predict
coverage with vanishing error probability.

Let \(g_{x,i}\) be coordinate \(i\) of the normal at offset \(x\in\Xi\).
In \(\sqrt v\mathcal Z\), the first hyperplanes encountered along
axis \(i\) in either direction lie at distances
\[
 \Delta_i^\pm=\sqrt v\min_{x\in\Xi:\,\pm g_{x,i}>0}
                    \frac{x}{|g_{x,i}|}.
\]
Thus the width multiplied by \(\sqrt n\) has limit
\(\Delta_i^-+\Delta_i^+\), and the relative position has limit
\(\Delta_i^-/(\Delta_i^-+\Delta_i^+)\).

The minima typically come from constraints on other active variables.
Only \(O_{\Pp}(1)\) constraints define faces, and the corresponding
Lasso coefficients are of order \(n^{-1}\). For a uniformly sampled
target, \(\sqrt n|\widehat b_{J_i}|\pto\infty\), since for fixed \(u>0\)
the expected number of active coefficients of magnitude at most
\(u/\sqrt n\) is \(O(\sqrt n)\) and \(|E|/n\pto\rho>0\).
On a fixed ball \(B_R\), each target coefficient changes by only
\((V_E^{1/2}z)_i/\sqrt n=O_{\Pp}(n^{-1/2})\), so all target
hyperplanes miss \(B_R\) with probability tending to one.

\begin{mainremark}[Dependence across targets]
\label{rem:endpoint-dependence}
For a single target, splitting the points by the sign of \(g_{x,i}\)
gives independent Poisson processes and hence independent distances.
Different targets share the offsets \(\Xi\) but use independent Gaussian
coordinates. Thus the pairs of widths and relative positions are iid
given \(\Xi\). Their common law varies with \(\Xi\), leading to variation
in the proportion covered across samples (Corollary~\ref{cor:coverage-fraction}).
\end{mainremark}

\paragraph*{Relative position and coverage}
The relative position approximates the conditional CDF at the
estimate if the density is nearly constant. To verify this at
the true mean we need to control the estimation error.
On \(|E|\ge k\), uniform sampling gives
\[
 \E[\|T-\theta\|^2\mid X,Y]
 =\frac{k}{|E|}\|K_E^{-1}X_E^\top\varepsilon\|^2
 \le\frac{k\|\varepsilon\|^2}{|E|\,\lambda_{\min}(K_E)}
 =O_{\Pp}(1).
\]
The last bound follows from \(|E|/n\pto\rho>0\),
\(\|\varepsilon\|^2=O_{\Pp}(n)\) and the eigenvalue bound in
Section~\ref{sec:spectrum}. Conditional Markov's inequality gives
\(T-\theta=O_{\Pp}(1)\). Since \(V_E\pto vI_k\) and \(\mathcal A_E\)
has diameter \(O_{\Pp}(n^{-1/2})\), the ratio of the maximum to the
minimum of the density in \eqref{eq:conditional-law} is
\(1+O_{\Pp}(n^{-1/2})\) on \(\mathcal C_n\). For \(k=1\), the conditional
CDF at \(T\) under the true mean is therefore
\((T-L_n)/W_n+O_{\Pp}(n^{-1/2})\).

\Needspace{5\baselineskip}
\subsection{Dropping sign conditioning}
\label{sec:signs}
A nearby truncation endpoint can yield a long confidence interval
\cite[Example~2]{FST14}. Dropping sign conditioning might enlarge the
truncation set. For \(k=1\), removing the target's own inequality
moves an endpoint only if \(|\widehat b_J|\le W_n\), an event of
vanishing probability by Section~\ref{sec:heuristics} and
\eqref{eq:rawendpoint}. Yet other signs could add disjoint intervals
\cite{LSST16}, changing the normalizing constant of the conditional
density and hence potentially both confidence limits.

Conditioning on \(\mathcal G^0=\sigma(X,E,J,\Gamma)\) preserves \(y(t)\)
and the target \(\theta\). For each sign vector \(s'\), let
\(\mathcal A_{E,s'}(J)\) denote the set of \(t\) for which the Lasso
at \(y(t)\) selects \(E,s'\). The Gaussian law is then truncated
to the union of these disjoint open sets,
\[
 \mathcal U_E(J)=\bigcup_{s'\in\{-1,1\}^{E}}\mathcal A_{E,s'}(J),
 \qquad \mathcal A_E=\overline{\mathcal A_{E,s_E}(J)} .
\]
For \(k=1\), the component containing \(T\) is
\(\mathcal A_{E,s_E}(J)=(L_n,U_n)\).

\Needspace{4\baselineskip}
\begin{theorem}[Equality of the truncation sets]
\label{thm:signs}
Fix \(k\ge1\) and suppose Assumption~\ref{ass:proportional} holds.
With probability tending to one as \(n\to\infty\), we have \(|E|\ge k\) and
\[
 \mathcal U_E(J)=\mathcal A_{E,s_E}(J)
 \quad\text{for every ordered tuple \(J\) of \(k\) distinct indices in \(E\)}.
\]
In particular, for \(k=1\), on this event we have
\[
 \mathcal U_E(j)=(L_n(j),U_n(j))\qquad\text{for every }j\in E.
\]
\end{theorem}

\begin{mainremark}[The role of the orthogonal component]
\label{rem:signs}
On the event in Theorem~\ref{thm:signs}, \(X,E,J,\Gamma\) determine
\(s_E\). The conditional laws given \(\mathcal G^0\) and \(\mathcal G\)
agree for every mean. Thus for \(k=1\), dropping the signs alone
leaves all equal-tailed intervals unchanged at every confidence level.
Section~\ref{sec:coverage-requirements} considers averaging over
\(\Gamma\) as well, conditioning only on \(X,E,J\).
\end{mainremark}

\paragraph*{Feasibility of alternative signs}
Replacing \(s_E\) by \(s'\) gives the candidate residual
\(r+\lambda X_EK_E^{-1}(s'-s_E)\) regardless of \(t\),
so one violated inactive KKT inequality excludes \(s'\) for all \(t\).

With probability tending to one, at most \(C_kn^{3k/2}\) sign vectors
per tuple satisfy the active constraints. On this event, given
\(X_E,Y,E,s_E\), each alternative satisfies the inactive constraints
with probability at most \(C\exp(-c\sqrt n)\). Even summed over all
candidates for at most \(p^k\) tuples, this bound vanishes.
\Needspace{13\baselineskip}
\section{Length and coverage after selection}
\label{sec:inference}
We use the joint endpoint limit to study equal-tailed interval length
and the proportion covered in one sample. We then examine how attainable
length depends on the conditioning information and on whether coverage
must equal or may exceed the nominal level.

Unless stated otherwise, we let \(n\to\infty\) under
Assumption~\ref{ass:proportional} at fixed confidence level
\(1-\alpha\), \(0<\alpha<1\), and take confidence sets to be empty
and scalar statistics to be zero when \(E=\varnothing\).

\Needspace{6\baselineskip}
\subsection{Length and coverage of equal-tailed intervals}
\label{sec:ci-length}
For \(k=1\), \(E\ne\varnothing\) and candidate untruncated mean \(m\in\R\),
the conditional distribution function of \(T\) given \(\mathcal G\)
at \(L_n<t<U_n\) is
\begin{equation}
 F_n(m;t)=
 \frac{\displaystyle\int_{L_n}^{t}
     \exp\{-(u-m)^2/(2\sigma^2V_E)\}\dd u}
      {\displaystyle\int_{L_n}^{U_n}
     \exp\{-(u-m)^2/(2\sigma^2V_E)\}\dd u}.
 \label{eq:ci-exact-cdf}
\end{equation}
As \(m\) increases from \(-\infty\) to \(\infty\), \(F_n(m;T)\)
decreases strictly from one to zero, so inversion gives the exact
equal-tailed confidence interval
\begin{equation}
 C_{n,\alpha}
 =\{m\in\R:\alpha/2\le F_n(m;T)\le1-\alpha/2\}.
 \label{eq:ci-exact-roots}
\end{equation}
Both confidence limits are finite even if a truncation endpoint
is infinite. Write \(\ell_{n,\alpha}\) for the length of \(C_{n,\alpha}\).

\paragraph*{Rescaling the truncation interval}
Although the truncated density is nearly uniform at \(m=\theta\),
where we evaluate coverage, finding the confidence limits requires
tracking how the density tilts with \(m\).
On \(\mathcal C_n\), we rescale \([L_n,U_n]\) to \([0,1]\) and write
\[
 \mathsf R_n=(T-L_n)/W_n,\quad
 \delta_n=W_n^2/(\sigma^2V_E).
\]
Set \(\mathsf R_n=1/2\) and \(\delta_n=0\) otherwise, since
\(\Pp(\mathcal C_n)\to1\). For \(w\in\R,\ \delta\ge0,\ 0<r<1\), put
\begin{equation}
 \mathsf H_\delta(w;r)=
 \frac{\int_0^r\exp\{wu-\delta u^2/2\}\dd u}
      {\int_0^1\exp\{wu-\delta u^2/2\}\dd u}.
 \label{eq:ci-perturbed-cdf}
\end{equation}
Changing variables in \eqref{eq:ci-exact-cdf} gives, on \(\mathcal C_n\),
\begin{equation}
 F_n(m;T)=\mathsf H_{\delta_n}(w;\mathsf R_n),\qquad
 w=\frac{(m-L_n)W_n}{\sigma^2V_E}.
 \label{eq:ci-exact-parameterization}
\end{equation}
At \(m=\theta\), \(w\pto0\) since \(T-\theta=O_{\Pp}(1)\)
(Section~\ref{sec:heuristics}) and \(0<T-L_n<W_n\).
Increasing \(m\) by \(\sigma^2V_E/W_n\), of order \(\sqrt n\),
increases \(w\) by one, while \(\delta_n=O_{\Pp}(n^{-1})\)
throughout by Theorem~\ref{thm:cell}. We retain the linear term in
\eqref{eq:ci-perturbed-cdf} and bound the error from dropping the
quadratic term because the same factor \(\sigma^2 V_E/W_n\)
amplifies errors in the confidence limits.

For \(0<a,r<1\), let \(w_a(r)\) solve \(\mathsf H_0(w;r)=a\),
where \(\mathsf H_0(w;r)=(e^{wr}-1)/(e^w-1)\) for \(w\ne0\)
and \(\mathsf H_0(0;r)=r\). At \(\delta=0\) the interval for \(w\)
has length
\begin{equation}
 d_\alpha(r)=w_{\alpha/2}(r)-w_{1-\alpha/2}(r).
 \label{eq:ci-shape-scale}
\end{equation}
The ratio of the density in \eqref{eq:ci-perturbed-cdf} to that of
\(\mathsf H_0(w;\cdot)\) is nonincreasing in \(u\), whereas the ratio
to that of \(\mathsf H_0(w-\delta;\cdot)\) is nondecreasing. Hence
\[
 \mathsf H_0(w;r)\le\mathsf H_\delta(w;r)\le\mathsf H_0(w-\delta;r).
\]
Since \(\mathsf H_0\) decreases in \(w\), restoring the quadratic term
shifts each root in \(w\) to the right by at most \(\delta_n\).
Thus both confidence limits in \(m\) move in the same direction
by at most \(\sigma^2V_E\delta_n/W_n=W_n\). On \(\mathcal C_n\),
\begin{equation}
 \left|\ell_{n,\alpha}
       -\frac{\sigma^2V_E}{W_n}d_\alpha(\mathsf R_n)\right|\le W_n
 \label{eq:ci-uniform-length-error}
\end{equation}
uniformly over \(L_n<T<U_n\), so the error is \(O_{\Pp}(n^{-1/2})\)
even near an endpoint.

Let \(s_n=\sigma^2v c_\Lambda\sqrt n\). By \eqref{eq:ci-uniform-length-error},
\eqref{eq:rawendpoint} and \(V_E\pto v\), as \(n\to\infty\),
\[
 \frac{\ell_{n,\alpha}}{s_n}\dto
 D_\alpha=\frac{d_\alpha(\mathsf R)}{c_\Lambda(\Delta^-+\Delta^+)},
 \qquad \mathsf R=\frac{\Delta^-}{\Delta^-+\Delta^+}.
\]
Since the limiting distances \(\Delta^\pm\) are independent exponentials
of rate \(c_\Lambda\), \(\mathsf R\) is uniform on \((0,1)\) and independent of
\(c_\Lambda(\Delta^-+\Delta^+)\sim\operatorname{Gamma}(2,1)\).
Averaging the gamma survival probability at \(d_\alpha(r)/x\)
over \(r\) gives the distribution function below.

\Needspace{8\baselineskip}
\begin{theorem}[Length of the equal-tailed selective confidence interval]
\label{thm:ci-length}
Let \(k=1\). Suppose that Assumption~\ref{ass:proportional}\textup{(b)}
holds and that the law of \(X\) has a Lebesgue density on
\(\R^{n\times p}\). For every \(n\), the equal-tailed interval
\eqref{eq:ci-exact-roots} satisfies
\[
 \Pp\{\theta\in C_{n,\alpha}\mid\mathcal G\}=1-\alpha
 \quad\hbox{almost surely on }\{|E|\ge1\}.
\]
Under Assumption~\ref{ass:proportional}, the distribution function of
the normalized length has the following limit at each fixed \(x>0\).
\begin{equation}
 \lim_{n\to\infty}\Pp\left\{
 \frac{\ell_{n,\alpha}}{\sigma^2v c_{\Lambda}\sqrt n}\le x
 \right\}
 =
 \int_0^1\left(1+\frac{d_\alpha(r)}x\right)
          e^{-d_\alpha(r)/x}\dd r.
 \label{eq:ci-length-limit}
\end{equation}
In particular, \(\ell_{n,\alpha}\pto\infty\) as \(n\to\infty\).
The limit \eqref{eq:ci-length-limit} also holds for the length obtained
by inverting the Gaussian law restricted to \(\mathcal U_E(J)\).
\end{theorem}

\begin{mainremark}[Typical interval length]
\label{rem:length-normalization}
The reciprocal of \(W_n\) in \eqref{eq:ci-uniform-length-error} explains
why the median confidence interval length grows on the \(\sqrt n\)
scale as the truncation width shrinks on the \(n^{-1/2}\) scale.
The limit \(D_\alpha\) has infinite mean (Corollary~\ref{cor:ci-length-tail}).
Its CDF in \eqref{eq:ci-length-limit} is continuous and strictly increasing. Thus for fixed \(0<q<1\),
the \(q\)-quantile of length is asymptotic to \(s_nx_q\), where \(x_q\)
is the \(q\)-quantile of \(D_\alpha\). The unadjusted length is a fixed
multiple of \(\sigma\sqrt{V_E}\). Since \(V_E\pto v\) and
\(s_n=\sigma^2\Lambda\sqrt{nv/(2\pi)}\), the corresponding quantile of
the length ratio is asymptotically proportional to \(\Lambda\sqrt n\)
for fixed \(\sigma,\alpha,q\).
\end{mainremark}

\Needspace{7\baselineskip}
\paragraph*{Lengths within a sample}
Theorem~\ref{thm:ci-length} averages over the data and the choice
of target. Within a single sample with \(E\ne\varnothing\), the empirical
CDF of normalized lengths is
\begin{equation}
 \widehat F_{n,\alpha}(x)=\frac{1}{|E|}\sum_{j\in E}
 \ind_{\{\ell_{n,\alpha}(j)\le s_n x\}},
 \qquad x>0.
 \label{eq:empirical-length}
\end{equation}
For any deterministic \(0<b_n=o(\sqrt n)\), uniform sampling gives
\(\E\widehat F_{n,\alpha}(b_n/s_n)=
\Pp\{\ell_{n,\alpha}\le b_n,E\ne\varnothing\}\to0\).
Thus the proportion of intervals longer than \(b_n\) converges in
probability to one.

On the \(\sqrt n\) scale the shared offsets \(\Xi\) still affect the
empirical distribution. Write \(F_{\alpha,\Xi}(x)=\Pp\{D_\alpha\le x\mid\Xi\}\).
With or without sign conditioning, for fixed \(x>0\) and \(0<q<1\),
\[
 \widehat F_{n,\alpha}(x)\dto F_{\alpha,\Xi}(x),
 \qquad
 \widehat F_{n,\alpha}^{-1}(q)\dto F_{\alpha,\Xi}^{-1}(q).
\]
Both limits are nondegenerate (Corollary~\ref{cor:empirical-length}).
In particular, the within-sample median of normalized lengths does
not concentrate at \(x_{1/2}\).

\Needspace{8\baselineskip}
\paragraph*{The proportion covered in the same sample}
We observe each interval's length, but its coverage indicator
depends on the unknown projection coefficient. Inverting
\eqref{eq:ci-exact-cdf} over \(m\) gave the confidence limits.
Coverage depends only on the value at \(m=\theta\), where near
uniformity gives \(F_n(\theta;T)=\mathsf R_n+\oP(1)\)
(Section~\ref{sec:heuristics}). This suggests counting the estimates
in the central \(1-\alpha\) fraction of their truncation intervals.

With \(I_\alpha=[\alpha/2,1-\alpha/2]\), the proportion covered and
its estimator are
\[
 Q_n=\frac{1}{|E|}\sum_{j\in E}
      \ind_{\{\theta(j)\in C_{n,\alpha}(j)\}},\qquad
 \widehat Q_n=\frac{1}{|E|}\sum_{j\in E}
      \ind_{\{\mathsf R_n(j)\in I_\alpha\}} .
\]
Without sign conditioning, \(C_{n,\alpha}(j)\) uses the entire union
\(\mathcal U_E(j)\). In both procedures \(\widehat Q_n\) uses only
the component containing \(T(j)\). By Theorem~\ref{thm:signs}, these
sets coincide for all targets with probability tending to one.

\Needspace{9\baselineskip}
Exact conditional coverage of each interval gives
\(\E[Q_n\mid X,E]=1-\alpha\) on \(E\ne\varnothing\). As with the
empirical distribution of lengths, variation across samples persists.

\begin{corollary}[Variation and estimation of the proportion covered]
\label{cor:coverage-fraction}
Under Assumption~\ref{ass:proportional}, with or without sign
conditioning, for fixed \(0<\alpha<1\) as \(n\to\infty\),
\[
 Q_n\dto q_\alpha(\Xi)
 =\Pp\{\mathsf R\in I_\alpha\mid\Xi\},
 \qquad
 \lim_{n\to\infty}\E|\widehat Q_n-Q_n|=0 .
\]
The law of \(q_\alpha(\Xi)\) depends only on \(\alpha\), with
\(\E q_\alpha(\Xi)=1-\alpha\) and
\(\Var\{q_\alpha(\Xi)\}>0\).
\end{corollary}

\paragraph*{Estimation error and variation across samples}
Always reporting \(1-\alpha\) incurs limiting mean absolute error
\(\E|q_\alpha(\Xi)-(1-\alpha)|>0\). Figure~\ref{fig:coverage}
compares this estimate with \(\widehat Q_n\).
For intervals conditional on signs, \(|\widehat Q_n-Q_n|\) is at most
the fraction of targets for which \(F_n(\theta;T)\) and \(\mathsf R_n\)
disagree on membership in \(I_\alpha\). The expected fraction is the disagreement
probability for a uniformly sampled target, which vanishes since
\(\mathsf R\) has no mass at the endpoints of \(I_\alpha\).
Theorem~\ref{thm:signs} extends the conclusion to both procedures.

Given the shared offsets \(\Xi\), the limiting relative positions
are iid with probability \(q_\alpha(\Xi)\) of falling in \(I_\alpha\).
As the smallest offset approaches zero with the others fixed, only
one endpoint approaches the estimate. The relative position therefore
tends to zero or one, driving \(q_\alpha(\Xi)\) to zero.
Rescaling the offsets to unit intensity leaves the same factor
\(\sqrt v/\Lambda\) in both distances. It cancels in their ratio,
so the law of \(q_\alpha(\Xi)\) depends only on \(\alpha\).

\Needspace{8\baselineskip}
\subsection{Information loss and lower bounds on interval length}
\label{sec:information}
For a typical selected variable the equal-tailed interval has length
of order \(\sqrt n\). We now examine which conditional coverage
requirements preclude length \(\oP(\sqrt n)\) for \emph{any} confidence
set. Table~\ref{tab:conditioning} compares the effects of conditioning
on the signs and on the orthogonal component \(\Gamma\).

\begin{table}[!htbp]
\caption{Conditional coverage and attainable length for a typical selected variable.}
\label{tab:conditioning}
\begin{tabular*}{\textwidth}{@{\extracolsep{\fill}}llccr@{}}
\toprule
\multicolumn{2}{l}{Conditioning variables} & Coverage & Length \(o_{\Pp}(\sqrt n)\) & Result\\
\midrule
\(\mathcal G\) & \(X,E,s_E,J,\Gamma\) & \(\ge1-\alpha\) & Impossible & \eqref{eq:short-sets}\\
\(\mathcal G^0\) & \(X,E,J,\Gamma\) & \(\ge1-\alpha\) & Impossible & Theorem~\ref{thm:signs} and \eqref{eq:short-sets}\\
\addlinespace[2pt]
\(\mathcal S\) & \(X,E,s_E,J\) & \(\ge1-\alpha\) & Impossible & Theorem~\ref{thm:conservative}(a)\\
\(\mathcal S^0\) & \(X,E,J\) & \(=1-\alpha\) & Impossible & Completeness and \eqref{eq:short-sets}\\
\(\mathcal S^0\) & \(X,E,J\) & \(\ge1-\alpha\) & Attainable for \(\kappa<1\) & Theorem~\ref{thm:active-only}\textup{(b)}\\
\bottomrule
\end{tabular*}
\end{table}

At each \(n\) on \(E\ne\varnothing\), coverage is required for every
candidate mean if \(\Gamma\) is fixed and every \(b\in\R^p\) otherwise.
We evaluate length and power along \(\beta\) in Assumption~\ref{ass:proportional}.

Write \(\operatorname{Leb}(C)\) for the length of a
confidence set \(C\). A measurable graph means that
\(\ind_{\{m\in C\}}\) is jointly measurable in \(m\), the data
\((X,Y,J)\) and any independent randomization.

\Needspace{7\baselineskip}
\paragraph*{Holding the orthogonal component fixed}
Given \(\mathcal G=\sigma(X,E,s_E,J,\Gamma)\), the Fisher
information for \(\theta\) is
\(\mathcal I_\theta=\Var_\theta(T\mid\mathcal G)/(\sigma^2V_E)^2\)
\cite{FST14}. Relative to the untruncated information
\(1/(\sigma^2V_E)\), the retained fraction is
\(\sigma^2V_E\mathcal I_\theta\).

\begin{proposition}[Fisher information retained after truncation]
\label{prop:retained-information}
Suppose Assumption~\ref{ass:proportional} holds and \(k=1\).
When \(E\ne\varnothing\), draw \(J\) uniformly from \(E\).
As \(n\to\infty\),
\[
 \sigma^2V_E\mathcal I_\theta
 =\frac{W_n^2}{12\sigma^2V_E}\{1+\oP(1)\},\qquad
 n\sigma^2V_E\mathcal I_\theta
 \dto\frac{(\Delta^-+\Delta^+)^2}{12\sigma^2v}.
\]
The approximation holds on \(\mathcal C_n\). The distributional
limit is unconditional, with independent \(\Exp(c_\Lambda)\)
variables \(\Delta^-,\Delta^+\) as in \eqref{eq:rawendpoint}.
\end{proposition}

The retained fraction has order \(n^{-1}\). Indeed, the conditional law
of \(\mathsf R_n\) given \(\mathcal G\) approaches the uniform law in
total variation in probability, so boundedness gives
\(\Var_\theta(\mathsf R_n\mid\mathcal G)\pto1/12\).

A short confidence set must exclude many nearby means.
We bound the probability of excluding \(m\) by treating exclusion
as rejection of the null \(\theta=m\). For finite endpoints the log likelihood ratio of \(m+h\)
to \(m\) in \eqref{eq:conditional-law} has range
\(|h|W_n/(\sigma^2V_E)\). Since the likelihood ratio has mean one
under \(m\), every test \(0\le\psi\le1\) of conditional size at most
\(\alpha\) at \(m\) satisfies
\[
 \E_{m+h}[\psi\mid\mathcal G]\le
 \min\{1,\alpha\exp(|h|W_n/(\sigma^2V_E))\}.
\]
For \(|h|=o(\sqrt n)\) the bound tends to \(\alpha\) in probability,
uniformly in \(m\).

If \(\widetilde C_n\) has a measurable graph and coverage at least
\(1-\alpha\) given \(\mathcal G\) at every mean, then for any
nonnegative \(x_n\to0\),
\begin{equation}
 \limsup_{n\to\infty}\Pp\{\operatorname{Leb}(\widetilde C_n)\le x_n\sqrt n\}
 \le\alpha .
 \label{eq:short-sets}
\end{equation}
Indeed, set \(h_n=\sqrt{1+nx_n}=o(\sqrt n)\).
On the event in \eqref{eq:short-sets}, the fraction of
\([\theta-h_n,\theta+h_n]\) excluded by \(\widetilde C_n\) is at least
\(1-x_n\sqrt n/(2h_n)\ge1-\sqrt{x_n}/2\to1\).
On \(\mathcal C_n\), we integrate the power bound with \(h=\theta-m\)
over this interval. By Fubini's theorem the conditional expected
fraction excluded is at most \(\min\{1,\alpha\exp(h_nW_n/(\sigma^2V_E))\}\).
This bounded quantity converges in probability to \(\alpha\) since
\(\sqrt nW_n=O_{\Pp}(1)\) and \(V_E\pto v>0\). Taking expectations
and using \(\Pp(\mathcal C_n)\to1\) proves \eqref{eq:short-sets}.
By Theorem~\ref{thm:signs} the same bounds hold asymptotically given
\(\mathcal G^0\), since the two conditional laws agree for all
means with probability tending to one.

\paragraph*{Exact coverage after averaging over \(\Gamma\)}
If coverage given \(\mathcal S=(X,E,s_E,J)\) or
\(\mathcal S^0=(X,E,J)\) equals \(1-\alpha\) for every \(b\in\R^p\),
undercoverage on some truncation sets cannot be offset by
overcoverage on others.
Write \(\Pp_b,\E_b\) for probability and expectation under
\(Y=Xb+\varepsilon\), and let \(P_X\) project onto \(\col(X)\).
For fixed target mean \(m\), \(P_X\Gamma\) is complete and sufficient
for the nuisance mean in the selected Gaussian family
\cite[Section~4.3]{LR05}. Hence the exclusion probability remains
\(\alpha\) upon further conditioning on \(P_X\Gamma\), for
Lebesgue-almost every \(m\) (Section~\ref{sec:neyman-proof}).
The same integration gives \eqref{eq:short-sets} since \(P_X\Gamma\)
determines the truncation set and, given \(X\), \((I-P_X)Y\)
is independent of \((P_XY,J)\) with law free of \(b\).

\paragraph*{A coverage inequality with the signs retained}
Excess coverage invalidates the completeness argument, but retaining the signs still rules out length \(o_{\Pp_\beta}(\sqrt n)\).

\Needspace{6\baselineskip}
\begin{theorem}[Length and power bounds given the active signs]
\label{thm:conservative}
Let \(k=1\) and \(\mathcal S=(X,E,s_E,J)\). Suppose
Assumption~\ref{ass:proportional} holds. All limits are taken
as \(n\to\infty\) under \(\Pp_\beta\). The coverage and size requirements apply
at each \(n\) on \(\{|E|\ge1\}\).
\begin{enumerate}
\item[\textup{(a)}] Suppose \(\widetilde C_n\) has a measurable graph and that
 for every \(b\in\R^p\),
 \(\Pp_b\{\eta_E^\top Xb\in\widetilde C_n\mid\mathcal S\}\ge1-\alpha\)
 almost surely. For \(x>0\), put
 \(p_x=\limsup_{n\to\infty}\Pp_\beta\{\operatorname{Leb}(\widetilde C_n)\le x\sqrt n\}\).
 Then we have \(p_x<1\). If \(p_x>\alpha\), we also have
 \[
    \frac{p_x x}{\sigma^2v c_\Lambda}
       \ge 4\int_\alpha^{p_x}\frac{(q-\alpha)^2}{q(1-q)}\dd q .
 \]
 In particular, for every \(x_n\downarrow0\) we have
 \(\limsup_{n\to\infty}\Pp_\beta\{\operatorname{Leb}(\widetilde C_n)\le x_n\sqrt n\}
 \le\alpha\).
\item[\textup{(b)}] Let \(m_n\) be a function of \(\mathcal S\).
 Suppose that, for almost every realization of \(\mathcal S\), a test
 \(0\le\psi_n\le1\) has rejection probability conditional on
 \(\mathcal S\) at most \(\alpha\) for every mean \(\mu'\in\col(X)\) with
 \(\eta_E^\top\mu'=m_n\). If \((m_n-\theta)/\sqrt n\pto0\), then we have
 \[
  \lim_{n\to\infty}\E_\beta\bigl[(\E_\beta[\psi_n\mid\mathcal S]-\alpha)_+\bigr]=0 .
 \]
\end{enumerate}
\end{theorem}

\begin{mainremark}[Length and power with the signs fixed]
\label{rem:sign-length}
Even after averaging over \(\Gamma\), the probability that length
exceeds \(x\sqrt n\) stays bounded away from zero for each fixed \(x>0\),
since \(p_x<1\). At separations \(o_{\Pp_\beta}(\sqrt n)\), the expected
excess of conditional power above \(\alpha\) tends to zero.
Thus unconditional power is at most \(\alpha+o(1)\).
Remark~\ref{rem:power-comparison} compares power without sign conditioning.
\end{mainremark}

The proof of \textup{(a)} uses shifts of order \(n\) in different
directions that induce the same change in the target. For fixed \(t>0\) and
\(j\in E\setminus J\) with \(|g_{n,j}|\) bounded above and away from zero,
we shift the target to \(\theta+\sign(g_{n,j})t\sqrt{nV_E}\).
The conditional likelihood ratio is \(W_j/\E_\beta[W_j\mid\mathcal S]\), where
\[
 W_j=\exp\!\left\{-\frac{t}{\sigma^2}\frac{a_{n,j}}{|g_{n,j}|}\right\}.
\]
Here \(a_{n,j}/|g_{n,j}|\) is the distance from the origin to the \(j\)th
hyperplane in the rescaled coordinate. Shifts with the same sign of
\(g_{n,j}\) share one exclusion event. After clearing denominators,
we sum the coverage inequalities for these shifts, weighting the
common event by \(\sum_j W_j\). The first two factorial moment estimates for
Theorem~\ref{thm:poisson} then bound its probability. Integrating over
\(t\) gives \textup{(a)}. For \textup{(b)}, we pair opposite shifts
to reach \(m_n\) (Section~\ref{app:conservative}).
\Needspace{8\baselineskip}
\subsection{Exact and conservative conditional coverage}
\label{sec:coverage-requirements}
We now drop the signs as well as \(\Gamma\). The last two rows of
Table~\ref{tab:conditioning} both condition on \(X,E,J\) and differ
only in whether coverage may exceed \(1-\alpha\).

\begin{theorem}[Expected length under exact and conservative coverage]
\label{thm:active-only}
Let \(k=1\), \(\mathcal S^0=(X,E,J)\), and suppose that
Assumption~\ref{ass:proportional}\textup{(a)--(b)} holds with known \(\sigma\).
The coverage conditions below apply almost surely on \(E\ne\varnothing\).
\begin{enumerate}
\item[\textup{(a)}] \emph{Exact coverage.}
Let \(n,p\ge2\). If a confidence set \(C\) with a measurable graph satisfies
\[
 \Pp_b\{\eta_E^\top Xb\in C\mid\mathcal S^0\}=1-\alpha
 \quad\text{for every }b\in\R^p,
\]
then \(\E_\beta[\operatorname{Leb}(C)\mid X]=\infty\) almost surely
for every \(\beta\), even with independent randomization.
Moreover, almost surely on \(1\le |E|<\min(n,p)\),
\[
 \liminf_{x\to\infty}x\,\Pp_\beta\{\operatorname{Leb}(C)>x\mid\mathcal S^0\}>0 .
\]
\item[\textup{(b)}] \emph{Conservative coverage.}
For every sample size there exists an interval \(C_n^\circ(X,Y,J)\)
with a measurable graph such that for every \(b\in\R^p\),
\[
 \Pp_b\{\eta_E^\top Xb\in C_n^\circ\mid\mathcal S^0\}\ge1-\alpha,
 \qquad \E_b\operatorname{Leb}(C_n^\circ)<\infty .
\]
Set \(C_n^\circ=\{0\}\) and \(\theta=0\) if \(E=\varnothing\).
For fixed \(0<\kappa_-\le\kappa_+<1\) and \(0\le B_0<\infty\),
as \(n\to\infty\), uniformly over \(\kappa_-\le p/n\le\kappa_+\)
and \(\|\beta\|^2\le B_0n\),
\begin{equation}
 \E_\beta\operatorname{Leb}(C_n^\circ)=O(\log n),\qquad
 \sup_{u\in C_n^\circ}|u-\theta|
       =O_{\Pp_\beta}((\log n)^{3/4}).
 \label{eq:active-rates}
\end{equation}
\end{enumerate}
\end{theorem}

\begin{mainremark}[Coverage and conditioning]
\label{rem:coverage-contrast}
With the same conditioning on \(X,E,J\), allowing coverage to exceed
\(1-\alpha\) makes finite expected length possible at every sample size.
For \(0<\kappa<1\), \eqref{eq:active-rates} also gives length
\(\oP(\sqrt n)\). Retaining the signs rules out this improvement
even under the coverage inequality (Theorem~\ref{thm:conservative}\textup{(a)}).
In fact, conditioning on \(X,E,J\) and just the target sign \(s_J\) forces
infinite conditional expected length on \(E\ne\varnothing\)
(Section~\ref{sec:target-sign-tail}).
\end{mainremark}

Under Assumption~\ref{ass:proportional}, \(|E|/n\pto\rho\in(0,\min(1,\kappa))\),
so the tail bound in \textup{(a)} applies to every selected target
with probability tending to one. The lower bound on typical
length follows separately from completeness and \eqref{eq:short-sets}.
For the singleton case of Kivaranovic and Leeb~\cite[Corollary~1]{KL21},
see Remark~\ref{rem:one-variable}.

\paragraph*{Finite expected length}
We first construct a symmetric interval for all \(n,p\).
It contains \(\eta_E^\top Xb\) for every \(b\) whose likelihood ratio
\(L_b\) relative to zero given \(\mathcal S^0\) exceeds \(\alpha/2\).
This excludes the true vector with probability at most \(\alpha/2\)
since \(\E_b[L_b^{-1}\mid\mathcal S^0]=1\).

Theorem~\ref{thm:signs} fixes \(\Gamma\), whereas conditioning on
\(X,E,J\) leaves both \(Y\) and \(-Y\) feasible. For \(i\in E\),
let \(tX_i\) be the projection of \(Xb\) onto \(\operatorname{span}(X_i)\).
For \(t\ne0\), adding \(tX_i\) to the response with \(i\)th sign
\(\sign(t)\) preserves \(E\) and the residual. Integrating near this
translated response bounds the normalizer of \(L_b\) from below,
limiting \(|X_i^\top Xb|\) for retained candidates.

To control \(\eta_E^\top Xb=(K_E^{-1}X_E^\top Xb)_J\) even when
\(|E|=n\), we use the KKT bound
\(\lambda|s_E^\top h|\le\|Y\|\|X_Eh\|\).
It suffices to control \(X_E\) on \(s_E^\perp\).
For fixed \(E,s_E\), this restriction in an orthonormal basis has
\(|E|-1<n\) independent Gaussian columns before selection, giving
the required inverse moments (Section~\ref{sec:active-finite}).

\paragraph*{Shortening the interval}
We keep this interval unless \(p<n\) and the sample size and spectrum
of \(X^\top X\) satisfy the conditions in Section~\ref{sec:active-coverage}.
In that case we spend the remaining \(\alpha/2\) on additional tests.
One allows both signs of \(\widehat b_i\) given the other active
estimates and inactive scores. Others use a noisy linear transform
that makes the estimates and scores conditionally independent
truncated normals given the transform, signs and \(\mathcal S^0\).
This allows coordinatewise bias correction.

We average each candidate's acceptance indicator over the auxiliary
noise and apply the cutoff in \eqref{eq:active-interval}. We take the
closed convex hull of the remaining target values, or \(\{0\}\) if none remain.
In \eqref{eq:active-rates}, weighted bias corrections give the
\((\log n)^{3/4}\) scale, while \(\min\{\sqrt n,|\widehat b_J|^{-1}\}\)
is tight but contributes \(O(\log n)\) to expected length.
Computation requires high-dimensional integration and optimization.

\Needspace{5\baselineskip}
\begin{mainremark}[Power at a diverging separation]
\label{rem:power-comparison}
For \(0<\kappa<1\), the null value \(\log n\) lies between the scales
\((\log n)^{3/4}\) and \(\sqrt n\). Under Assumption~\ref{ass:proportional},
\(\theta=O_{\Pp_\beta}(1)\) by the argument of Section~\ref{sec:heuristics}
with \(X\beta\) in place of \(\varepsilon\), since \(\E_\beta\|X\beta\|^2=O(n)\).
Thus rejecting when \(E\ne\varnothing\) and \(\log n\notin C_n^\circ\)
gives power tending to one by \eqref{eq:active-rates}.
Conditional size given \(\mathcal S^0\) is at most \(\alpha\) since
coverage holds simultaneously for all \(b\) at almost every design and
each feasible \(E,J\). With signs retained, Theorem~\ref{thm:conservative}\textup{(b)}
bounds power by \(\alpha+o(1)\) at the same null value.
\end{mainremark}
\Needspace{8\baselineskip}
\subsection{Optimal shortening of the equal-tailed interval}
\label{sec:sharp-length}
The first four rows of Table~\ref{tab:conditioning} rule out length
\(\oP(\sqrt n)\). We seek the largest proportional reduction in
equal-tailed length attainable with probability tending to one for
the same data and target (Corollary~\ref{cor:relative-length}).

Since expected length can be infinite, we use two bounded criteria
in units of \(s_n=\sigma^2v c_\Lambda\sqrt n\). Expected length inside
\([-R,R]\) integrates the inclusion probabilities of individual candidates,
so we can compare tests pointwise. Capping total length at \(R\) limits
the contribution of samples where a proposed reduction fails.

\Needspace{10\baselineskip}
\begin{theorem}[Sharp bounds for two length criteria]
\label{thm:sharp-length}
Let \(k=1\) and suppose Assumption~\ref{ass:proportional} holds.
Let \(\widetilde C_n\) be any confidence set with a measurable
graph, possibly based on independent randomization.
Each coverage requirement concerns \(\eta_E^\top Xb\) under \(\Pp_b\)
and holds almost surely on \(E\ne\varnothing\) for every \(n\)
and \(b\in\R^p\).
\begin{enumerate}
\item[\textup{(a)}] Suppose coverage equals \(1-\alpha\) given
 \(\mathcal S\) or \(\mathcal S^0\), or is at least \(1-\alpha\)
 given \(\mathcal G\) or \(\mathcal G^0\). For every fixed \(R>0\), we have
 \begin{equation}
  \liminf_{n\to\infty}\E_\beta\operatorname{Leb}((\widetilde C_n/s_n)\cap[-R,R])
  \ge 2\int_0^R\int_0^1
  \frac{(1-\alpha)u^t}{\alpha+(1-\alpha)u^t}\dd u\dd t .
  \label{eq:sharp-window}
 \end{equation}
\item[\textup{(b)}] Under any requirement in \textup{(a)}, or under
 coverage at least \(1-\alpha\) given \(\mathcal S\), there is a
 constant \(K_\alpha<\infty\) such that for every \(R\ge2\) we have
 \begin{equation}
  \liminf_{n\to\infty}\E_\beta[\operatorname{Leb}(\widetilde C_n/s_n)\wedge R]
  \ge 2\log(1/\alpha)\log R-K_\alpha .
  \label{eq:sharp-truncated}
 \end{equation}
\end{enumerate}
For each fixed \(R\), the interval in \eqref{eq:sharp-interval} attains
equality in \textup{(a)} as \(n\to\infty\). It attains the leading term
in \textup{(b)} as \(n\to\infty\) followed by \(R\to\infty\).
\end{theorem}

\paragraph*{An interval attaining the bounds}
Since \(\theta=O_{\Pp}(1)\), a candidate \(m=ts_n\) for fixed \(t>0\)
typically exceeds \(\theta\). The most powerful test of \(m\) against
smaller means given \(\mathcal G\) rejects for small \(T\). For \(t<0\)
the direction reverses. Following Yu and Hoff~\cite{YH18}, we interpolate
using \(a(m)=\alpha\min\{1,\max\{0,(1+m/\sigma)/2\}\}\) and define
\begin{equation}
 I_{n,\alpha}=\{m:0\le F_n(m;T)-a(m)\le1-\alpha\}.
 \label{eq:sharp-interval}
\end{equation}
As \(m\) increases, \(F_n(m;T)-a(m)\) decreases continuously and
strictly from \(1\) to \(-\alpha\), so \(I_{n,\alpha}\) is a bounded closed interval.
Given \(\mathcal G\) on \(E\ne\varnothing\), \(F_n(\theta;T)\) is uniform
on \((0,1)\) and \(a(\theta)\) is fixed, giving exact coverage \(1-\alpha\).
Since \(a(0)=\alpha/2\), \(I_{n,\alpha}\) and the equal-tailed interval agree on inclusion of zero.

In the limiting expected capped lengths, the coefficients of \(\log R\)
are \(2\log(1/\alpha)\) for \(I_{n,\alpha}\) and
\(2\log\{(2-\alpha)/\alpha\}\) for the equal-tailed interval
(Section~\ref{app:sharp-length} and Corollary~\ref{cor:ci-length-tail}).
If a competing length is at most \(c\ell_{n,\alpha}\) with probability
tending to one along a subsequence, its expected capped length in units of
\(s_n\) has limsup at most \(\E[(cD_\alpha)\wedge R]\) along that subsequence
for fixed \(R\). Comparing coefficients in \eqref{eq:sharp-truncated} as \(R\to\infty\) gives
\(\log(1/\alpha)\le c\log\{(2-\alpha)/\alpha\}\).

\Needspace{11\baselineskip}
\begin{corollary}
\label{cor:relative-length}
Under the assumptions of Theorem~\ref{thm:sharp-length}\textup{(b)}, we have
\begin{equation}
 \lim_{n\to\infty}\Pp_\beta\{\operatorname{Leb}(I_{n,\alpha})
       \le c_\alpha^{\rm opt}\ell_{n,\alpha}\}=1,
 \qquad c_\alpha^{\rm opt}=
 \frac{\log(1/\alpha)}{\log\{(2-\alpha)/\alpha\}} .
 \label{eq:relative-length}
\end{equation}
For every \(\widetilde C_n\) satisfying any one of the coverage requirements
in that part and each \(0\le c<c_\alpha^{\rm opt}\), we have
\[
 \liminf_{n\to\infty}\Pp_\beta\{\operatorname{Leb}(\widetilde C_n)>c\ell_{n,\alpha}\}>0 .
\]
\end{corollary}

The largest reduction we can guarantee with probability tending to
one is \(1-c_\alpha^{\rm opt}\). Individual reductions can be larger
because the length ratio has a nondegenerate limit with upper endpoint
\(c_\alpha^{\rm opt}\). The common scale \(\sigma^2V_E/W_n\) cancels
in the ratio (Section~\ref{app:relative-length}), giving
\[
 \frac{\operatorname{Leb}(I_{n,\alpha})}{\ell_{n,\alpha}}
 \dto
 \frac{[w_\alpha(\mathsf R)]_+ + [w_\alpha(1-\mathsf R)]_+}
      {d_\alpha(\mathsf R)} .
\]
The ratio on the right lies strictly below \(c_\alpha^{\rm opt}\) for
\(0<\mathsf R<1\) and approaches it at either endpoint. Since \(\mathsf R\)
is uniform, the limit has no mass at \(c_\alpha^{\rm opt}\).

By uniform sampling and Markov's inequality, the fraction exceeding
the bound converges in probability to zero as \(n\to\infty\).
Theorem~\ref{thm:signs} extends this comparison to equal-tailed intervals
without sign conditioning. Under the last row of Table~\ref{tab:conditioning}
with \(0<\kappa<1\), Theorems~\ref{thm:ci-length} and~\ref{thm:active-only}\textup{(b)}
give \(\operatorname{Leb}(C_n^\circ)/\ell_{n,\alpha}\pto0\).

\subsection{Simulation study}
\label{sec:numerics}
\begin{figure}[!htbp]
\centering
\includegraphics[width=0.98\textwidth]{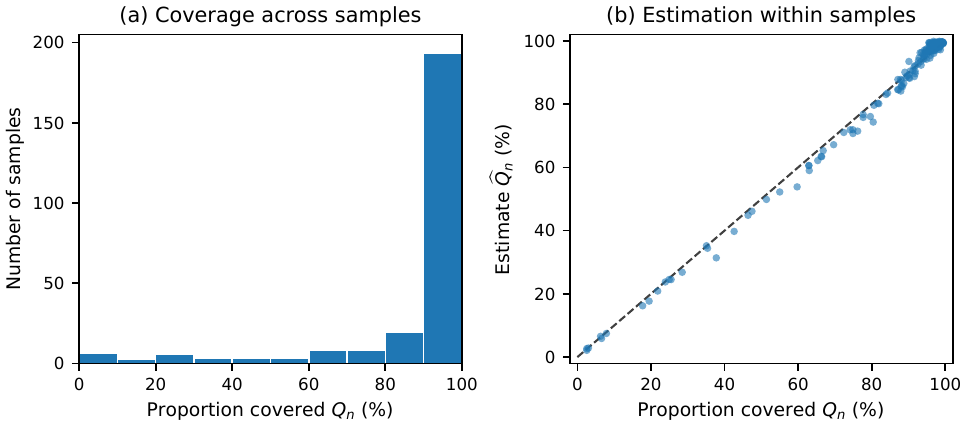}
\caption{Coverage of \(90\%\) equal-tailed intervals conditional on signs
in \(250\) independent samples (S4, \(n=1600\)).
(a)~The proportion covered, \(Q_n\), fell below half in \(19\) samples.
(b)~Estimate \(\widehat Q_n\) versus \(Q_n\). The dashed line indicates equality.
The mean absolute error was \(1.32\) percentage points for \(\widehat Q_n\)
and \(12.51\) for the constant estimate \(90\%\).}
\label{fig:coverage}
\end{figure}

We compare four settings with different boundary intensities \(\Lambda\).
The limiting law of \(Q_n\) is common to all four, whereas the median ratio
of equal-tailed to unadjusted length is asymptotically proportional to \(\Lambda\sqrt n\).
For each setting and \(n\in\{200,400,800,1600\}\), we drew
\(4\times10^5/n\) independent samples with \(p=\kappa n\), \(\sigma=1\)
and \(\alpha=0.1\). The coefficients are iid from \(\Pi\), independently
of \(X,\varepsilon\). Since their empirical law converges almost surely
to \(\Pi\) in \(W_2\), we can apply the limits conditionally on \(\beta\)
and then average.
\begin{center}
\small
\begin{tabular}{@{}ccclcc@{}}
\toprule
Setting & \(\kappa\) & \(\lambda\) & Signal distribution \(\Pi\) & \(\rho\) & \(\Lambda\)\\
\midrule
S1 & \(2\)   & \(1\)   & \(0.8\delta_0+0.2 N(0,9)\) & \(0.523\) & \(0.874\)\\
S2 & \(1\)   & \(1\)   & \(\delta_0\)                   & \(0.221\) & \(0.462\)\\
S3 & \(1/2\) & \(1/2\) & \(0.8\delta_0+0.2 N(0,9)\) & \(0.296\) & \(0.362\)\\
S4 & \(1/2\) & \(1/2\) & \((\delta_{-3}+\delta_3)/2\) & \(0.458\) & \(0.106\)\\
\bottomrule
\end{tabular}
\end{center}
\paragraph*{Coverage within a sample}
For equal-tailed intervals conditional on signs, the mean of \(Q_n\)
was within \(1.7\) Monte Carlo standard errors of \(0.9\) in all \(16\) cases,
yet its standard deviation ranged from \(14\) to \(21\)
percentage points (common limit \(18.8\) from the integral in Section~\ref{sec:pair-proof}). In S4 at \(n=1600\), it was
\(21.0\) points, versus \(1.1\) under independence for \(714\)--\(757\)
targets. Even in S4, where \(\widehat Q_n\) had its largest mean absolute
error at this \(n\), it tracked \(Q_n\) more closely than the constant
\(1-\alpha\) (Figure~\ref{fig:coverage}).

\paragraph*{Interval length}
For a uniformly sampled target, we estimated median length by the first
point where the unweighted mean of within-sample empirical CDFs
reached or exceeded \(1/2\). At \(n=1600\) all four estimates
were within \(8\%\) of \(s_nx_{1/2}\).
At the same \(\kappa,\lambda\), S4 selected more variables but had a
smaller median length ratio than S3. The ratio of medians
\(21.6/6.2\approx3.5\) (S3 to S4) closely matched the ratio of
intensities \(0.362/0.106\approx3.4\).

\paragraph*{Shortening and sign reversals}
At \(90\%\) confidence, \(1-c_\alpha^{\rm opt}\approx21.8\%\)
(Corollary~\ref{cor:relative-length}). In the first \(100\) samples at
\(n=1600\), \(I_{n,\alpha}\) shortened the equal-tailed interval by
at least this much for an average of \(98.8\%\) of targets in S1 and
\(75.3\%\) in S4. In S4 its length was at most \(\ell_{n,\alpha}\)
for \(98.9\%\) of targets on average.

Simultaneous agreement in Theorem~\ref{thm:signs} can be slow.
Reversing only the target sign at fixed \(E,\Gamma\) adds a disjoint
truncation interval when feasible. In the first \(50\) of these S4
samples, only \(1.57\%\) of targets on average allowed such a reversal,
yet \(47\) samples had at least one.
\Needspace{6\baselineskip}
\section{Spectral and local estimates for the Poisson limits}
\label{sec:techniques}

To prove Theorem~\ref{thm:cell}, we first determine the scale of the
selected coordinates through \(V_E\), then derive the joint law of
the offsets and normals of nearby constraints. The proof of
Theorem~\ref{thm:signs} uses the inactive KKT inequalities
(Section~\ref{sec:sign-proof}).

\subsection{Uniform Marchenko--Pastur laws}
\label{sec:spectrum}
For \(\varnothing\ne S\subseteq[p]\), let \(\widehat\nu_S\) assign mass \(1/|S|\)
to each eigenvalue of \(K_S\), counting multiplicities and zeros.
Write \(\nu_\rho\) for the Marchenko--Pastur law with aspect ratio
\(\rho\ge0\) and this normalization, with \(\nu_0=\delta_1\).
We use spectral calculus for \(f(K_S)\) and the bounded-Lipschitz distance
\[
 d_{\BL}(\mu,\nu)=
 \sup_{\|f\|_\infty\le1,\ \operatorname{Lip}(f)\le1}
 \left|\int f\dd\mu-\int f\dd\nu\right|.
\]

\Needspace{6\baselineskip}
\begin{theorem}
\label{thm:uniform}
Under Assumption~\ref{ass:proportional}\textup{(a)}, as \(n\to\infty\),
\begin{equation}
 \sup_{\varnothing\ne S\subseteq[p]}
 d_{\BL}(\widehat\nu_S,\nu_{|S|/n})\pto0.
 \label{eq:all-bulk}
\end{equation}
For every fixed continuous \(f:[0,\infty)\to\R\), we also have
\begin{equation}
 \sup_{\varnothing\ne S\subseteq[p]}\frac1{|S|}
 \sum_{j\in S}\left|
 f(K_S)_{jj}-\int f\dd\nu_{|S|/n}
 \right|^2\pto0.
 \label{eq:all-diag}
\end{equation}
\end{theorem}

For fixed \(S\), the normalized trace of \(f(K_S)\) is a Wishart
spectral statistic \cite{GZ00}. Squaring deviations before averaging
in \eqref{eq:all-diag} prevents cancellation and controls a uniformly
sampled diagonal entry even when \(S\) depends on \(X,Y\).

For fixed \(\zeta,\epsilon>0\), consider the root mean square deviation
of the diagonal entries of \((K_S+\zeta I)^{-1}\) from their means.
By Gaussian concentration \cite{vH16}, it exceeds \(\epsilon\)
with probability at most \(e^{-cn|S|}\) for large \(n\).
The factor \(|S|\) gives uniformity since
\[
 \sum_{i=1}^p\binom pi e^{-cni}=(1+e^{-cn})^p-1
 \xrightarrow{n\to\infty}0 .
\]
The Marchenko--Pastur theorem \cite{MP67} identifies the limiting means.
With probability tending to one, all spectra lie in a common compact
interval on which linear combinations of constants and
\(x\mapsto(x+\zeta)^{-1}\), \(\zeta>0\), approximate any continuous
\(f\) uniformly. Related results concern almost
all principal submatrices of a given large order \cite{CL09}
and sequential selection from Gaussian candidate pools \cite{MB26}.

\paragraph*{The inverse Gram matrix at sampled coordinates}
\label{sec:calibration}
Under Assumption~\ref{ass:proportional}\textup{(a)}, let \(E\) be any set
selected using \(X,Y\) with \(|E|/n\pto\rho\in(0,1)\).
On \(k\le |E|\le n\), draw \(J\) as in Section~\ref{sec:experiment}
and define \(V_E\) by \eqref{eq:frame}. Setting \(V_E=0\) otherwise, we obtain
\begin{equation}
 V_E\pto(1-\rho)^{-1}I_k.
 \label{eq:calibration}
\end{equation}
For fixed \(\rho<\rho_+<1\), Gaussian small-ball and covering bounds give
\(\varsigma_-,\varsigma_+,C,c>0\) such that, with probability at least \(1-Ce^{-cn}\),
\[
 \|X\|_{\op}\le\varsigma_+,\qquad
 \min_{1\le |S|\le\rho_+ n}\lambda_{\min}(K_S)\ge\varsigma_-^2 .
\]
For the diagonal limit, take \(\varsigma_-<1-\sqrt{\rho_+}\),
apply \eqref{eq:all-diag} to \(f(x)=1/\max\{x,\varsigma_-^2\}\) and use
\(\int x^{-1}\nu_\rho(\dd x)=(1-\rho)^{-1}\).
Sampling without replacement bounds the second moment of each off-diagonal
entry given \(X,Y\) by \(\|K_E^{-1}\|_{\op}^2/(|E|-1)\pto0\).

\Needspace{5\baselineskip}
\begin{mainremark}
\label{rem:prespecified-coordinate}
For general selection rules, a prespecified coordinate can violate
\eqref{eq:calibration}. For example, suppose \(0<\rho<\min\{1,\kappa\}\)
and \(p/n\to\kappa\) as \(n\to\infty\). For sufficiently large \(n\), include \(X_1\) and select the
\(\lfloor\rho n\rfloor\) other columns with the largest values of
\(|X_1^\top X_j|\). Then \((K_E^{-1})_{11}\) converges in probability
to a constant strictly larger than \((1-\rho)^{-1}\)
(Proposition~\ref{prop:exception}).
\end{mainremark}

\Needspace{7\baselineskip}
\subsection{State evolution and the boundary intensity}
\label{sec:macro}
Under Assumption~\ref{ass:proportional}, let \(\tau,\vartheta\) solve
\eqref{eq:state} \cite{BM12} and set \(U=B+\tau Z\) for independent \(B,Z\)
and \(\widehat B=\soft(U;\vartheta)\). By Theorem~\ref{thm:macro},
as \(n\to\infty\) the empirical law of \((\beta_j,\widehat b_j,X_j^\top r)\)
converges in probability in \(W_2\) to the law of
\((B,\widehat B,(U-\widehat B)/v)\), including when
\(\Pi=\delta_0\), equivalently \(\|\beta\|^2/p\to0\).

Since \(\lambda>0\) and \(U\) has positive density, \eqref{eq:state}
gives \(0<\rho<\min\{1,\kappa\}\) and \(v\lambda=\vartheta\).
The atom of \(\widehat B\) at zero makes weak convergence of the
coefficients insufficient to determine \(|E|/p\).
The open set \(\R\setminus\{0\}\) gives the asymptotic lower bound
\(\Pp\{\widehat B\ne0\}=\rho/\kappa\). Active scores lie in the
closed set \(\{-\lambda,\lambda\}\), whose limiting mass
\(\Pp\{|U|\ge\vartheta\}=\rho/\kappa\) gives the matching upper bound.
Thus for fixed \(k\), by \eqref{eq:calibration},
\[
 |E|/n\pto\rho,\qquad V_E\pto vI_k.
\]

All active scores have magnitude \(\lambda\). To distinguish nearby
constraints, we measure how far the absolute score exceeds \(\lambda\)
after deleting column \(j\) at fixed \(Y\). With \(r^{[-j]}\) the
refitted residual, the KKT conditions give
\[
 j\in E\quad\Longleftrightarrow\quad
 |X_j^\top r^{[-j]}|>\lambda .
\]
For deterministic \(j=j_n\) with \(\beta_j\to b\), the score
\(X_j^\top r^{[-j]}\) given \(X_{-j},Y\) is Gaussian with mean and
variance converging in probability to \(b/v\) and \(\tau^2/v^2\).
The density bound in Section~\ref{sec:local-comparison} gives
uniform integrability of \(n\) times the conditional probability
of an interval of width \(u/n\). Thus for fixed \(u>0\) and \(e\in\{-1,1\}\),
\[
 n\Pp\{\lambda<e X_j^\top r^{[-j]}\le\lambda+u/n\}
 \xrightarrow{n\to\infty} u f_b(e\lambda).
\]
Summing over signs and integrating against \(\kappa\Pi\) gives the
intensity \(\Lambda\) in \eqref{eq:intensities} for rescaled score excesses.
We now relate these excesses to the offsets and include the normals.

\Needspace{7\baselineskip}
\subsection{Joint distribution of nearby constraints}
\label{sec:local-comparison}
The \(q\)th factorial moment involves \(O(n^q)\) ordered tuples
\(S=(j_1,\ldots,j_q)\) of distinct constraints. For fixed \(k,q\ge1\),
we delete all \(q\) columns together \cite{EK13,EK13rig,CMW23}
to obtain error \(o(n^{-q})\) per tuple uniformly for bounded \(\beta_S\).
Li and Singer~\cite{LiS18} bound the probability of several scores
near a threshold. We also derive the joint law of the normals.

Suppose deleting \(j\in E\setminus J\) leaves \(A=E\setminus\{j\}\) active with
unchanged signs. The KKT equalities on \(A\) give
\(r^{[-j]}-r=(I-P_A)X_j\widehat b_j\). Block inversion then yields
\[
 X_j^\top r^{[-j]}-s_j\lambda
 =\widehat b_j\|(I-P_A)X_j\|^2
 =\frac{\widehat b_j}{(K_E^{-1})_{jj}}
 =\frac{s_j a_{n,j}}{n}.
\]
Thus \(a_{n,j}=n(|X_j^\top r^{[-j]}|-\lambda)\).

Even if selection or signs change, bounded offsets keep scores near their thresholds.
Fix \(0<\rho_-<\rho\) and use \(\rho_+\) and the spectral bounds from
Section~\ref{sec:spectrum} to define
\begin{equation}
 \Omega_n=\{\rho_-n\le |E|\le\rho_+n,\ \|X\|_{\op}\le\varsigma_+,\
                         \lambda_{\min}(K_E)\ge\varsigma_-^2\}.
 \label{eq:fulllocalization}
\end{equation}
Since \(\Pp(\Omega_n)\to1\), \(\ind_{\Omega_n}N_n\)
and \(N_n\) have the same limiting law, though their moments may differ.
By Lasso duality, \(r^{[-j]}\) and \(r\) are projections of \(Y\)
and \(Y-X_j\widehat b_j\) onto \(\{u:\|X_{-j}^\top u\|_\infty\le\lambda\}\).
Nonexpansiveness gives on \(\Omega_n\)
\[
 |X_j^\top r^{[-j]}-s_j\lambda|
 \le \|X_j\|^2|\widehat b_j|
 \le \frac{\varsigma_+^2}{\varsigma_-^2}\frac{a_{n,j}}{n}.
\]
For bounded offsets, joint deletion similarly puts all \(q\) scores
within \(O(n^{-1})\) of their thresholds.

The \(q\)th factorial moment measure of \(\ind_{\Omega_n}N_n\)
sums over \(S\subseteq E\setminus J\).
For \(e\in\{-1,1\}^q\) and
\(\Phi\in C_c((0,\infty)^q\times(\R^k)^q)\), average over \(J\)
on \(\Omega_n\cap\{|E|\ge k,\ S\subseteq E,\ \sign(\widehat b_S)=e\}\)
to obtain
\[
 \mathcal T_{S,e}=
 \E\left[\ind_{\{J\cap S=\varnothing\}}
 \Phi\bigl((a_{n,j_i})_{i=1}^q,(g_{n,j_i})_{i=1}^q\bigr)
 \mid X,Y\right].
\]
Set the integrand to zero if \(J\cap S\ne\varnothing\)
and set \(\mathcal T_{S,e}=0\) outside the stated event.

\Needspace{8\baselineskip}
\begin{theorem}
\label{thm:local-limit}
Under Assumption~\ref{ass:proportional}, for fixed \(k,q,e,\Phi\)
as above and every fixed \(0\le M_0<\infty\), uniformly over \(S\) with
\(\|\beta_S\|_\infty\le M_0\), we have as \(n\to\infty\)
\begin{equation}
 n^q\E\mathcal T_{S,e}
 =\left\{\prod_{i=1}^q f_{\beta_{j_i}}(e_i\lambda)\right\}
   \int\Phi(x,g)\dd x\gamma_k^{\otimes q}(\dd g)+o(1).
 \label{eq:local-limit}
\end{equation}
Uniformly over all \(S\), \(\E|\mathcal T_{S,e}|\le Cn^{-q}\).
\end{theorem}

\begin{mainremark}[Factorial moments and the Poisson limit]
\label{rem:factorial-products}
Summing \(\E\mathcal T_{S,e}\) over distinct indices and all signs gives
the integral of \(\Phi\) against the \(q\)th factorial moment measure of
\(\ind_{\Omega_n}N_n\). For \(q=1\) the limiting measure is \(\mu\).
For general \(q\), the product in \eqref{eq:local-limit} gives
\(\mu^{\otimes q}\), with the uniform bound allowing \(M_0\to\infty\).
These limits identify the Poisson process in Theorem~\ref{thm:poisson}
(Section~\ref{sec:poisson-moment-proof}).
\end{mainremark}

\paragraph*{Deleting the columns}
Refit at fixed \(Y\) without \(S\), obtaining the active set \(A\)
and residual \(r_*\). Given \(X_{-S},Y\), the columns \(X_S\) and
scores \(Q=X_S^\top r_*\) are jointly Gaussian. The conditional
density of \(Q\) is uniformly bounded on \(\{\|r_*\|\ge c\sqrt n\}\),
whose complement has exponentially small probability. Hence the
window \(\|Q-\lambda e\|_\infty\le R/n\) has probability \(O(n^{-q})\)
for fixed \(R\), and its intersection with any event of probability
\(o(1)\) determined by \(X_{-S},Y\) has probability \(o(n^{-q})\).

For bounded \(\beta_S\), state evolution and the second-order Stein
identity give conditional mean \(\beta_S/v+o_{\Pp}(1)\) and covariance
\((\tau^2/v^2)I_q+o_{\Pp}(1)\) for \(Q\). Its conditional density thus approaches
the product in \eqref{eq:local-limit} uniformly on the window.
Fixing \(Q\) determines only the components of \(X_S\) along \(r_*\).
For \(k\) targets sampled uniformly without replacement from \(A\)
when \(|A|\ge k\), set \(H_A=\eta_AV_A^{-1/2}\) as in \eqref{eq:frame}.
Since \(H_A^\top r_*=O_{\Pp}(1)\), the projection along \(r_*\)
contributes negligibly to \(\sqrt n H_A^\top X_S\).
The orthogonal components yield independent standard Gaussian marks
in the limit (Appendix~\ref{sec:cavity-proof}).

\paragraph*{Restoring the columns}
We must preserve the active set and signs outside \(S\).
For bounded \(\beta_S\), the following estimates hold on the window
except on an event of probability \(o(n^{-q})\) uniformly in \(S\).
Put \(D=X_S^\top(I-P_A)X_S\) and solve \(Q-Du\in\lambda\partial\|u\|_1\).
For any fixed \(0<\delta<1/(2v)\), \(\|D-v^{-1}I_q\|_{\op}\le\delta\),
so \(\|u\|^2/(2v)\le u^\top Du\le R\|u\|_1/n\) gives \(\|u\|=O(n^{-1})\).
The candidate residual \(r_*-(I-P_A)X_Su\) preserves scores on \(A\).
By Gaussian concentration, each change outside \(S\) is smaller
than the distance to zero for an active coefficient or to the
nearest threshold for an inactive score. Hence the full KKT
conditions hold with \(\widehat b_S=u\).

If \(u_i=0\), then \(n(e_iQ_i-\lambda)\le n\delta\|u\|\),
outside the support of \(\Phi\) for small \(\delta\).
Thus only \(E=A\cup S\) contributes. With probability \(1-O(n^{-1})\)
the draw \(J\) avoids \(S\) and is then uniform on \(A\).
Block inversion now approximates \(a_{n,j_i}\) by \(n(e_iQ_i-\lambda)\)
and \(g_{n,j_i}\) by \(e_i\sqrt n H_A^\top X_{j_i}\).
Letting \(\delta\downarrow0\) after \(n\to\infty\) gives
\eqref{eq:local-limit} (Appendix~\ref{sec:transfer}).

\paragraph*{From constraints to the selection region}
In each unit direction \(u\), the reciprocal distance to the boundary is
\(\sup_{(x,g)}(g^\top u)_+/x\). Hyperplanes missing \(B_R\) contribute at
most \(1/R\). Among those meeting \(B_R\), we can exclude tiny offsets
and long normals with arbitrarily small error probability. On the remaining
compact window, \eqref{eq:fullPPP} gives convergence in law of the
finite maximum in the uniform norm. The limiting normal directions
are dense on the sphere almost surely, so the continuous limiting
function has a positive minimum. Inverting it gives Theorem~\ref{thm:cell}
and joint convergence of the endpoints in Section~\ref{sec:geometry}.
\section{Discussion}
\label{sec:discussion}

For Gaussian designs in proportional dimensions, we identified the
weak limit of the centered and rescaled Lasso selection region as the
zero cell of a stationary isotropic Poisson hyperplane tessellation.
Its coordinate sections yield an explicit limiting law for equal-tailed
interval length divided by \(\sqrt n\). Although the proportion covered has a
nondegenerate limit, we showed that it can be estimated consistently
from the same data.

To first order, the pivot at the true mean depends only on the relative
position of the estimate, whereas interval length also depends on the
reciprocal of the truncation width.

After rescaling length by \(s_n\), both limiting laws depend only on
the confidence level. With Gaussian errors, we expect this universality to extend
to non-Gaussian designs, at least when the standardized entries
\(\sqrt n X_{ij}\) are i.i.d.\ with a smooth density and sub-Gaussian
tails. The limiting empirical distribution of Lasso estimates~\cite{HS23}
does not resolve the \(n^{-1}\) scale near zero. Extending
Theorem~\ref{thm:local-limit} calls for a joint limit at this scale
for the small active coefficients and the orientations of the
corresponding hyperplanes.

For non-Gaussian errors, the Gaussian pivot may no longer be uniform
at the true mean. Its value, however, may still be well approximated
by the relative position of the estimate. This suggests studying
when \(\widehat Q_n\) can consistently estimate the proportion actually
covered by the reported intervals even if their conditional coverage
differs from the nominal level.
\FloatBarrier
\Needspace{12\baselineskip}
\appendix
\par
\ifnum\value{page}>1\relax\clearpage\fi
\medskip
\begingroup
\pdfbookmark[1]{Guide to the proofs}{proofguide}
\noindent\textbf{Guide to the proofs}\par\smallskip
\small
\renewcommand{\arraystretch}{1.18}
\noindent\begin{tabular*}{\linewidth}{@{\extracolsep{\fill}}llr@{}}
\toprule
\textbf{Main article} & \textbf{Topic} & \textbf{Appendix}\\
\midrule
Section~\ref{sec:intro-related} & Finite-sample tail bound given one Lasso sign & \ref{sec:target-sign-tail}\\
Sections~\ref{sec:experiment}, \ref{sec:geometry} & Conditional law and selection region & \ref{sec:experiment-proof}--\ref{sec:other-signs}\\
Theorem~\ref{thm:poisson} & Poisson point process limit & \ref{sec:poisson-moment-proof}\\
Theorem~\ref{thm:cell} & Limiting distribution of the selection region & \ref{app:rawcount}--\ref{sec:complete-cells}\\
Section~\ref{sec:heuristics} & Binding constraints, density and joint endpoints & \ref{sec:support-positive}, \ref{app:rawcount}--\ref{sec:pair-proof}\\
Theorem~\ref{thm:signs} & Equality of the truncation sets & \ref{sec:sign-proof}\\
\addlinespace[4pt]
Theorem~\ref{thm:ci-length} & Length of the equal-tailed interval & \ref{sec:exact-inversion}--\ref{sec:length-proof-details}\\
Corollary~\ref{cor:coverage-fraction} & Variation and estimation of the proportion covered & \hyperref[sec:coverage-proof]{\ref*{sec:pair-proof}}\\
Section~\ref{sec:ci-length} & Tail and infinite mean of the limiting length & Corollary~\ref{cor:ci-length-tail}\\
Section~\ref{sec:ci-length} & Within-sample distribution and quantiles of length & Corollary~\ref{cor:empirical-length}\\
Proposition~\ref{prop:retained-information} & Fisher information after truncation & \ref{sec:flattening}\\
Section~\ref{sec:information} & Power, the length bound \eqref{eq:short-sets} and completeness & \ref{sec:lower-bound-proof}--\ref{sec:neyman-proof}\\
Theorem~\ref{thm:conservative} & Length and power bounds given the signs & \ref{app:conservative}\\
Theorem~\ref{thm:active-only}\textup{(a)} & Exact coverage and infinite expected length & \ref{sec:target-sign-tail}\\
Theorem~\ref{thm:active-only}\textup{(b)} & \hyperlink{active-finite}{Finite mean}, \hyperlink{active-coverage}{coverage} and \hyperlink{active-rates}{length bounds} & \ref{app:active-only}\\
Section~\ref{sec:coverage-requirements} & Sign feasibility in a one-variable model & Remark~\ref{rem:one-variable}\\
Theorem~\ref{thm:sharp-length} & Sharp lower bounds for two length criteria & \ref{app:sharp-length}\\
Corollary~\ref{cor:relative-length} & Length relative to the equal-tailed interval & \ref{app:relative-length}\\
\addlinespace[4pt]
Theorem~\ref{thm:uniform} & Uniform Marchenko--Pastur laws & \ref{sec:gap-proof}\\
Remark~\ref{rem:prespecified-coordinate} & Counterexample for a prespecified coordinate & Proposition~\ref{prop:exception}\\
Section~\ref{sec:macro} & State evolution and boundary intensity & \ref{sec:macro-proof}, \ref{sec:cavity-proof}\\
Theorem~\ref{thm:local-limit} & Local limit for offsets and normals & \ref{sec:windows-proof}, \ref{sec:deleted-state}, \ref{sec:cavity-proof}, \ref{sec:transfer-start}--\ref{sec:local-proof}\\
\bottomrule
\end{tabular*}\par
\endgroup
\clearpage
\hypersetup{bookmarksdepth=4}
\newcounter{proofnav}
\newcommand{\proofgroup}[1]{%
  \par\Needspace{4\baselineskip}\stepcounter{proofnav}%
  \pdfbookmark[3]{#1}{proofgroup.\arabic{proofnav}}}
\newcommand{\proofstep}[3][3]{%
  \par\smallskip\Needspace{3\baselineskip}\stepcounter{proofnav}%
  \noindent\pdfbookmark[#1]{Step #2. #3}{proofstep.\arabic{proofnav}}%
  \textbf{Step~#2.}\nobreakspace\emph{#3.}\enspace\ignorespaces}
\section{Proof of Theorem~\ref{thm:uniform}}
\label{sec:gap-proof}

\subsection{Uniform Marchenko--Pastur laws}
\label{sec:uniform-proof}
\proofstep{1}{Concentration of the diagonal entries}
Fix \(\zeta>0\) and a nonempty deterministic \(S\subseteq[p]\).
The derivative of the resolvent \(R=(K_S+\zeta I)^{-1}\) with
respect to \(X_S\) in direction \(D\) is
\(-R(D^\top X_S+X_S^\top D)R\). Thus \(R\) is
\(\zeta^{-3/2}\)-Lipschitz in the Frobenius norm \(\|\cdot\|_{\F}\) since
\[
 \|R\|_{\op}\le\zeta^{-1},\qquad
 \|X_SR\|_{\op}\le\sup_{x\ge0}\frac{x}{x^2+\zeta}
 =\frac1{2\sqrt\zeta}.
\]
Write \(D_S=|S|^{-1/2}\|\diag(R-\E R)\|_2\), using the vector of diagonal entries.
Gaussian Poincar\'e and Jensen \cite{vH16} give
\(\E D_S\le(\sum_{j\in S}\Var(R_{jj})/|S|)^{1/2}\le(n\zeta^3)^{-1/2}\).
Since \(D_S\) is \((n|S|\zeta^3)^{-1/2}\)-Lipschitz in \(\sqrt n X_S\),
Gaussian concentration and a union bound yield for fixed \(\epsilon>0\)
\[
 \Pp\{\max_{S\ne\varnothing}D_S>(n\zeta^3)^{-1/2}+\epsilon\}
 \le(1+e^{-n\zeta^3\epsilon^2/2})^p-1=o(1).
\]

\proofstep{2}{Uniform identification of the mean}
For any deterministic sequence with \(|S|/n\to\rho\in[0,\bar\kappa]\),
exchangeability gives \(\E R_{jj}=\E\TraceOp(R)/|S|\).
For \(\rho>0\) this converges by Marchenko--Pastur
\cite{MP67,BS10} and boundedness to
\(m_\rho=\int(x+\zeta)^{-1}\nu_\rho(\dd x)\).
For \(\rho=0\) use \(m_0=(1+\zeta)^{-1}\) and the bound
\[
 |\E R_{jj}-m_0|
 \le \zeta^{-2}\bigl(\E\|K_S-I\|_{\F}^2/|S|\bigr)^{1/2}
 =\zeta^{-2}\sqrt{(|S|+1)/n},
\]
by the resolvent identity and Cauchy--Schwarz.
The unique positive root \(m_\rho\) of
\(\rho\zeta m^2+(\zeta+1-\rho)m-1=0\) \cite{BS10} varies continuously
with \(\rho\), including at zero. Thus \(\E R_{jj}-m_{|S|/n}\to0\)
uniformly, since along any subsequence the maximizing sets admit
a further subsequence with convergent aspect ratios. Step~1 now proves \eqref{eq:all-diag}
for each resolvent.

\proofstep{3}{A common spectral interval}
Over \(1/4\)-nets of the two unit spheres of sizes at most \(9^n\) and \(9^p\), the maximum of \(|y^\top Xy'|\)
is at least \(\|X\|_{\op}/2\) by approximation of the singular vectors.
Each form has law \(N(0,1/n)\), so for sufficiently large
\(\varsigma_+>1+\sqrt{\bar\kappa}\),
\(\Pp\{\|X\|_{\op}>\varsigma_+\}\le2\cdot9^{n+p}e^{-n\varsigma_+^2/8}\le2e^{-cn}\).
On the complementary event, \([0,\varsigma_+^2]\) contains the
spectra of all \(K_S\) and the supports of all \(\nu_{|S|/n}\).

\proofstep{4}{Extension from resolvents to continuous functions}
On the interval in Step~3, put \(r_a(x)=(x+a)^{-1}\) for \(a>0\).
The uniform closure of the span of \(1\) and the \(r_a\) is an algebra.
Indeed, \(r_ar_b=(r_a-r_b)/(b-a)\) for \(a\ne b\), and letting \(b\to a\)
gives \(r_a^2\) in the same closure. Since \(r_1\) separates points,
Stone--Weierstrass gives uniform approximation of every continuous \(f\)
by this span.

By Minkowski's inequality, Step~2 gives \eqref{eq:all-diag} on the span.
On the event of Step~3, a uniform error of at most \(\epsilon\) changes
each diagonal entry and each integral by at most \(\epsilon\).
Thus the supremum of the root mean square errors for \(f\) is at most
\(2\epsilon+o_{\Pp}(1)\). Letting \(\epsilon\downarrow0\)
proves \eqref{eq:all-diag}. Cauchy--Schwarz bounds the error of the
normalized trace by the same root mean square error. Apply this
bound to a finite uniform \(\epsilon\)-net of the test functions
for \(d_{\BL}\) on the common interval (Arzel\`a--Ascoli).
The net costs at most \(2\epsilon\) in the difference of integrals,
so letting \(\epsilon\downarrow0\) proves \eqref{eq:all-bulk}.
\hfill\(\square\)

\subsection{Uniform eigenvalue bounds and inverse Gram matrices}
For sets of size at most \(\bar\rho n\), where \(\bar\rho<1\),
we can supplement the upper bound \(\varsigma_+\) from Step~3 of
Section~\ref{sec:uniform-proof} with a uniform lower bound on the
smallest singular value of each submatrix.

\begin{lemma}
\label{lem:gap}
Under Assumption~\ref{ass:proportional}\textup{(a)}, for every fixed \(0<\bar\rho<1\),
there are \(\varsigma_-,c,C>0\), depending only on \(\bar\rho,\bar\kappa\),
such that whenever \(\bar\rho n\ge1\), we have
\begin{equation}
 \Pp\left\{\|X\|_{\op}\le\varsigma_+,\
       \min_{1\le |S|\le\bar\rho n}\lambda_{\min}(K_S)\ge\varsigma_-^2\right\}
 \ge1-Ce^{-cn}.
 \label{eq:coarse}
\end{equation}
\end{lemma}
\begin{proof}
We use a small-ball estimate and a net argument \cite{LPRT05}.
For each \(S\) with \(1\le |S|\le\bar\rho n\) and \(0<u<1\),
fix a \(u/\varsigma_+\)-net of the unit sphere in
\(\R^{|S|}\) of size at most \((1+2\varsigma_+/u)^{|S|}\).
On \(\{\|X\|_{\op}\le\varsigma_+\}\), the inequality
\(\lambda_{\min}(K_S)<u^2\) implies that some net point \(y\) satisfies
\(\|X_Sy\|<2u\). Since \(X_Sy\sim N(0,I_n/n)\) for fixed \(S,y\),
multiplying the maximum Gaussian density by the volume of the ball
of radius \(2u\) gives \(\Pp\{\|X_Sy\|<2u\}\le(2\sqrt e u)^n\).
Taking a union bound over the column sets and the corresponding
net points, we obtain
\[
 \begin{aligned}
 &\Pp\left\{\|X\|_{\op}\le\varsigma_+,\
       \min_{1\le |S|\le\bar\rho n}\lambda_{\min}(K_S)<u^2\right\}\\
 &\quad\le 2^p(1+2\varsigma_+/u)^{\bar\rho n}(2\sqrt e u)^n\\
 &\quad\le \left[2^{\bar\kappa}(1+2\varsigma_+)^{\bar\rho}
             2\sqrt e u^{1-\bar\rho}\right]^n .
 \end{aligned}
\]
Choosing \(u=\varsigma_-\) independently of \(n\) and small enough to make the expression in
brackets less than one gives the required exponential bound in
conjunction with Step~3 of Section~\ref{sec:uniform-proof}.
\end{proof}

\begin{corollary}
\label{cor:inverse}
Under Assumption~\ref{ass:proportional}\textup{(a)}, for every
\(0<\bar\rho<1\), we have, as \(n\to\infty\),
\begin{equation}
 \sup_{1\le|S|\le\bar\rho n}\frac1{|S|}\sum_{j\in S}
 \left|(K_S^{-1})_{jj}-(1-|S|/n)^{-1}\right|^2\pto0.
 \label{eq:inverse}
\end{equation}
\end{corollary}
\begin{proof}
With \(\varsigma_-<1-\sqrt{\bar\rho}\), Lemma~\ref{lem:gap}
allows us to use \(f(x\vee\varsigma_-^2)\) in \eqref{eq:all-diag}
for continuous \(f\) on \((0,\infty)\), since the spectra and the
limiting supports lie above the cutoff with probability tending to one.
For \(f(x)=1/x\), let \(\zeta\downarrow0\) in the quadratic equation
of Section~\ref{sec:uniform-proof} to get
\(\int f\,\dd\nu_\rho=1/(1-\rho)\) by dominated convergence.
\end{proof}
\subsection{Proof of (\ref{eq:calibration})}
\label{sec:calibration-proof}
Fix \(\rho<\bar\rho<1\). On \eqref{eq:coarse} with
\(\max(2,k)\le m=|E|\le\bar\rho n\), put \(v_n=(1-m/n)^{-1}\).
Sampling without replacement and \(\|K_E^{-1}\|_{\F}^2\le m\varsigma_-^{-4}\) give
\[
 \E[\|V_E-v_nI_k\|_{\F}^2\mid X,Y]
 \le \frac{k}{m}\sum_{i\in E}\{(K_E^{-1})_{ii}-v_n\}^2
      +\frac{k(k-1)}{m-1}\varsigma_-^{-4}.
\]
The event has probability tending to one and the bound tends to zero
in probability by \eqref{eq:inverse} and \(m/n\pto\rho\). Conditional
Markov's inequality gives \eqref{eq:calibration}.\hfill\(\square\)

\subsection{An exceptional coordinate}
Uniform sampling matters in \eqref{eq:calibration}. Selecting columns
with large absolute inner products with \(X_1\) can inflate \((K_S^{-1})_{11}\).

\begin{proposition}
\label{prop:exception}
Under Assumption~\ref{ass:proportional}\textup{(a)}, suppose that \(p/n\to\kappa\in(0,\infty)\) as \(n\to\infty\),
and fix \(0<\rho<\min(1,\kappa)\).
Let \(z_*>0\) satisfy \(\Pp\{|Z|\ge z_*\}=\rho/\kappa\), where
\(Z\sim N(0,1)\).
There are \(X\)-measurable sets \(S=S_n\) of column indices
with \(1\in S\) and deterministic sizes such that, as \(n\to\infty\),
\(|S|/n\to\rho\) and
\[
 (K_S^{-1})_{11}\pto
 1+\frac{\rho}{1-\rho}\E[Z^2\mid |Z|\ge z_*]
 >\frac1{1-\rho}.
\]
\end{proposition}
\begin{proof}
Write \(\sqrt n X_j=Z_ju+W_j\) for \(j\ge2\), with
\(u=X_1/\|X_1\|\) and \(W_j\perp u\). Given \(u\), the \(Z_j\)
and the coordinates of \(W_j\) in a measurably chosen orthonormal
basis of \(u^\perp\) are independent standard normals.
Let \(A\) index the \(\min(\lfloor\rho n\rfloor,p-1)\) largest
\(|Z_j|\) and put \(S=A\cup\{1\}\). For any \(\epsilon>0\), with
probability tending to one,
\(\{j:|Z_j|>z_*+\epsilon\}\subseteq A\subseteq\{j:|Z_j|>z_*-\epsilon\}\).
Indeed, their limiting proportions straddle \(\rho/\kappa\).
Applying the law of large numbers to the sums of \(Z_j^2\) on these
sets and letting \(\epsilon\downarrow0\) gives
\(\|Z_A\|^2/n\pto\rho\E[Z^2\mid |Z|\ge z_*]\).

Since \(nK_A=W_A^\top W_A+Z_AZ_A^\top\), block inversion gives
\[
 \|X_1\|^2(K_S^{-1})_{11}=\{u^\top(I-P_A)u\}^{-1}
 =1+Z_A^\top(W_A^\top W_A)^{-1}Z_A .
\]
Given \(u,(Z_j)_{j\ge2}\), the matrix \(W_A\) is standard Gaussian.
Rotate its columns so that \(Z_A\) lies along the first axis.
By the Schur complement, the quadratic form then has law
\(\|Z_A\|^2/\chi^2_{n-|A|}\), since projecting the first column
off the others leaves \((n-1)-(|A|-1)=n-|A|\) dimensions.
Now \(\chi^2_{n-|A|}/n\pto1-\rho\), \(\|X_1\|^2\pto1\)
and \(\E[Z^2\mid |Z|\ge z_*]>1\), as required.
\end{proof}
\section{Selection regions and alternative sign vectors}
\label{sec:exact-proof}
\subsection{The conditional experiment}
\label{sec:experiment-proof}
\begin{proposition}
\label{prop:experiment}
Suppose that Assumption~\ref{ass:proportional}\textup{(b)} holds and that
the law of \(X\) has a Lebesgue density on \(\R^{n\times p}\). On
\(\{|E|\ge k\}\), the conditional law of \(T\) given \(\cG\) has the
Lebesgue density \eqref{eq:conditional-law}.
\end{proposition}
\begin{proof}
Fix \(X\) with a unique Lasso solution for every response \cite{Tib13}.
For any signs \(s'\), the KKT calculation in Section~\ref{sec:experiment}
gives inactive inequalities constant in \(t\) and strict active inequalities.
Thus \(\mathcal A_{E,s'}(J)\) is open. Testing membership at rational
points makes nonemptiness measurable in \(X,E,J,X^\top\Gamma\).

For prespecified \(E,J\), \(T\mid X,\Gamma\sim N(\theta,\sigma^2V_E)\).
The sampling probability \((|E|-k)!/|E|!\) is common to all signs.
Hence given \(\mathcal G^0\) the joint density of \(T,s_E\) at \(t,s'\)
is this Gaussian density restricted to \(\mathcal A_{E,s'}(J)\)
with one normalizer across signs. Conditioning on \(s_E\) gives
\eqref{eq:conditional-law} since the boundary is null. Uniqueness makes
the regions disjoint, so summing gives truncation to \(\mathcal U_E(J)\).
Every nonempty region has positive probability at every mean.
\end{proof}

\subsection{The selection region}
\label{sec:cell-proof}
\begin{lemma}
\label{lem:cell}
Suppose that the law of \(X\) has a Lebesgue density on
\(\R^{n\times p}\). Almost surely on \(\{|E|\ge k\}\), the gradients
in \eqref{eq:coefficient-path} are given by
\[
 \omega_i=V_E^{-1}(K_E^{-1})_{Ji},\qquad i\in E.
\]
The selection region is given by \eqref{eq:cell-closed} and contains
\(T\) in its interior. For \(k=1\), its finite endpoints are the
nearest crossings in \eqref{eq:endpoints} on either side of \(T\).
\end{lemma}
\begin{proof}
Substituting \eqref{eq:line} with the observed signs in the KKT equalities gives the coefficients
\(\widehat b_E+(K_E^{-1})_{\cdot J}V_E^{-1}(t-T)\).
Since \((I-P_E)\eta_E=0\), the residual satisfies
\begin{equation}
 (I-P_E)y(t)+\lambda X_EK_E^{-1}s_E
 =r,\qquad t\in\R^k .
 \label{eq:inactiveparallel}
\end{equation}
Only the sign inequalities restrict \(t\). They hold strictly at
\(T\), hence also at \((1-u)t+uT\) for \(0<u\le1\) whenever
\(t\) satisfies \eqref{eq:cell-closed}. This proves the closure
assertion and gives the nearest zeros as endpoints for \(k=1\).

The region is unbounded if and only if
\(\max_{\|u\|=1}\min_{i\in E}s_i\omega_i^\top u\ge0\),
a measurable condition on \(X,E,s_E,J\).
\end{proof}

Since \((K_E^{-1})_{JJ}=V_E\), Lemma~\ref{lem:cell} identifies
\(\omega_{J_l}\) with the \(l\)-th standard basis vector.
For \(A=E\setminus J\), the rows \(\omega_i^\top\), \(i\in A\),
are the negatives of the regression coefficients of \(X_J\) on \(X_A\).
When \(A\ne\varnothing\), the \(A,J\) block of \(K_EK_E^{-1}=I_{|E|}\)
gives
\[
  (\omega_i^\top)_{i\in A}=(K_E^{-1})_{AJ}V_E^{-1}
  =-K_A^{-1}X_A^\top X_J .
\]

\subsection{Alternative sign vectors for a fixed active set}
\label{sec:other-signs}
For a single target \(J\), write \(\mathcal A_{E,s'}\) for the
interval \(\mathcal A_{E,s'}(J)\) in the union of
Section~\ref{sec:signs} \cite{LSST16}. Reversing \(s_J\) alone gives
the sign vector \(s^{(J)}\). Omitting the inequality for \(J\) in
\eqref{eq:cell-closed} gives the interval
\(\mathcal A_E^{(-J)}\supseteq\mathcal A_E\).

\begin{lemma}
\label{lem:other-signs}
Suppose that the law of \(X\) has a Lebesgue density on \(\R^{n\times p}\),
\(\lambda>0\) and \(k=1\). With probability one, on \(\{|E|\ge1\}\), the following
statements hold for every \(s'\in\{-1,1\}^E\) with \(s'\ne s_E\).
\begin{enumerate}
\item[\textup{(a)}] If
 \(\|X_{-E}^\top\{r+\lambda X_EK_E^{-1}(s'-s_E)\}\|_\infty>\lambda\),
 then \(\mathcal A_{E,s'}\) is empty. Otherwise, we have
 \[
 \mathcal A_{E,s'}=\bigl\{t\in\R:\ s_i'\bigl[\widehat b_i+\omega_i(t-T)
 -\lambda\{K_E^{-1}(s'-s_E)\}_i\bigr]>0\ \text{ for all }i\in E\bigr\}.
 \]
\item[\textup{(b)}] For \(s'=s^{(J)}\), the residual in \textup{(a)} is
 \(r-2\lambda s_J\eta_E\). If
 \(\|X_{-E}^\top(r-2\lambda s_J\eta_E)\|_\infty\le\lambda\), then we have
 \[
 \mathcal A_{E,s^{(J)}}
 =\operatorname{int}\bigl(\mathcal A_E^{(-J)}\setminus\mathcal A_E\bigr)
 -2\lambda s_JV_E .
 \]
 Under this condition, the translated interval is nonempty exactly
 when removing the target sign constraint enlarges \(\mathcal A_E\),
 that is, when \(\mathcal A_E^{(-J)}\ne\mathcal A_E\). Every point
 \(t\) in this interval satisfies \(|t-T|>|\widehat b_J|+2\lambda V_E\).
\end{enumerate}
\end{lemma}

\begin{proof}
Part~\textup{(a)} follows by substituting \(s'\) for \(s_E\)
in the KKT formulas. For \textup{(b)}, the coefficient increment
\(2\lambda s_J(K_E^{-1})_{\cdot J}\) amounts to evaluating the
original path at \(t+2\lambda s_JV_E\), since
\((K_E^{-1})_{iJ}=V_E\omega_i\). At this argument all signs except
the \(J\)th must agree with the original ones, giving the stated
translated interval. It is nonempty precisely when
\(\mathcal A_E^{(-J)}\) extends beyond \(T-\widehat b_J\) on the
side opposite \(T\). As \(\omega_J=1\), the reversed sign requires
\(s_J(T-t)>|\widehat b_J|+2\lambda V_E\).
\end{proof}

For the probability of enlargement under uniform sampling of \(J\),
see Section~\ref{sec:signs} and the estimates \eqref{eq:own}
and \eqref{eq:rawendpoint}.

\subsection{Proof of Theorem~\ref{thm:signs}}
\label{sec:sign-proof}

To prove equality of the truncation sets, it suffices to exclude
every sign vector other than \(s_E\) along each affine space
\eqref{eq:line}. For each alternative sign vector, we decompose its candidate residual
along \(r\) and orthogonally to \(r\). Conditional on \(E,s_E,X_E,Y\),
the orthogonal component contributes Gaussian scores independent of
the original inactive scores. This independence allows us to bound
the probability that all inactive inequalities hold simultaneously.

\proofstep{1}{Conditional law of the inactive columns}
Write \(I=[p]\setminus E\) and
\(\mathcal D=\sigma(E,s_E,X_E,Y)\). Fix \(\rho<\rho_+<1\).
For suitable constants \(c,C>0\), the event \(\mathcal B_n\) defined by
\[
 \begin{gathered}
 k\le |E|\le\rho_+n,\qquad |I|\ge cn,\qquad
 cI_{|E|}\preceq K_E\preceq CI_{|E|},\\
 \|Y\|\le C\sqrt n,\qquad \|(I_n-P_E)Y\|\ge c\sqrt n
 \end{gathered}
\]
belongs to \(\mathcal D\) and has probability tending to one as
\(n\to\infty\) for fixed \(k\).
Indeed, as \(n\to\infty\), Section~\ref{sec:macro} and Theorem~\ref{thm:macro} give
\(|E|/n\pto\rho\) and \(|I|/n\pto\kappa-\rho>0\), so we can apply
Lemma~\ref{lem:gap} to obtain the bounds on \(K_E\).
The norm bound follows from \(Y\sim N(0,(\sigma^2+\|\beta\|^2/n)I_n)\)
and \eqref{eq:energy}. For the projection bound apply the uniform
small-ball estimate in the proof of Theorem~\ref{thm:windows} with
\(\eta=\rho_+\).

To derive the conditional law, first regard \(E,s_E\) as
prespecified and condition on \(X_E,Y\). This fixes the candidate
coefficients \(K_E^{-1}(X_E^\top Y-\lambda s_E)\) and the
corresponding residual \(r\). If the coefficients have signs
\(s_E\), the only remaining selection condition is
\[
 Q=X_I^\top r\in[-\lambda,\lambda]^{|I|}.
\]
Thus, given \(\mathcal D\), the law of \(X_I\) is the Gaussian law
in \eqref{eq:posterior} for the fixed index set \(I\), truncated
by the displayed constraint. The bounds below hold uniformly on
\(\mathcal B_n\).

\proofstep{2}{A polynomial bound on the number of candidate sign vectors}
Fix an ordered tuple \(J\) of \(k\) distinct indices in \(E\).
By \eqref{eq:coefficient-path} and the KKT equations, a sign vector
\(s'\) satisfies the active constraints at \(t\) if and only if
\[
 s_i'\left[\{K_E^{-1}(X_E^\top Y-\lambda s')\}_i
             +\omega_i^\top(t-T)\right]>0,\qquad i\in E.
\]
A sign vector \(s'\) is a candidate if these inequalities hold for
some \(t\in\R^k\). A candidate is feasible if it also satisfies
the inactive KKT inequalities.
The candidate set is \(\mathcal D\)-measurable since the strict
inequalities can be tested on \(t\in\mathbb Q^k\).

On \(\mathcal B_n\), uniformly in \(s'\), we have
\[
 \|K_E^{-1}(X_E^\top Y-\lambda s')\|_\infty
 \le\|K_E^{-1}\|_{\op}
       \bigl(\|X_E\|_{\op}\|Y\|+\lambda\sqrt{|E|}\bigr)<B_*\sqrt n
\]
for some fixed \(B_*\). Whenever \(|\omega_i^\top(t-T)|>B_*\sqrt n\),
every candidate at \(t\) must therefore satisfy
\(s_i'\omega_i^\top(t-T)>0\).

With \(C\) the upper bound on \(\lambda_{\max}(K_E)\) in Step~1,
divide \([-B_*\sqrt n,B_*\sqrt n]\) into equal subintervals of
length at most \(\lambda/C\) using \(O(\sqrt n)\) grid points,
including the endpoints. For each grid point \(a\) and each
\(\omega_i\ne0\), consider the hyperplane \(\omega_i^\top(t-T)=a\).

Each connected component of the complement of these hyperplanes
admits at most one candidate. Indeed, suppose that \(t,u\) in the
same component admit distinct candidates \(s',s''\), respectively. For each \(i\) with \(s'_i\ne s''_i\)
and \(\omega_i\ne0\), the two projections must lie in the same grid
interval, since outside the grid the sign is fixed throughout the component.
Thus \(|\omega_i^\top(t-u)|\le\lambda/C\) whenever \(s'_i\ne s''_i\),
including the case of a zero gradient.
Subtracting the two candidate coefficients, multiplying by
\(s'_i-s''_i\) and summing over \(i\) gives
\[
 \begin{aligned}
 \frac{\lambda}{C}\|s'-s''\|^2
 &\le\lambda(s'-s'')^\top K_E^{-1}(s'-s'')\\
 &<\sum_{i\in E}(s'_i-s''_i)\omega_i^\top(t-u)
 \le\frac{\lambda}{C}\|s'-s''\|_1 .
 \end{aligned}
\]
The middle inequality is strict because the two coefficients have
opposite signs wherever \(s'_i\ne s''_i\). This contradicts
\(\|s'-s''\|^2=2\|s'-s''\|_1\).

For each candidate the strict inequalities hold on a nonempty open
set, which must intersect at least one such component. It thus
suffices to count the regions formed by the \(H=O(|E|\sqrt n)=O(n^{3/2})\)
hyperplanes. Since each new hyperplane splits at most as many regions
as the previous hyperplanes induce on it, induction on \(H\) and \(k\)
bounds the number of regions, and hence of candidates, by
\(\sum_{j=0}^k\binom Hj\le C_k n^{3k/2}\).

\proofstep{3}{Gaussian decomposition of the scores for an alternative sign vector}
Given \(\mathcal D\), fix a candidate \(s'\ne s_E\) from Step~2.
Its residual is constant in \(t\) and has the orthogonal decomposition
\[
 r+\Delta=a r+w,\qquad
 \Delta=\lambda X_EK_E^{-1}(s'-s_E),\qquad w\perp r .
\]
To bound the variance of each score along \(w\), let
\(d=\|\Delta\|/\sqrt n\). The identity
\(\|\Delta\|^2=\lambda^2(s'-s_E)^\top K_E^{-1}(s'-s_E)\)
and the spectral bounds in Step~1 give \(c/\sqrt n\le d\le C\).
Comparing the Lasso objective at \(\widehat b\) and zero gives
\(\|r\|\le\|Y\|\), while \((I_n-P_E)r=(I_n-P_E)Y\) provides a
lower bound on the residual norm. We thus obtain on \(\mathcal B_n\)
\[
 c\sqrt n\le\|(I_n-P_E)r\|\le\|r\|\le C\sqrt n,\qquad
 |a-1|\le Cd,\qquad c d\sqrt n\le\|w\|\le d\sqrt n .
\]
Here the bound on the parallel component follows from
\(a-1=\Delta^\top r/\|r\|^2\), and for the orthogonal component
we use \(\Delta\in\col(X_E)\) to obtain
\[
 \|w\|^2=\|\Delta\|^2-\frac{(\Delta^\top P_E r)^2}{\|r\|^2}
 \ge \|\Delta\|^2\frac{\|(I_n-P_E)r\|^2}{\|r\|^2}.
\]

As in Step~1, first regard \(E,s_E\) as prespecified and condition
on \(X_E,Y\), which fixes \(r,w\). In the notation of
Section~\ref{sec:posterior} with \(S=I\), the reduced error vector
is \(\varepsilon_I=Y-X_E\beta_E\in\R^n\). For \(z\in\{r,w\}\),
\eqref{eq:posterior} gives
\[
 X_I^\top z\mid X_E,Y\sim
 N\left(\frac{\varepsilon_I^\top z}{n\sigma_I^2}\beta_I,
           \frac{\|z\|^2}{n}\Sigma_I\right).
\]
Given \(X_E,Y\), the vectors \(Q\) and \(U=X_I^\top w\) are
jointly Gaussian with cross-covariance \((r^\top w/n)\Sigma_I=0\).
Truncating \(Q\) to \([-\lambda,\lambda]^{|I|}\) therefore leaves
the law of \(U\) unchanged, and given \(\mathcal D\) the vectors
\(Q\) and \(U\) remain independent.

The candidate is feasible if and only if
\(\|aQ+U\|_\infty\le\lambda\). By \eqref{eq:sigma-lower}
and the bounds on \(\|w\|\), each \(U_i\) has conditional standard
deviation of order \(d\). Whenever \(Q_i\ge\lambda-d\), feasibility requires
\(U_i\le\lambda-aQ_i\le d+|1-a|\lambda\le Cd\).

\proofstep{4}{Conditional probability near the upper threshold}
For an upper bound on the probability that \(s'\) is feasible,
we impose \(|aQ_i+U_i|\le\lambda\) only for
\(i\in I_0=\{i\in I:|\beta_i|\le M\}\).
Since \eqref{eq:energy} gives \(|I\setminus I_0|\le B_0n/M^2\),
we can fix \(M\) sufficiently large that \(|I_0|\ge cn\).
Using \(\Sigma_I^{-1}=I_{|I|}+\beta_I\beta_I^\top/(n\sigma^2)\),
we find that \(Q_i\) given \(\mathcal D\) and the other scores
\(Q_{-i}\) has a normal distribution truncated to \([-\lambda,\lambda]\).
The mean and variance before truncation are given by
\[
 \frac{\beta_i\{\varepsilon_I^\top r-\sum_{j\in I\setminus\{i\}}\beta_j Q_j\}}
      {n\sigma^2+\beta_i^2},
 \qquad
 \frac{\|r\|^2/n}{1+\beta_i^2/(n\sigma^2)} .
\]
On \(\mathcal B_n\), we have
\(\|\varepsilon_I\|\le\|Y\|+\|X_E\|_{\op}\|\beta_E\|\le C\sqrt n\)
and \(\|\beta_I\|_1\le Cn\) by \eqref{eq:energy}. For \(i\in I_0\) the
mean is therefore bounded and the variance is bounded above and away
from zero, uniformly over \(Q_{-i}\) in the cube. The resulting
lower bound on the truncated density holds throughout the interval,
so for \(B_i=\{Q_i\ge\lambda-\min(d,\lambda)\}\) we obtain
\[
 \Pp(B_i\mid\mathcal D,Q_{-i})\ge c\min(d,\lambda)\ge c'd,
\]
since \(d\) is bounded above and \(\lambda>0\) is fixed.

\proofstep{5}{An exponential bound for a fixed candidate sign vector}
Let \(p_0\) denote the density obtained by replacing \(\Sigma_I\)
by the identity in the conditional covariance of \(U\), keeping the
mean \(m_U=\E[U\mid\mathcal D]\) fixed. The coordinates under this
product Gaussian law have common variance \(s_w^2=\|w\|^2/n\).
Since \(\det\Sigma_I=\sigma^2/\sigma_I^2\), the conditional density
of \(U\) satisfies
\[
 \frac{p_{U\mid Q,\mathcal D}(u)}{p_0(u)}
 =\frac{\sigma_I}{\sigma}
    \exp\left\{-\frac{[\beta_I^\top(u-m_U)]^2}{2n\sigma^2s_w^2}\right\}
 \le \sqrt{1+B_0/\sigma^2}.
\]

For \(i\in I_0\), the mean in Step~3 satisfies
\(\lvert(m_U)_i\rvert\le M\|\varepsilon_I\|\|w\|/(n\sigma_I^2)\le Cd\),
and \(cd\le s_w\le Cd\).
On \(B_i\), Step~3 gives \(\lambda-aQ_i\le Cd\). For fixed \(Q\)
and \(\mathcal D\), the product Gaussian density thus satisfies
\[
 \int_{\{u:aQ_i+u_i>\lambda\}} p_0(u)\dd u
 =\int_{(\lambda-aQ_i-(m_U)_i)/s_w}^\infty\varphi(z)\dd z
 \ge c>0
\]
uniformly on \(B_i\). Applying the density ratio
bound conditional on \(Q,\mathcal D\) and using independence under
\(p_0\), we obtain
\[
 \begin{split}
 \Pp\{\|aQ+U\|_\infty\le\lambda\mid\mathcal D\}
 &\le C\E\left[\prod_{i\in I_0}(1-c\ind_{B_i})
                     \mid \mathcal D\right]\\
 &\le C(1-c' d)^{|I_0|}\le C\exp(-c''\sqrt n).
 \end{split}
\]
To see the second inequality, fix \(i\in I_0\) and condition on
\(\mathcal D,Q_{-i}\). All other factors are then fixed, and
Step~4 bounds the conditional expectation of \(1-c\ind_{B_i}\)
by \(1-c'd\) for some \(c'>0\). We can therefore bound the factors
one at a time without assuming independence among the \(Q_i\).
The last inequality follows from \(|I_0|d\ge c\sqrt n\).

\proofstep{6}{Simultaneous exclusion of alternative sign vectors}
On \(\mathcal B_n\), there are at most \(p^k\) ordered tuples
\(J\) of \(k\) distinct indices in \(E\). By Step~2, each admits
at most \(C_k n^{3k/2}\) candidates, all determined by \(\mathcal D\).
Applying the union bound conditional on \(\mathcal D\) with the
estimate in Step~5 and taking expectations, we obtain, as
\(n\to\infty\) with \(k\) fixed and \(p=O(n)\),
\[
 \begin{aligned}
 &\Pp\bigl\{|E|<k\ \text{or }\
   \mathcal U_E(J)\ne\mathcal A_{E,s_E}(J)
   \text{ for some }J\bigr\}\\
 &\qquad\le \Pp(\mathcal B_n^c)+C_k p^k n^{3k/2}e^{-c\sqrt n}=o(1).
 \end{aligned}
\]
\section{Residual and score bounds}
\label{sec:windows-proof}
Assumption~\ref{ass:proportional}\textup{(c)} gives
\(\|\beta\|^2/n\to\kappa\int b^2\Pi(\dd b)\) as \(n\to\infty\), but the score bound
uses only boundedness of this sequence. We retain
parts~\textup{(a)--(b)} and assume that the deterministic signal
\(\beta\) satisfies, for some fixed \(B_0\),
\begin{equation}
 \|\beta\|^2/n\le B_0 .
 \label{eq:energy}
\end{equation}

Fix a deterministic tuple \(S=(j_1,\ldots,j_q)\) of distinct
indices. After deleting these columns and retaining the response
\(Y\), let \(\widehat b^{[-S]}\) denote the Lasso estimator,
\(A\) its active set and \(r^{[-S]}\) its residual. These quantities
are measurable with respect to \(\cH_S=\sigma(X_{-S},Y)\).
The \(i\)th entry of \(Q=X_S^\top r^{[-S]}\) is the score of
column \(j_i\). For \(R>0\) and \(e\in\{-1,1\}^q\), let
\(\mathcal W_{S,e}(R)=\{\|Q-\lambda e\|_\infty\le R/n\}\).

\begin{theorem}
\label{thm:windows}
Under Assumption~\ref{ass:proportional}\textup{(a)--(b)}, there are \(c_0,c,C>0\) such
that, for every deterministic tuple \(S\) of distinct indices and
every deterministic signal, we have
\begin{equation}
 \Pp\{\|r^{[-S]}\|<c_0\sqrt n\}\le Ce^{-cn}.
 \label{eq:reslower}
\end{equation}
If \eqref{eq:energy} also holds, then for any deterministic
intervals \(I_1,\ldots,I_q\) with \(q=|S|\) we have
\begin{equation}
 \Pp\{Q_i\in I_i,\ 1\le i\le q\}
 \le C_q\prod_{i=1}^q|I_i|+Ce^{-cn}.
 \label{eq:window}
\end{equation}
\end{theorem}
For fixed \(\lambda>0\) and any \(\sigma_*>0\), the constants in
\eqref{eq:reslower} and \eqref{eq:window} can be chosen uniformly for
\(\sigma\ge\sigma_*\), with \(B_0\) fixed in \eqref{eq:window}.

\subsection{Lower bound on the residual norm}
Fix \(0<\eta<1\). Given \(X\), the projection of \(Y\)
onto \(\col(X_B)^\perp\) has \(d\ge(1-\eta)n\) independent Gaussian coordinates
of variance \(\sigma^2\) for \(|B|\le\eta n\). The maximal density
times the ball volume is at most
\((u^2n/2)^{d/2}/\Gamma(1+d/2)\le(u\sqrt{en/d})^d\). Thus for
sufficiently small fixed \(u>0\),
\[
 \Pp\{\min_{|B|\le\eta n}\|(I-P_B)Y\|\le u\sigma\sqrt n\mid X\}
 \le 2^p(u\sqrt{e/(1-\eta)})^{(1-\eta)n}\le e^{-cn}.
\]
With \(\eta=1/2\) this bounds \(\|r^{[-S]}\|\) below by
\(u\sigma_*\sqrt n\) when \(|A|<n/2\). Otherwise KKT gives
\(\lambda\sqrt{n/2}\le\|X\|_{\op}\|r^{[-S]}\|\).
Section~\ref{sec:uniform-proof} now proves \eqref{eq:reslower}
simultaneously for all deletions. The score bound applies separately
to each deterministic tuple.

\subsection{Conditional law of the deleted columns}
\label{sec:posterior}
Here \(S\) is fixed before observing \(X,Y\), and \(q=|S|\) may
grow with \(n\). The \(n\)-dimensional error vector in the reduced regression,
\(\varepsilon_S=Y-X_{-S}\beta_{-S}=X_S\beta_S+\varepsilon\),
is independent of \(X_{-S}\) and has independent
\(N(0,\sigma_S^2)\) entries with \(\sigma_S^2=\sigma^2+\|\beta_S\|^2/n\).
Since \(\cH_S=\sigma(X_{-S},\varepsilon_S)\) and row \(i\) of \(X_S\) satisfies
\(\Cov((X_S)_{i\cdot}^\top,(\varepsilon_S)_i)=\beta_S/n\),
Gaussian regression gives
\begin{equation}
 \begin{split}
 \E[X_S\mid\cH_S]
 &=\frac{\varepsilon_S\beta_S^\top}{n\sigma_S^2},\\
 \Cov(\operatorname{vec}X_S\mid\cH_S)
 &=\frac1n\Sigma_S\otimes I_n,
 \end{split}
 \label{eq:posterior}
\end{equation}
where \(\operatorname{vec}\) stacks the columns of a matrix,
\(\otimes\) denotes the Kronecker product and
\(\Sigma_S=I_q-\beta_S\beta_S^\top/(n\sigma_S^2)\).
Since \(r^{[-S]}\) is \(\cH_S\)-measurable, the score vector
\(Q\) is conditionally Gaussian with mean and covariance matrix
given by
\begin{equation}
 \E[Q\mid\cH_S]
 =\frac{\varepsilon_S^\top r^{[-S]}}{n\sigma_S^2}\beta_S,\qquad
 \Cov(Q\mid\cH_S)
 =\frac{\|r^{[-S]}\|^2}{n}\Sigma_S .
 \label{eq:scorecov}
\end{equation}

By \eqref{eq:energy}, we have
\begin{equation}
 \Sigma_S\succeq\frac{\sigma^2}{\sigma_S^2}I_q
 \succeq\frac{\sigma^2}{\sigma^2+B_0} I_q .
 \label{eq:sigma-lower}
\end{equation}
On the event \(\cR_S=\{\|r^{[-S]}\|\ge c_0\sqrt n\}\in\cH_S\)
from \eqref{eq:reslower}, the covariance bounds in
\eqref{eq:scorecov} and \eqref{eq:sigma-lower} yield
\[
 \sup_{w\in\R^q}p_{Q\mid\cH_S}(w)
 \le\left(\frac{2\pi c_0^2\sigma_*^2}{\sigma_*^2+B_0}\right)^{-q/2}
 \le C_q.
\]
Integrating the conditional density over \(\prod_{i=1}^q I_i\)
on \(\cR_S\) and bounding \(\Pp(\cR_S^c)\) by \eqref{eq:reslower}
proves \eqref{eq:window}.
\hfill\(\square\)

\paragraph*{Events measurable with respect to the reduced data}
For any \(\mathcal E\in\cH_S\), the uniform density bound on
\(\cR_S\) and the volume \((2R/n)^q\) of the score window give
\begin{equation}
 \begin{split}
 \Pp(\mathcal W_{S,e}(R)\cap\mathcal E)
 &\le \E\bigl[\ind_{\mathcal E\cap\cR_S}
       \Pp(\mathcal W_{S,e}(R)\mid\cH_S)\bigr]+\Pp(\cR_S^c)\\
 &\le C_{q,R}n^{-q}\Pp(\mathcal E)+Ce^{-cn}.
 \end{split}
 \label{eq:bufferweight}
\end{equation}
For fixed \(k\ge1\), if \(|A|\ge k\), draw an ordered tuple \(J_A\)
of \(k\) distinct indices uniformly from \(A\) using randomization
independent of \((X,Y)\). Set \(J_A=\varnothing\) if \(|A|<k\).
Given \(\cH_S\), \(J_A\) is independent of \(X_S\), so conditioning
further on \(J_A\) leaves the score density unchanged.
Thus \eqref{eq:bufferweight} holds also on \(\cF_S=\sigma(X_{-S},Y,J_A)\).

For fixed \(q\) and \(R>0\), measure errors at the scale of the score window by
\[
 \nu_{S,e}(\mathcal E)=n^q\Pp\{\mathcal E\cap\mathcal W_{S,e}(R)\}.
\]
These finite measures have uniformly bounded mass by \eqref{eq:window}.
For \(\mathcal E\in\cF_S\), \eqref{eq:bufferweight} implies that
\(\Pp(\mathcal E)=o(1)\) gives \(\nu_{S,e}(\mathcal E)=o(1)\),
uniformly in \(S\) whenever the premise holds uniformly.
\subsection{Small active coefficients and sign constraints at the sampled indices}
\label{sec:support-positive}
\begin{proposition}
\label{prop:deletion}
Under Assumption~\ref{ass:proportional}\textup{(a)--(b)} and \eqref{eq:energy}, for
\(0<\epsilon\le1\), we have
\begin{equation}
 \E\#\{j:0<|\widehat b_j|\le\epsilon\}
 \le Cp\epsilon+Cpe^{-cn}.
 \label{eq:smallcoef}
\end{equation}
For a target index \(J\) sampled uniformly from \(E\) given \(X,Y\)
and every fixed \(\underline\rho,R>0\), we have
\begin{equation}
 \Pp\{\sqrt n|\widehat b_J|\le R,\ |E|\ge\underline\rho n\}
 \le C_{\underline\rho} R/\sqrt n+Ce^{-cn}.
 \label{eq:own}
\end{equation}
Both bounds hold uniformly for \(\sigma\ge\sigma_*>0\), as in
Theorem~\ref{thm:windows}.
\end{proposition}

\begin{proof}
With \(\widehat b_j\) held fixed, the remaining coefficients solve
the Lasso problem with design \(X_{-j}\) and response
\(Y-X_j\widehat b_j\). By Lasso duality \cite{WPY15},
\(r^{[-j]}\) and \(r\) are therefore the projections of \(Y\)
and \(Y-X_j\widehat b_j\), respectively, onto
\(\{u:\|X_{-j}^\top u\|_\infty\le\lambda\}\).
Since this projection is nonexpansive and \(X_j^\top r=\lambda s_j\)
for \(j\in E\), we have
\begin{equation}
 |X_j^\top r^{[-j]}-\lambda s_j|
 \le\|X_j\|\cdot\|r^{[-j]}-r\|
 \le\|X_j\|^2|\widehat b_j|.
 \label{eq:deletion}
\end{equation}
On \(\{\|X\|_{\op}\le\varsigma_+\}\), a coefficient with
\(0<|\widehat b_j|\le\epsilon\) thus forces the score \(X_j^\top r^{[-j]}\)
to lie within \(\varsigma_+^2\epsilon\) of \(\lambda\) or \(-\lambda\).
Applying \eqref{eq:window} to these two deterministic intervals
and using the operator norm bound in Section~\ref{sec:uniform-proof} gives
\(\Pp\{0<|\widehat b_j|\le\epsilon\}\le C\epsilon+Ce^{-cn}\),
which upon summation over \(j\) proves \eqref{eq:smallcoef}.

Uniform sampling and \eqref{eq:smallcoef} give
\[
 \Pp\{|\widehat b_J|\le\epsilon,\ |E|\ge\underline\rho n\}
 \le\frac{\E\#\{j:0<|\widehat b_j|\le\epsilon\}}{\underline\rho n}
 \le C_{\underline\rho}\epsilon+Ce^{-cn}.
\]
Taking \(\epsilon=R/\sqrt n\le1\) gives \eqref{eq:own}, with
\(C_{\underline\rho}\ge1\) covering all \(R>0\).
\end{proof}

\paragraph*{Several targets}
On \(\Omega_n\), moving from zero within \(B_R\) changes each target
coefficient by at most \(R\|V_E^{1/2}\|_{\op}/\sqrt n\le R/(\varsigma_-\sqrt n)\)
by Lemma~\ref{lem:cell}. Under Assumption~\ref{ass:proportional},
summing \eqref{eq:own} over the \(k\) uniformly sampled indices thus
bounds the probability that any target hyperplane meets \(B_R\) by
\(\Pp(\Omega_n^c)+O(n^{-1/2})=o(1)\) for fixed \(k,R\).
\section{Lasso asymptotics}
\label{sec:macro-proof}
The conditional mean and covariance in \eqref{eq:scorecov} depend on
\(\varepsilon_S^\top r^{[-S]}/(n\sigma_S^2)\) and \(\|r^{[-S]}\|^2/n\),
respectively. To accommodate the noise variance \(\sigma_S^2\)
of the reduced regression in Section~\ref{sec:posterior}, we allow
the variance in the following theorem to depend on \(n\).

The coefficients \(\beta_j\) are deterministic throughout this
appendix. As in Section~\ref{sec:macro}, we use independent auxiliary
variables \(B\sim\Pi\) and \(Z\sim N(0,1)\) to describe the limiting
law. Write \(\widehat B=\soft(B+\tau Z;\vartheta)\) and
\(\operatorname{clip}(w;c)=w-\soft(w;c)\), with clipping applied
coordinatewise to vectors.

\begin{theorem}
\label{thm:macro}
Under Assumption~\ref{ass:proportional}, the calibration equations
\eqref{eq:state} have a unique solution with \(\tau,\vartheta>0\)
and \(0<\rho<1\). For this solution, the random joint empirical
distribution of the coefficients, estimates and scores satisfies, as \(n\to\infty\),
\begin{equation}
 W_2\left(\frac1p\sum_{j=1}^p\delta_{(\beta_j,\widehat b_j,X_j^\top r)},
  \mathcal L\bigl(B,\widehat B,
       (1-\rho)\operatorname{clip}(B+\tau Z;\vartheta)\bigr)\right)\pto0.
 \label{eq:jointmacro}
\end{equation}
As \(n\to\infty\), the active set size and the residual satisfy
\begin{equation}
 \frac{|E|}{n}\pto\rho,\qquad
 \frac{\|r\|^2}{n}\pto(1-\rho)^2\tau^2,\qquad
 \frac{\eps^\top r}{n\sigma^2}
       -\left(1-\frac{|E|}{n}\right)\xrightarrow{L_2}0.
 \label{eq:macrores}
\end{equation}
The same conclusions hold if \(\eps\sim N(0,\sigma_n^2I_n)\) is
independent of \(X\) and \(\sigma_n\to\sigma>0\) deterministically as \(n\to\infty\).
In this case the calibration equations and \eqref{eq:macrores} use
the limiting value \(\sigma\).
\end{theorem}

The active fraction follows from \eqref{eq:jointmacro} by the
open and closed set argument in Section~\ref{sec:macro}.

\subsection{Calibration and state evolution}
Each solution of \eqref{eq:state} specifies an approximate message
passing (AMP) recursion. We prove uniqueness by recovering
\(\tau,\vartheta\) from two limits of the same Lasso estimate.
The initialization below also covers \(\Pi=\delta_0\).

\proofstep{1}{Conditioning on the noise}
For the indexing in \cite{BM11}, extract from each subsequence one
with \(p\) strictly increasing and fill any gaps preserving
\(n/p\to1/\kappa\) and empirical \(W_2\) convergence to \(\Pi\).
Take independent designs across dimensions and, independently,
one iid standard normal sequence \(g\). With
\(\eps=\sigma_n(g_1,\ldots,g_n)^\top\), the strong law and
\(\sigma_n\to\sigma\) give almost sure empirical \(W_2\) convergence
to \(N(0,\sigma^2)\). Condition on any such \(g\).

\proofstep{2}{Fixed point of the variance recursion}
Set \(\vartheta=\chi\tau\) with \(\chi>0\). Write
\(H_\chi(u)=\E[(\soft(u+Z;\chi)-u)^2]\) and
\(a_\chi(u)=\Pp\{|u+Z|\le\chi\}\).
Differentiating gives \(H_\chi'(u)=2u a_\chi(u)\), since the
derivative of the error is \(-\ind_{\{|u+Z|<\chi\}}\) almost surely
and the error is bounded in magnitude by \(|Z|+\chi\). By homogeneity and
integration, the variance equation is \(w=F_\chi(w)\) for \(w=\tau^2\),
where
\[
 \begin{aligned}
 F_\chi(w)&=\sigma^2+\kappa w\E H_\chi(B/\sqrt w)\\
 &=\sigma^2+\kappa w H_\chi(0)
       +2\kappa\E\int_0^{|B|} u a_\chi(u/\sqrt w)\dd u .
 \end{aligned}
\]
The last term is between zero and \(\kappa\E B^2\).
As \(a_\chi\) decreases on \([0,\infty)\), the second line shows
that \(F_\chi\) increases. By the first line, since
\(H_\chi(u)\) increases with \(|u|\), \(F_\chi(w)/w\) decreases strictly from infinity to
\(\kappa H_\chi(0)\). Thus a positive fixed point exists precisely
when \(\kappa H_\chi(0)<1\). It is unique and iteration from any
positive start converges monotonically to it. Write it as
\(\tau(\chi)^2\), so that
\[
 \sigma^2\le\tau(\chi)^2\{1-\kappa H_\chi(0)\}
       \le\sigma^2+\kappa\E B^2 .
\]

\proofstep{3}{Calibration for a fixed penalty}
Local boundedness by Step~2, dominated convergence and uniqueness
give continuity of \(\tau(\chi)\) on this domain. The penalty
\[
 \lambda(\chi)=\chi\tau(\chi)
   \bigl[1-\kappa\Pp\{|B/\tau(\chi)+Z|>\chi\}\bigr]
\]
is continuous since the Gaussian convolution has a density, and
tends to infinity as \(\chi\to\infty\) since \(\tau(\chi)\ge\sigma\).
Integration by parts gives
\(H_\chi(0)=\Pp\{|Z|>\chi\}-\chi\E(|Z|-\chi)_+\).
For \(\kappa\le1\), the domain is \((0,\infty)\) and
\(1-H_\chi(0)\sim4\varphi(0)\chi\) as \(\chi\downarrow0\), so
Step~2 gives \(\chi\tau(\chi)\to0\).
For \(\kappa>1\), \(H_\chi(0)=\E(|Z|-\chi)_+^2\) decreases strictly
from one to zero. At the lower endpoint
\(\kappa H_{\chi_0}(0)=1\), we have \(\tau(\chi)\to\infty\) as
\(\chi\downarrow\chi_0>0\), and
\[
 \lim_{\chi\downarrow\chi_0}\frac{\lambda(\chi)}{\chi\tau(\chi)}
 =1-\kappa\Pp\{|Z|>\chi_0\}
 =-\kappa\chi_0\E(|Z|-\chi_0)_+<0 .
\]
Thus every \(\lambda>0\) is attained.

\proofstep{4}{The AMP recursion}
Fix any \(\chi\) giving this penalty. Then \(\tau=\tau(\chi)\),
\(\vartheta=\chi\tau\) and \(\rho=1-\lambda/\vartheta\in(0,1)\)
solve \eqref{eq:state}. Set \(c=1\) if \(\Pi=\delta_0\) and \(c=0\)
otherwise. This ensures \(\E(c-B)^2>0\) without perturbing the
response. Step~2 gives
\[
 \tau_0^2=\sigma^2+\kappa\E(c-B)^2,\quad
 \tau_{t+1}^2=F_\chi(\tau_t^2),\quad \tau_t\longrightarrow\tau\quad(t\to\infty).
\]
Starting from \(b^0=c\mathbf1_p,\ z^0=Y-Xb^0\), iterate
\[
 \begin{aligned}
 u^t&=b^t+X^\top z^t,\qquad b^{t+1}=\soft(u^t;\chi\tau_t),\\
 z^{t+1}&=Y-Xb^{t+1}+\varrho_{t+1}z^t,\qquad
 \varrho_{t+1}=|\supp(b^{t+1})|/n .
 \end{aligned}
\]

\proofstep{5}{Joint state evolution}
Apply \cite[Theorem~2 and Lemma~1(b)--(c), arXiv:1001.3448]{BM11} with aspect
ratio \(n/p\to1/\kappa\), initial error \(b^0-\beta\) and Lipschitz
maps \(f_{t+1}(h,b)=\soft(b-h;\chi\tau_t)-b\) and
\(g_t(a,w)=a-w\), taking the soft-threshold derivative to be zero at
the thresholds. In their notation \(q^t=b^t-\beta\),
\(h^{t+1}=\beta-u^t\) and \(m^t=-z^t\).
Step~1 and \(\|b^0-\beta\|^2/p\to\E(c-B)^2>0\) verify the moment
and initialization conditions for pseudo-Lipschitz tests of order two.

For each fixed number of steps, the joint empirical law of the
input errors \(u^t-\beta\) converges almost surely to the law of
a centered Gaussian sequence \((Z_t)\) independent of \(B\). Put
\(\mathsf{Q}_0=c-B\) and \(\mathsf{Q}_{t+1}=\soft(B+Z_t;\chi\tau_t)-B\).
The inner product limits for \(q^t,m^t\) give
\[
 \lim_{p\to\infty}\frac{(z^s)^\top z^t}{n}
 =\E[Z_s Z_t]=\sigma^2+\kappa\E[\mathsf{Q}_s\mathsf{Q}_t],
 \qquad \E Z_t^2=\tau_t^2 .
\]
Indeed the Gaussian inputs of \(g_t\) are independent of the noise,
and \(\mathsf{Q}_0\) is affine in \(B\), so the same tests cover
products with the initial error. The second-moment matrices of
\((\mathsf{Q}_0,\ldots,\mathsf{Q}_t)\) are positive definite by
induction. If this holds at \(t\), the covariance above is positive
definite through \(t\). Given \(B,Z_0,\ldots,Z_{t-1}\), \(Z_t\) then
has full support, so \(\mathsf{Q}_{t+1}\) has positive conditional variance.

For each fixed \(t\ge1\), almost surely given \(g\) as \(p\to\infty\),
\[
 \begin{gathered}
 \frac1p\sum_{j=1}^p\delta_{(\beta_j,u_j^{t-1},b_j^t)}
 \xrightarrow[W_2]{\mathrm{a.s.}}
 \mathcal L\bigl(B,B+\tau_{t-1}Z,
       \soft(B+\tau_{t-1}Z;\chi\tau_{t-1})\bigr),\\
 \varrho_t\xrightarrow{\mathrm{a.s.}}
 \kappa\Pp\{|B+\tau_{t-1}Z|>\chi\tau_{t-1}\},\qquad
 \frac{\|z^t\|^2}{n}\xrightarrow{\mathrm{a.s.}}\tau_t^2.
 \end{gathered}
\]
A countable convergence-determining class of bounded Lipschitz
tests and the squared norm give \(W_2\) convergence. The support
fraction follows by thresholding \(u^{t-1}\), whose limit has a density.

Replacing \(p/n\) in \(\varrho_t=(p/n)|\supp(b^t)|/p\) by \(\kappa\)
gives the same limits at each fixed step. Indeed, differences in the
iterates remain \(o(\sqrt n)\) in norm by induction, using bounded
\(\|X\|_{\op}\), Lipschitz thresholding and a vanishing fraction of
changed threshold decisions since the input limit has no threshold atoms.

\subsection{From the AMP iterates to the Lasso solution}
Return to the subsequence along which \(p\) increases strictly.
Given \(g\), state evolution holds almost surely for all fixed
iterations. By summability, the bounds of Lemma~\ref{lem:gap}
also hold eventually for the fixed constants below.
In iterated limits we take \(n\to\infty\) first, then \(t\to\infty\).

\proofstep{1}{Differences of consecutive iterates}
For each \(t\ge1\), joint state evolution gives
\[
 D_t:=\E[(Z_t-Z_{t-1})^2]
 =\kappa\E[(\mathsf{Q}_t-\mathsf{Q}_{t-1})^2]
 =\lim_{n\to\infty}\frac{\|b^t-b^{t-1}\|^2}{n}
 =\lim_{n\to\infty}\frac{\|z^t-z^{t-1}\|^2}{n}.
\]
Write \(L=\limsup_{t\to\infty}D_t<\infty\). Along a subsequence
with \(D_{t+1}\to L\), take \(D_t\to x\le L\). The Gaussian pair
\((Z_t,Z_{t-1})\) then converges to \((U,V)\) with common variance
\(\tau^2\) and \(\E[(U-V)^2]=x\), independently of \(B\).
Using the continuous covariance square root to couple the pairs in
\(L_2\), and writing \(f(u)=\soft(B+u;\vartheta)\), we get
\(L=\kappa\E[(f(U)-f(V))^2]\) by Lipschitz continuity.

Given \(B\) and \((U+V)/2\), the half-difference \((U-V)/2\)
remains \(N(0,x/4)\) and \(f(U)-f(V)\) is odd in it. The conditional
Gaussian Poincar\'e inequality \cite{vH16} and symmetry give
\[
 L\le\frac{\kappa x}{4}\E[(f'(U)+f'(V))^2]
 \le\kappa x\Pp\{|B+U|>\vartheta\}=\rho x\le\rho L .
\]
This holds trivially if \(x=0\). Since \(\rho<1\), \(D_t\to0\).

\proofstep{2}{The KKT residual}
Using the soft-thresholding update, define a subgradient at \(b^t\)
and the associated KKT residual by
\[
 \psi^t=\frac{\lambda}{\chi\tau_{t-1}}(u^{t-1}-b^t)
     \in\lambda\partial\|b^t\|_1,\qquad
 \xi^t=\psi^t-X^\top(Y-Xb^t).
\]
Substituting the AMP recursion as in \cite{BM12} gives
\[
 \begin{aligned}
 \xi^t
 ={}&\frac{\lambda}{\chi\tau_{t-1}}(b^{t-1}-b^t)
       +X^\top(z^{t-1}-z^t)\\
 &+\left(\frac{\lambda}{\chi\tau_{t-1}}+\varrho_t-1\right)
                    X^\top z^{t-1}.
 \end{aligned}
\]
By Step~1 and boundedness of \(\|X\|_{\op}\), the first two terms
divided by \(\sqrt n\) have norms with limit superior at most
\(C\sqrt{D_t}\) as \(n\to\infty\). In the iterated limit,
\(\|z^{t-1}\|/\sqrt n\) tends to \(\tau\) and the coefficient of
\(X^\top z^{t-1}\) tends to \(\lambda/\vartheta+\rho-1=0\).
Thus \(\lim_{t\to\infty}\limsup_{n\to\infty}\|\xi^t\|/\sqrt n=0\).

\proofstep{3}{Distance to the Lasso solution}
For \(b\in\R^p\) and \(\psi\in\lambda\partial\|b\|_1\), put
\[
 h=\widehat b-b,\quad \xi=\psi-X^\top(Y-Xb),\quad
 D=\{j:|\psi_j|\ge(1-\gamma)\lambda\},\qquad 0<\gamma<1.
\]
Suppose \(|D|\le\bar\rho n\) and work on the spectral event
in \eqref{eq:coarse} for \(\bar\rho+\epsilon<1\), with
\(\epsilon>0\) fixed. Since \(b_{D^c}=0\), comparing the objective at
\(\widehat b\) and \(b\) and using the subgradient inequality on \(D\)
gives
\[
 \tfrac12\|Xh\|^2+\lambda\gamma\|h_{D^c}\|_1
 \le -\xi^\top h\le\|\xi\|\|h\|.
\]
Enlarge \(D\) to \(D'\) by adding the \(\lfloor\epsilon n\rfloor\)
largest entries of \(|h|\) outside \(D\), or all if fewer remain.
Each remaining entry is at most \(\|h_{D^c}\|_1/\lfloor\epsilon n\rfloor\)
in absolute value, hence \(\|h_{(D')^c}\|\le C\|h_{D^c}\|_1/\sqrt n\)
for large \(n\). Applying the spectral bounds to \(X_{D'}\) and \(X\)
yields
\[
 \|h\|\le C\bigl(\|Xh\|+\|h_{(D')^c}\|\bigr)
 \le C\sqrt{\|\xi\|\|h\|}+C\|\xi\|\|h\|/\sqrt n .
\]
Thus \(\|\widehat b-b\|\le C'\|\xi\|\) whenever
\(C\|\xi\|/\sqrt n\le 1/2\), with constants independent of \(b,\psi,n\).

For \(b^t,\psi^t\), the set \(D\) comprises the indices with
\(|u_j^{t-1}|\ge(1-\gamma)\chi\tau_{t-1}\). By state evolution
and continuity at the thresholds, the iterated limit of \(|D|/n\) is
\(\kappa\Pp\{|B+\tau Z|\ge(1-\gamma)\vartheta\}\).
This tends to \(\rho<1\) as \(\gamma\downarrow0\).
Choose \(\rho<\bar\rho<1\), then \(\gamma\) small enough for the
limit to lie below \(\bar\rho\). The bound and Step~2 give
\[
 \lim_{t\to\infty}\limsup_{n\to\infty}
 \frac{\|\widehat b-b^t\|}{\sqrt p}=0.
\]

\proofstep{4}{Uniqueness of calibration}
Step~5 below proves the \(W_2\) limit for each fixed solution without
using uniqueness. It determines
the limits of \(\|\widehat b-\beta\|^2/p\) and \(\|\widehat b\|_1/p\)
as \((\tau^2-\sigma^2)/\kappa\) and \(\E|\soft(B+\tau Z;\vartheta)|\).
For two candidate solutions these limits must agree for the same
estimator. The first fixes \(\tau\), and the second is strictly decreasing
in \(\vartheta\) since \(\Pp\{|B+\tau Z|>\vartheta\}>0\).
\proofstep{5}{Joint empirical distribution and residual norm}
Since
\(\psi^t-X^\top r=\xi^t+X^\top X(\widehat b-b^t)\),
Steps~2--3 and the bound on \(\|X\|_{\op}\) imply
\[
 \lim_{t\to\infty}\limsup_{n\to\infty}
 \frac{\|\widehat b-b^t\|^2+\|X^\top r-\psi^t\|^2}{p}=0.
\]
Pairing the triples with the same index \(j\) bounds the squared
\(W_2\) distance between the empirical law in \eqref{eq:jointmacro}
and that of \((\beta_j,b_j^t,\psi_j^t)\) by the displayed quotient.
For fixed \(t\ge1\), state evolution implies that as \(n\to\infty\)
the latter law converges almost surely in \(W_2\) to
\[
 \mathcal L\left(B,\soft(B+\tau_{t-1}Z;\chi\tau_{t-1}),
 \frac{\lambda}{\chi\tau_{t-1}}
       \operatorname{clip}(B+\tau_{t-1}Z;\chi\tau_{t-1})\right).
\]
Use the same \((B,Z)\) for all \(t\). Since \(\tau_t\to\tau\) as
\(t\to\infty\) and \(\lambda/\vartheta=1-\rho\), dominated convergence
gives convergence in \(L_2\) to the vector in \eqref{eq:jointmacro}.
The triangle inequality for \(W_2\) now gives \eqref{eq:jointmacro}.

For the residual, the AMP recursion gives
\[
 r-(1-\rho)z^t=X(b^t-\widehat b)
    +(\rho-\varrho_t)z^t+\varrho_t(z^t-z^{t-1}).
\]
Combining the bounds on the residual and coefficient differences
in Steps~1 and~3 with state evolution for \(\varrho_t\) and \(z^t\)
yields
\[
 \lim_{t\to\infty}\limsup_{n\to\infty}
 \frac{\|r-(1-\rho)z^t\|}{\sqrt n}=0,\qquad
 \lim_{t\to\infty}\lim_{n\to\infty}\frac{\|z^t\|}{\sqrt n}=\tau .
\]
Thus, for almost every \(g\), as \(n\to\infty\) along the subsequence
with strictly increasing \(p\), the distance in \eqref{eq:jointmacro}
converges to zero and \(\|r\|^2/n\) converges to \((1-\rho)^2\tau^2\),
both almost surely conditional on \(g\).
Integrating over \(g\) gives almost sure convergence under the
coupling, which preserves the law at each \(n\). Since every
subsequence admits such a further subsequence, both limits hold
in probability as \(n\to\infty\) along the original sequence.

\subsection{The residual identity and the effect of column deletion}
\label{sec:deleted-state}
\paragraph*{A second-order Stein identity}
The residual map is nonexpansive with derivative \(I-P_E\) almost
everywhere by the KKT formula on each polyhedral region
\cite{Tib13,TT12df}. Conditional on \(X\), the second-order Stein
identity \cite{BZ21stein} applied to \(z\mapsto r(X\beta+\sigma_n z)\)
gives, since \(I-P_E\) is a projection,
\[
 \E\left[\{\eps^\top r-\sigma_n^2(n-|E|)\}^2\mid X\right]
 =\sigma_n^2\E[\|r\|^2\mid X]
       +\sigma_n^4\E[n-|E|\mid X].
\]
As \(\E\|r\|^2\le\E\|Y\|^2=O(n)\) by comparison with the zero fit,
division by \(n^2\sigma^4\) gives
\(\eps^\top r/(n\sigma^2)-(1-|E|/n)\to0\) in \(L_2\)
using \(\sigma_n\to\sigma>0\).
This completes the proof of Theorem~\ref{thm:macro}.

\paragraph*{Bounds for column deletion}
Section~\ref{sec:transfer-start} uses the following bound for inactive
scores together with \eqref{eq:smallcoef} for active coefficients.

\begin{lemma}
\label{lem:inactivestrip}
Under Assumption~\ref{ass:proportional}\textup{(a)--(b)} and \eqref{eq:energy}, for
\(0<u<\lambda\), we have
\[
 \E\#\{j\notin E:\lambda-u\le |X_j^\top r|\le\lambda\}
 \le Cpu+Cpe^{-cn}.
\]
The constants can be chosen uniformly over deterministic signals that
satisfy \eqref{eq:energy} with the same \(B_0\) and over noise variances
in a fixed compact subinterval of \((0,\infty)\).
\end{lemma}
\begin{proof}
For \(j\notin E\), uniqueness and the KKT conditions give
\(r=r^{[-j]}\). The result follows by applying \eqref{eq:window}
to \(X_j^\top r^{[-j]}\) on \([-\lambda,-\lambda+u]\) and
\([\lambda-u,\lambda]\) and summing over \(j\).
\end{proof}

\begin{corollary}
\label{cor:cavitymacro}
Fix a positive integer \(q\). Under Assumption~\ref{ass:proportional},
for every fixed \(\epsilon>0\) we have
\[
 \lim_{n\to\infty}\sup_{|S|=q}\Pp\left\{
 \begin{aligned}
 &\left|\frac{|A|}{n}-\rho\right|
  +\left|\frac{\varepsilon_S^\top r^{[-S]}}{n\sigma_S^2}-(1-\rho)\right|\\
 &\qquad+\left|\frac{\|r^{[-S]}\|^2}{n}-(1-\rho)^2\tau^2\right|>\epsilon
 \end{aligned}
 \right\}=0,
\]
where the supremum is over deterministic tuples \(S\) of \(q\)
distinct indices and \(A\) is the active set after deleting \(S\).
\end{corollary}
\begin{proof}
By Section~\ref{sec:posterior}, \(\varepsilon_S\) has law
\(N(0,\sigma_S^2I_n)\) independently of \(X_{-S}\).
Uniform integrability of squared coordinates under empirical \(W_2\)
convergence gives \(\max_j\beta_j^2/n\to0\). Thus removing \(q\) columns
preserves the weak and second moment limits and \(\sigma_S^2\to\sigma^2\)
along any deterministic sequence. Apply Theorem~\ref{thm:macro}
to a sequence maximizing the displayed probability.
\end{proof}
\section{A conditional local limit for the deleted columns}
\label{sec:cavity-proof}
Fix \(k,q\) and \(e\in\{-1,1\}^q\). Let \(S=(j_1,\ldots,j_q)\)
be a deterministic tuple of distinct indices, possibly varying with
\(n\). As in Appendix~\ref{sec:windows-proof}, write \(A,r^{[-S]}\)
for the active set and residual of the Lasso for \(X_{-S},Y\).
The scores \(Q=X_S^\top r^{[-S]}\) give the offsets
\(a_i^{\rm del}=n(e_iQ_i-\lambda)\), which may be negative.

Draw \(J_A\) as in Section~\ref{sec:posterior}. For \(|A|\ge k\),
set \(H_A=\eta_AV_A^{-1/2}\), with \(\eta_A,V_A\) from \eqref{eq:frame}
for \(A,J_A\) in place of \(E,J\). Otherwise, for \(n\ge k\), take any
fixed \(n\times k\) matrix \(H_A\) with orthonormal columns.
This choice is immaterial since Corollary~\ref{cor:cavitymacro} and
\eqref{eq:bufferweight} give \(\nu_{S,e}\{|A|<k\}=o(1)\) for each
fixed \(R>0\). Set \(G=(G_1,\ldots,G_q)=\sqrt n H_A^\top X_S\).
Conditioning on \(\cF_S\) fixes \(H_A\) and preserves the law
of \(X_S\) in \eqref{eq:posterior}.

\begin{theorem}
\label{thm:cavitylocal}
Under Assumption~\ref{ass:proportional}, suppose that
\(\beta_{j_i}\to b_i\in\R\) as \(n\to\infty\) for each \(1\le i\le q\).
Then, as \(n\to\infty\), for every fixed
\(\Phi\in C_c(\R^q\times(\R^k)^q)\) we have
\begin{equation}
 n^q\E[\Phi(a^{\rm del},G\diag(e))\mid\cF_S]
 \xrightarrow{L_1}
 \left\{\prod_{i=1}^q f_{b_i}(e_i\lambda)\right\}
 \int\Phi(x,g)\dd x\gamma_k^{\otimes q}(\dd g).
 \label{eq:cavitylocaleq}
\end{equation}
\end{theorem}

\subsection{Scores and normal vectors at the selection thresholds}
\proofstep{1}{Projection onto the span of the weight vectors}
Fix \(0<\rho_-<\rho<\rho_+<1\). By Corollary~\ref{cor:cavitymacro}
and Lemma~\ref{lem:gap}, with probability tending to one,
\(\rho_-n\le |A|\le\rho_+n\) and
\(\|K_A\|_{\op}+\|K_A^{-1}\|_{\op}\le C\).
On this event, for every \(\cH_S\)-measurable \(\zeta\in\R^n\),
\begin{equation}
 \E[\|H_A^\top\zeta\|^2\mid\cH_S]
 \le\|K_A\|_{\op}\frac{k}{|A|}
       \|K_A^{-1}X_A^\top\zeta\|^2
 \le\frac{Ck}{|A|}\|\zeta\|^2.
 \label{eq:cavityframeenergy}
\end{equation}
Indeed, \(H_A^\top\zeta=V_A^{-1/2}\eta_A^\top\zeta\) with
\(V_A^{-1}\preceq\|K_A\|_{\op}I_k\), and \(\eta_A^\top\zeta\)
samples the entries of \(K_A^{-1}X_A^\top\zeta\) with conditional
inclusion probability \(k/|A|\). The second inequality follows from
\(\|K_A^{-1}X_A^\top\|_{\op}^2=\|K_A^{-1}\|_{\op}\).

\proofstep{2}{Joint Gaussian density at the threshold}
Write \(r_*=r^{[-S]}\). Since \(\|r_*\|+\|\varepsilon_S\|=O_{\Pp}(\sqrt n)\),
\eqref{eq:cavityframeenergy} gives
\(\|H_A^\top r_*\|+\|H_A^\top\varepsilon_S\|=O_{\Pp}(1)\).
Conditionally on \(\cF_S\), the pair \((Q,\operatorname{vec}G)\) is Gaussian.
By \eqref{eq:posterior},
\[
 \E[G\mid\cF_S]=\frac{H_A^\top\varepsilon_S\beta_S^\top}{\sqrt n\sigma_S^2},
 \qquad
 \Cov(\operatorname{vec}G,Q\mid\cF_S)
 =\Sigma_S\otimes(H_A^\top r_*/\sqrt n).
\]
Both vanish in probability, while the conditional covariance of
\(\operatorname{vec}G\) is \(\Sigma_S\otimes I_k\to I_{kq}\).
By \eqref{eq:scorecov} and Corollary~\ref{cor:cavitymacro}, the limiting
score law has independent coordinates with densities \(f_{b_i}\).
The joint covariance is therefore nonsingular with probability tending
to one. On this event the conditional density of \((Q,G\diag(e))\) converges
in probability uniformly on compact sets to the product of the
score densities and the standard Gaussian density.

\proofstep{3}{Integration}
Substitute \(Q=\lambda e+\diag(e)x/n\), with absolute Jacobian determinant \(n^{-q}\),
and integrate against \(\Phi(x,g)\) on its compact support to obtain
\eqref{eq:cavitylocaleq} in probability. For \(\|x\|_\infty\le R\)
on this support, the score density bound of Section~\ref{sec:posterior}
bounds the scaled expectation on \(\cR_S\) by
\(C_q(2R)^q\|\Phi\|_\infty\), even for singular joint laws.
The \(L_1\) contribution from the complement is bounded by
\(n^q\|\Phi\|_\infty\Pp(\cR_S^c)=o(1)\) by \eqref{eq:reslower}.
The same marginal argument for \(q=1\) gives
\(n\Pp\{\lambda<e_1Q_1\le\lambda+u/n\}\to uf_{b_1}(e_1\lambda)\) for fixed \(u>0\).
\hfill\(\square\)

\subsection{Uniformity over bounded signal coordinates}
\label{sec:local-uniform}
For fixed \(0\le M_0<\infty\), the \(L_1\) error in
\eqref{eq:cavitylocaleq} with \(b_i\) replaced by \(\beta_{j_i}\)
tends to zero uniformly over \(S\) with \(\|\beta_S\|_\infty\le M_0\).
Otherwise, along a subsequence there would be tuples with errors
bounded away from zero. By compactness, \(\beta_S\) converges along
a further subsequence, contradicting Theorem~\ref{thm:cavitylocal}
and continuity of \(b\mapsto f_b(e_i\lambda)\).
\section{Restoring the deleted columns}
\label{sec:transfer}
Take \(q,k,e,\Phi\) as in Section~\ref{sec:local-comparison} and
extend \(\Phi\) by zero whenever any offset is nonpositive.
We compare the contribution \(\mathcal T_{S,e}\) of the tuple
\(S\) in the full model with the quantity
\(\Phi(a^{\rm del},G\diag(e))\) of Appendix~\ref{sec:cavity-proof}.
Both vanish unless the scores after deletion satisfy
\(\|Q-\lambda e\|_\infty\le R/n\) for a sufficiently large fixed
\(R\) (Step~1 of the proof of Theorem~\ref{thm:fulltransfer}).
On this event \(\mathcal W_{S,e}(R)\), we must control the
effect of restoring \(S\) on the active set and signs outside \(S\).

\begin{theorem}
\label{thm:fulltransfer}
Fix \(q,k,e,\Phi\) as above. Under Assumption~\ref{ass:proportional},
for each fixed \(0\le M_0<\infty\) we have, as \(n\to\infty\),
\begin{equation}
 \sup_{S:\|\beta_S\|_\infty\le M_0}
 n^q\left|\E\mathcal T_{S,e}
      -\E\Phi(a^{\rm del},G\diag(e))\right|\longrightarrow0 ,
 \label{eq:S-transfer}
\end{equation}
where an empty supremum is taken as zero. Uniformly over all \(S\),
without restriction on \(\beta_S\), we have
\begin{equation}
 \E|\mathcal T_{S,e}|\le C_{q,\Phi}n^{-q}.
 \label{eq:fulluniformbound}
\end{equation}
The constants may depend on the model parameters and the bounds in
\eqref{eq:fulllocalization}, but not on \(S\).
\end{theorem}

\subsection{Stability outside the deleted columns}
\label{sec:transfer-start}
If restoring \(S\) preserves the active set and signs outside
\(S\), the active KKT equalities imply \(X_A^\top(r-r^{[-S]})=0\).
Projecting the residual difference onto \(\col(X_A)^\perp\)
and writing \(D=X_S^\top(I-P_A)X_S\), we obtain
\[
 \begin{aligned}
 r-r^{[-S]}&=-(I-P_A)X_S\widehat b_S,\\
 X_S^\top r&=Q-X_S^\top(I-P_A)X_S\widehat b_S=Q-D\widehat b_S.
 \end{aligned}
\]
The KKT conditions on \(S\) thus reduce to those of a Lasso
problem in \(q\) variables. For \(D\succ0\), let
\[
 u=\arg\min_{b\in\R^q}
 \{\tfrac12b^\top Db-Q^\top b+\lambda\|b\|_1\}.
\]
Substituting \(u\) into the KKT equalities on \(A\) with the
signs from the reduced model gives the candidate
\begin{equation}
 \widehat b_S=u,\quad
 \widehat b_A=\widehat b_A^{[-S]}-K_A^{-1}X_A^\top X_Su,\quad
 \widehat b_{(A\cup S)^c}=0.
 \label{eq:main-reducedcert}
\end{equation}
If \(A=\varnothing\), only the first and last equalities apply.
When \(D\) is not positive definite, we set \(u=0\) by convention
and do not use \eqref{eq:main-reducedcert}.

\begin{proposition}
\label{prop:backgroundstability}
Under Assumption~\ref{ass:proportional}, fix \(0<R<\infty\) and
\(0\le M_0<\infty\). On \(\mathcal W_{S,e}(R)\), except on an event
of probability \(o(n^{-q})\) as \(n\to\infty\), uniformly over \(S\) with
\(\|\beta_S\|_\infty\le M_0\), the unique Lasso solution for the full design satisfies
\eqref{eq:main-reducedcert} and retains the active set \(A\) and
its signs outside \(S\).
\end{proposition}

\begin{proof}
When \(D\succ0\), the candidate in \eqref{eq:main-reducedcert}
satisfies the full KKT conditions \cite{Wai09} provided it preserves the signs
on \(A\) and the inactive inequalities outside \(A\cup S\).
To verify both properties, we compare the perturbations caused by
restoring the columns with the corresponding margins after deletion.
We let \(n\to\infty\) with \(R\) and \(M_0\) fixed. All probability
bounds are uniform over \(S\) with
\(\|\beta_S\|_\infty\le M_0\).

\proofstep{1}{KKT margins after column deletion}
Define \(\mathcal B_S\in\cH_S\) by the conditions
\[
 \begin{gathered}
 \rho_-n\le |A|\le\rho_+n-q,\qquad
 \|X_{-S}\|_{\op}\le\varsigma_+,\qquad
 \lambda_{\min}(K_A)\ge\varsigma_-^2,\\
 \|r^{[-S]}\|\ge c_0\sqrt n,\qquad \|\varepsilon_S\|\le C\sqrt n,\\
 \min_{j\in A}|\widehat b_j^{[-S]}|>n^{-5/4},\qquad
 \min_{j\notin A\cup S}(\lambda-|X_j^\top r^{[-S]}|)>n^{-5/4}.
 \end{gathered}
\]
Take empty minima as \(+\infty\), \(c_0\) from Theorem~\ref{thm:windows}
and \(C\) sufficiently large. The first two lines hold with high
probability by Corollary~\ref{cor:cavitymacro}, Lemma~\ref{lem:gap},
\eqref{eq:reslower} and Gaussian concentration. The probability of
failure in the last line is \(O(n^{-1/4})\) by \eqref{eq:smallcoef}
and Lemma~\ref{lem:inactivestrip}, since deletion preserves
\eqref{eq:energy} and \(\sigma_S^2\in[\sigma^2,\sigma^2+B_0]\).
Thus \eqref{eq:bufferweight} gives \(\nu_{S,e}(\mathcal B_S^c)=o(1)\).

\proofstep{2}{Perturbations of the coefficients and scores}
On \(\mathcal B_S\), condition only on \(\cH_S\). By \eqref{eq:posterior},
\(X_S=M+n^{-1/2}Z\Sigma_S^{1/2}\) in law for a standard Gaussian
matrix \(Z\), with \(\|M\|_{\F}\le C/\sqrt n\) and
\(\|\Sigma_S-I_q\|_{\op}\le C/n\). For
\(L=K_A^{-1}X_A^\top\) or \(X_{(A\cup S)^c}^\top(I-P_A)\),
the changes to coefficients and scores are \(-LX_Su\).
Both matrices have bounded operator norm, so the probability
that any row of \(LX_S\) has norm above \(n^{-3/8}\) is
at most \(Cn\exp(-cn^{1/4})\) by Gaussian tails.

\proofstep{3}{Gram matrix of the residualized columns}
For each unit vector \(a\) in \(\R^q\), the conditional distribution of
\(\|(I-P_A)Z\Sigma_S^{1/2}a\|^2/(a^\top\Sigma_S a)\)
is \(\chi^2_{n-|A|}\). Adding \(M\) changes
\(\|(I-P_A)n^{-1/2}Z\Sigma_S^{1/2}a\|\) by at most \(C/\sqrt n\). By chi-square concentration and a fixed
\(1/4\)-net in dimension \(q\), the conditional probability of
\(\|D-(1-|A|/n)I_q\|_{\op}>\delta/2\) is at most
\(C_\delta e^{-c_\delta n}\) for any fixed \(\delta>0\) and all large \(n\).
Both error bounds remain \(o(1)\) after multiplication by \(n^q\).
By Corollary~\ref{cor:cavitymacro} and \eqref{eq:bufferweight},
\(\nu_{S,e}\{\bigl\lvert |A|/n-\rho\bigr\rvert>\delta/2\}=o(1)\).
Step~1 and \(v^{-1}=1-\rho\) now give
\begin{equation}
 \Pp\{\mathcal W_{S,e}(R),\ \|D-v^{-1}I_q\|_{\op}>\delta\}
 =o(n^{-q}).
 \label{eq:curvature}
\end{equation}

\proofstep{4}{Verification of the KKT conditions}
On \(\mathcal W_{S,e}(R)\), exclude the exceptional events
in Steps~1--3 with \(\delta=1/(2v)\). Then
\(D\succeq (2v)^{-1}I_q\), so the KKT condition
\(Q-Du\in\lambda\partial\|u\|_1\) gives
\[
 \frac{\|u\|^2}{2v}\le u^\top Du
 =u^\top Q-\lambda\|u\|_1
 \le\frac{R}{n}\|u\|_1 ,
 \qquad \|u\|\le\frac{2v\sqrt q R}{n}.
\]
The candidate residual \(r^{[-S]}-(I-P_A)X_Su\) leaves the scores
on \(A\) unchanged and gives scores \(Q-Du\) on \(S\). By Step~2,
each change in a coefficient on \(A\) or a score outside \(A\cup S\)
is bounded by \(n^{-3/8}\|u\|=O(n^{-11/8})\). For all sufficiently
large \(n\), this is less than the margin \(n^{-5/4}\) in Step~1.
The candidate therefore preserves
the signs on \(A\) and the inactive inequalities outside \(A\cup S\),
so it satisfies the full KKT conditions. The Lasso solution is
almost surely unique \cite{Tib13}.
\end{proof}

\subsection{Offsets and normal vectors after restoring the columns}
Suppose \eqref{eq:main-reducedcert} holds with \(D\succ0\),
\(E=A\cup S\), \(\sign(\widehat b_S)=e\) and \(|A|\ge k\).
Taking the same \(k\) indices \(J=J_A\) in the two regressions,
we obtain by block inversion
\[
 (K_E^{-1})_{SS}=D^{-1},\qquad
 (K_E^{-1})_{SJ}=-D^{-1}X_S^\top\eta_A,\qquad
 V_E=V_A+\eta_A^\top X_SD^{-1}X_S^\top\eta_A.
\]
By the definitions of \(G,H_A\) in Appendix~\ref{sec:cavity-proof} and the KKT equalities on \(S\),
\(X_S^\top\eta_A=n^{-1/2}G^\top V_A^{1/2}\) and
\(n\widehat b_S=D^{-1}\diag(e)a^{\rm del}\).
Using \(V_E^{1/2}\omega_j=V_E^{-1/2}(K_E^{-1})_{Jj}\) from
Lemma~\ref{lem:cell} in \eqref{eq:observed-marks} yields
\begin{equation}
 \begin{aligned}
 V_E&=V_A+\frac1n V_A^{1/2}GD^{-1}G^\top V_A^{1/2},\\
 a_{n,j_i}&=\frac{e_i[D^{-1}\diag(e)a^{\rm del}]_i}{(D^{-1})_{ii}},\\
 g_{n,j_i}&=\frac{e_i V_E^{-1/2}V_A^{1/2}
                         [GD^{-1}]_{\cdot i}}{(D^{-1})_{ii}} .
 \end{aligned}
 \label{eq:main-blockidentities}
\end{equation}

On \(\Omega_n\), if \(\|D-v^{-1}I_q\|_{\op}\le\delta\le1/(2v)\),
then \(D^{-1}=vI_q+O(\delta)\) and
\(\varsigma_+^{-2}I_k\preceq V_A\preceq V_E\preceq\varsigma_-^{-2}I_k\).
For bounded \(G\), the first identity gives \(V_E-V_A=O(n^{-1})\),
so smoothness of the inverse square root on positive definite
matrices yields \(V_E^{-1/2}V_A^{1/2}=I_k+O(n^{-1})\).
Since the diagonal entries of \(D^{-1}\) are bounded away from
zero and its off-diagonal entries are \(O(\delta)\), the last two
identities give, for bounded \(a^{\rm del}\) and \(G\),
\begin{equation}
 \max_i|a_{n,j_i}-a_i^{\rm del}|+\max_i\|g_{n,j_i}-e_iG_i\|
 \le C(\delta+n^{-1}).
 \label{eq:main-displacement}
\end{equation}
For fixed bounds on \(a^{\rm del}\) and \(G\), the constant is
uniform in \(n\) and \(0<\delta\le1/(2v)\).
A bound on the normal vectors \(g_{n,j_i}\) in turn bounds \(G\),
since solving the last identity in \eqref{eq:main-blockidentities}
for \(G\) gives
\[
 G=V_A^{-1/2}V_E^{1/2}
   \bigl[e_1(D^{-1})_{11}g_{n,j_1},\ldots,e_q(D^{-1})_{qq}g_{n,j_q}\bigr]D.
\]

\subsection{Proof of Theorem~\ref{thm:fulltransfer}}
\proofstep{1}{A common score window}
Since \(r\) is also the Lasso residual for response
\(Y-X_S\widehat b_S\) and design \(X_{-S}\), nonexpansiveness in
the response gives, as in \eqref{eq:deletion},
\(\|r^{[-S]}-r\|\le\|X_S\widehat b_S\|\).
To express this bound in terms of the offsets, we use the formula for
\(a_{n,j}\) in \eqref{eq:observed-marks}, which is independent of the
choice of \(J\) and applies to all \(j\in E\). On \(\Omega_n\),
if \(S\subseteq E\) and \(\sign(\widehat b_S)=e\), then
\(n|\widehat b_j|=a_{n,j}(K_E^{-1})_{jj}\le a_{n,j}/\varsigma_-^2\)
for each \(j\in S\). The active KKT equalities therefore give
\begin{equation}
 |Q_i-\lambda e_i|
 \le\|X_{j_i}\|\cdot\|X_S\widehat b_S\|
 \le\frac{\varsigma_+^2\sqrt q}{n\varsigma_-^2}\max_{j\in S}a_{n,j}.
 \label{eq:reverse-window}
\end{equation}
By compact support of \(\Phi\), we can thus fix \(R<\infty\) so that
both \(\mathcal T_{S,e}\) and \(\Phi(a^{\rm del},G\diag(e))\)
vanish outside \(\mathcal W_{S,e}(R)\).
Thus \eqref{eq:window} gives, uniformly over all \(S\),
\[
 \E|\mathcal T_{S,e}|
 \le\|\Phi\|_\infty\Pp(\mathcal W_{S,e}(R))
 \le C_{q,\Phi}n^{-q},
\]
which proves \eqref{eq:fulluniformbound}.

\proofstep{2}{Selection among the restored columns}
Assume \(\|\beta_S\|_\infty\le M_0\) and fix \(0<\delta\le1/(2v)\).
By the proof of Proposition~\ref{prop:backgroundstability} and
\eqref{eq:curvature}, outside a set of uniformly \(o(1)\)
\(\nu_{S,e}\)-measure in the window, we have
\(\mathcal B_S\), \eqref{eq:main-reducedcert},
\(\|D-v^{-1}I_q\|_{\op}\le\delta\) and \(\|u\|\le2v\sqrt qR/n\).
Selection and signs outside \(S\) are unchanged, so
\(\rho_-n\le |A|\le |E|\le |A|+q\le\rho_+n\).
The spectral exception in Lemma~\ref{lem:gap} has measure at most
\(Cn^qe^{-cn}=o(1)\), so we may also assume \(\Omega_n\).

Since \(\|D\|_{\op}\le v^{-1}+\delta\),
we have \(Q_i-(Du)_i=e_i\lambda+O(n^{-1})\), so the active KKT
equalities force every nonzero \(u_i\) to have sign \(e_i\)
for large \(n\). If \(u_i=0\), the KKT inequality
\(|Q_i-(Du)_i|\le\lambda\) implies
\[
 a_i^{\rm del}=n(e_iQ_i-\lambda)
 \le n e_i(Du)_i
 = n e_i[(D-v^{-1}I_q)u]_i
 \le 2v\sqrt q R\delta.
\]
In this case \(j_i\notin E\), so \(\mathcal T_{S,e}=0\).
Since the support of \(\Phi\) is a compact subset of
\((0,\infty)^q\times(\R^k)^q\), the upper bound on \(a_i^{\rm del}\)
also implies \(\Phi(a^{\rm del},G\diag(e))=0\) for sufficiently
small \(\delta\).

\proofstep{3}{Comparison on common target tuples}
By Step~2 only \(E=A\cup S\) with \(\sign(\widehat b_S)=e\) remains.
Given \(X,Y\), the probability that \(J\) avoids \(S\) is
\(\binom{|A|}{k}/\binom{|A|+q}{k}=1-O(n^{-1})\).
Conditional on avoidance, \(J\) has the law of \(J_A\).

Use the same tuple for both evaluations of \(\Phi\).
If either is nonzero, compact support bounds \(G\) directly or via
\eqref{eq:main-blockidentities}. Since \(\|a^{\rm del}\|_\infty\le R\),
\eqref{eq:main-displacement} bounds the distance between arguments by
\(C(\delta+n^{-1})\). Let \(\omega_\Phi\) denote the modulus of
continuity of the zero extension. Averaging over the tuple and
integrating against \(\nu_{S,e}\), whose mass is bounded, gives by Step~1
\[
 n^q\left|\E\mathcal T_{S,e}-\E\Phi(a^{\rm del},G\diag(e))\right|
 \le C\{\omega_\Phi(C(\delta+n^{-1}))+n^{-1}\}+o(1).
\]
The last term bounds the contribution of the exceptions in Step~2,
uniformly in \(S\) for fixed \(\delta\). Letting \(n\to\infty\) and
then \(\delta\downarrow0\) proves \eqref{eq:S-transfer}.
\hfill\(\square\)

\subsection{Proof of Theorem~\ref{thm:local-limit}}
\label{sec:local-proof}
The zero extension of \(\Phi\) is continuous and compactly supported.
Take expectations in \eqref{eq:cavitylocaleq} using the uniform \(L_1\)
limit in Section~\ref{sec:local-uniform} and apply \eqref{eq:S-transfer}
to obtain \eqref{eq:local-limit}. The unrestricted bound is
\eqref{eq:fulluniformbound}.\hfill\(\square\)
\section{Proofs of Theorems~\ref{thm:poisson}, \ref{thm:cell}, \ref{thm:information} and Corollary~\ref{cor:coverage-fraction}}
\label{sec:poisson-proof}

\Needspace{7\baselineskip}
\subsection{Proof of Theorem~\ref{thm:poisson}}
\label{sec:poisson-moment-proof}
We treat the marked and unmarked processes together. Write \(M_n\)
for either process, \(\nu\) for its proposed limiting intensity in
Theorem~\ref{thm:poisson} and \(\Omega_n\) for the event in
\eqref{eq:fulllocalization}.

\proofstep{1}{Factorial moment measures}
For fixed \(q\) and compactly supported continuous functions \(\psi_i\)
on the point space, summing over distinct atom indices in order gives
\begin{equation}
 \E\left[\ind_{\Omega_n}\sum_{z_1,\ldots,z_q\in M_n}^{\ne}
          \prod_{i=1}^q\psi_i(z_i)\right]
 \longrightarrow \prod_{i=1}^q\int\psi_i\,\dd\nu .
 \label{eq:factorial}
\end{equation}
First take \(\psi_i=\Phi_i(x,g)h_i(e,b)\) with \(\Phi_i\in C_c\) and
\(h_i\) bounded continuous (\(h_i=1\) without marks). For
\(\Phi=\prod_i\Phi_i(x_i,g_i)\), the left side is
\(\sum_{S,e}\E\mathcal T_{S,e}\prod_i h_i(e_i,\beta_{j_i})\).
On \(\|\beta_S\|_\infty\le M_0\) the errors in \eqref{eq:local-limit}
sum to \(O(p^q)o(n^{-q})=o(1)\). The remaining tuples contribute at most
\(Cn^{-q}q p^{q-1}\#\{j:|\beta_j|>M_0\}\le C'/M_0^2\)
in absolute value to either side of the approximation, by
Theorem~\ref{thm:local-limit}, boundedness of \(f_b\) and \eqref{eq:energy}.
Let \(M_0\to\infty\) after \(n\to\infty\).
Including repeated indices at cost \(O(n^{-1})\) factors the leading
sum. For each sign \(e\), weak convergence gives
\[
 \frac{1}{n}\sum_{j=1}^p f_{\beta_j}(e\lambda)h_i(e,\beta_j)
 \longrightarrow \kappa\int f_b(e\lambda)h_i(e,b)\Pi(\dd b).
\]
Summing over signs and multiplying by \(\int\Phi_i(x,g)\dd x\gamma_k(\dd g)\)
gives the \(i\)th factor in \eqref{eq:factorial}.
For general \(\psi_i\), linear interpolation in \(b\) for each sign
gives uniform approximation by finite sums of products on a common
compact support. The summed error is bounded by a constant times the
uniform error, using the product case with a \(C_c\) majorant of the
support indicator in the \((x,g)\) coordinates.

\proofstep{2}{The Laplace functional}
For \(0\le\chi\in C_c\), independently retain each point \(z\) of
\(\ind_{\Omega_n}M_n\) with probability \(1-e^{-\chi(z)}\).
For fixed \(j\), \eqref{eq:factorial} with \(q=j\) gives the limit of
the \(j\)th inclusion--exclusion term for retaining no points as
\((-a)^j/j!\), where \(a=\int(1-e^{-\chi})\dd\nu\). The Bonferroni
bounds through orders \(2r+1\) and \(2r\) converge to the corresponding
partial sums. Since \(\Pp(\Omega_n^c)=o(1)\), letting \(r\to\infty\)
gives \(\E\exp\{-\int\chi\dd M_n\}\to e^{-a}\).
Using \(q=1\) and a continuous compactly supported majorant of each
compact set indicator in \eqref{eq:factorial} shows that the counts
on compact sets are tight. This gives tightness in the vague topology
\cite[Theorem~4.10]{Kal17}, and the Laplace functional identifies every
limit as Poisson with intensity \(\nu\).
\hfill\(\square\)

\subsection{Constraints meeting a fixed ball}
\label{app:rawcount}
The set \(\{(x,g):0<x\le R\|g\|\}\) of hyperplanes meeting \(B_R\)
is not compact. To apply \eqref{eq:fullPPP} on a compact window,
we bound contributions from small offsets and large normals.
For fixed \(R>0\), \(L\ge1\) and \(\epsilon>0\),
\begin{equation}
 \limsup_{n\to\infty}\Pp\left\{\begin{array}{l}
   \exists (x,g)\in N_n:\ x\le R\|g\|,\\
   \hfill x<\epsilon\ \text{or}\ \|g\|>L
 \end{array}\right\}\le C\epsilon+C_R/L .
 \label{eq:full-normal-tail}
\end{equation}
On \(\Omega_n\), \(a_{n,j}\ge\varsigma_-^2n|\widehat b_j|\),
so \eqref{eq:smallcoef} bounds the probability of any offset below
\(\epsilon\) on this event by \(C\epsilon+Cne^{-cn}\).
Also, for each \(j\in E\), averaging \eqref{eq:observed-marks}
over \(J\), with zero contribution for \(j\in J\), gives
\[
 \E[\ind_{\{j\notin J\}}\|g_{n,j}\|^2\mid X,Y]
 \le n\varsigma_+^6\frac{k}{|E|}
              \sum_{\ell\in E}(K_E^{-1})_{j\ell}^2\le C_k .
\]
Here \(V_E^{-1}\preceq\varsigma_+^2 I_k\),
\((K_E^{-1})_{jj}\ge\varsigma_+^{-2}\),
\(\|K_E^{-1}\|_{\op}\le\varsigma_-^{-2}\) and \(|E|\ge\rho_-n\).
On a shell \(u<\|g_{n,j}\|\le2u\), intersection with \(B_R\)
requires \(n|\widehat b_j|\le 2Ru/\varsigma_-^2\).
Conditional Markov's inequality followed by \eqref{eq:smallcoef}
therefore bounds the probability of such an intersection on \(\Omega_n\) by
\[
 \frac{C_k}{u^2}\E\#\{j\in E:n|\widehat b_j|\le 2Ru/\varsigma_-^2\}
 \le C_R/u,\qquad u\ge1 ,
\]
using \(p=O(n)\) when \(2Ru/\varsigma_-^2>n\).
Sum over \(u=2^m L\), \(m\ge0\), and use \(\Pp(\Omega_n^c)=o(1)\)
to obtain \eqref{eq:full-normal-tail}.

\subsection{Proof of Theorem~\ref{thm:cell}}
\label{sec:complete-cells}
\proofstep{1}{Reciprocal radii}
For \(u\ne0\) and \(t\ge0\), the half-space inequalities give
\[
 tu\in\mathcal Z\quad\Longleftrightarrow\quad t\le1/h(u),
 \qquad h(u)=\sup_{(x,g)\in N}\frac{(g^\top u)_+}{x}.
\]
We use \(1/0=\infty\) for an unbounded ray and set an empty supremum
to zero. Define \(h_n\) by the same formula using \(N_n\) together with
the \(k\) target constraints, extending \eqref{eq:observed-marks} to
\(j\in J\). Set \(h_n=0\) if \(|E|<k\).
For \(|E|\ge k\), \eqref{eq:cell-closed} gives
\(tu\in\sqrt n V_E^{-1/2}(\mathcal A_E-T)\) exactly when \(t\le1/h_n(u)\).

\proofstep{2}{Convergence on the unit sphere}
A hyperplane missing \(B_R\) contributes at most \(1/R\) to the
supremum in every unit direction. Almost surely only finitely many
limiting hyperplanes meet each \(B_R\), since their mean count is
\(\Lambda R\int\|g\|\gamma_k(\dd g)\). Thus \(h\) is a uniform limit
on the sphere of finite maxima of continuous functions.

Fix \(R>0\), \(L\ge1\), \(0<\epsilon<RL\). Let \(h_n^*,h^*\) use only
atoms of \(N_n,N\), respectively, in \([\epsilon,RL]\times B_L\).
Since \(N\) is simple and has no boundary atoms almost surely,
vague convergence at such a configuration matches the finitely many
atoms in the window with converging atoms, by counting in disjoint
small neighborhoods. Each term then converges uniformly on the sphere
since \(x\ge\epsilon\). Thus \eqref{eq:fullPPP} gives \(h_n^*\dto h^*\)
in the supremum norm. By \eqref{eq:full-normal-tail} and
Section~\ref{sec:support-positive},
\[
 \limsup_{n\to\infty}\Pp\{\|h_n-h_n^*\|_\infty>1/R\}
 \le C\epsilon+C_R/L .
\]
Indeed, an omitted hyperplane meeting \(B_R\) must be a target
constraint or have \(x<\epsilon\) or \(\|g\|>L\).
For \(h,h^*\) the corresponding probability is at most
\(\Lambda\epsilon+\Lambda R\int_{\|g\|>L}\|g\|\gamma_k(\dd g)\).
Taking \(\epsilon\downarrow0\), \(L\to\infty\) for each \(R\), then
\(R\to\infty\), gives \(h_n\dto h\) in \(C(\mathbb S^{k-1})\).

\proofstep{3}{From radii to sets}
Almost surely the infinitely many independent Gaussian normals have
directions dense on the sphere, since each nonempty open set in a
countable base has positive probability. Thus \(h\) is everywhere
positive on the sphere and has positive minimum. It follows that
\(\mathcal Z\) is compact with zero in its interior, and that
\(\Pp(\mathcal C_n)=\Pp\{\min_{\|u\|=1}h_n(u)>0\}\to1\).
Reciprocation is continuous at \(h\) in the supremum norm, and the
Hausdorff distance is bounded by the uniform difference of radii
by comparison along each ray. Using \(B_1\) on \(\mathcal C_n^c\)
therefore gives \(\mathcal Z_n\dto\mathcal Z\). Multiplying by
\(V_E^{1/2}\pto\sqrt v I_k\) on \(\mathcal C_n\) gives the second
limit in \eqref{eq:rawcell} by \eqref{eq:calibration}.

\proofstep{4}{Stationarity and isotropy}
Assign each hyperplane an independent fair sign in
\((s,w)=\pm(x,g)/\|g\|\). By spherical symmetry and \(x=|s|\|g\|\),
the intensity is uniform probability on the sphere times
\((\Lambda/2)\int\|g\|\gamma_k(\dd g)\,\dd s\).
Translation by \(a\) adds \(w^\top a\) to \(s\), preserving
Lebesgue measure for each \(w\). This identifies \(\mathcal Z\) as the
zero cell of a stationary isotropic Poisson hyperplane tessellation
\cite{SW08,HugSchneider19,HugSchneider24}.

\proofstep{5}{Facet-defining constraints}
By Step~3 the outer radius is tight. Choose \(R\) large and then
\(\epsilon\) small and \(L\) large. With arbitrarily high probability
for large \(n\), the cell lies in \(B_R\) and all hyperplanes meeting
\(B_R\) come from the window in Step~2. Its count is tight by
\eqref{eq:fullPPP}, so \(O_{\Pp}(1)\) constraints define facets.
On this event intersected with \(\Omega_n\), \eqref{eq:observed-marks}
gives \(\epsilon/\varsigma_+^2\le n|\widehat b_j|\le RL/\varsigma_-^2\)
for all their indices.

\proofstep{6}{The two endpoints}
For \(k=1\), \eqref{eq:rawcell} gives joint convergence of the endpoints
since \(\Pp(\mathcal C_n^c)\to0\), even allowing infinite endpoints
there. In \(\sqrt v\mathcal Z\) the two signs of \(g\) give independent
Poisson processes of crossings, each with mean count
\(\Lambda u\int_0^\infty g\gamma_1(\dd g)/\sqrt v=c_\Lambda u\)
within distance \(u>0\). The first distances are independent exponentials,
so their sum has the gamma law in \eqref{eq:rawendpoint}.
\hfill\(\square\)

\subsection{Uniform approximation and Fisher information}
\label{sec:flattening}
Write \(\TV(P,Q)=\sup_B|P(B)-Q(B)|\) over measurable sets \(B\).
For the total variation limit, use \(\Unif(B_1)\) in place of
\(\Unif(\mathcal A_E)\) off \(\mathcal C_n\).

\begin{theorem}
\label{thm:information}
Under Assumption~\ref{ass:proportional}, for fixed \(k\) as \(n\to\infty\),
\begin{equation}
 \TV\bigl(\mathcal L_\theta(T\mid\mathcal G),\Unif(\mathcal A_E)\bigr)\pto0 .
 \label{eq:information}
\end{equation}
\end{theorem}

\begin{proof}
On \(\mathcal C_n\), write \(t=T+h\in\mathcal A_E\). By
Theorem~\ref{thm:cell}, \(\sup_t\|h\|=O_{\Pp}(n^{-1/2})\).
Since \(T-\theta=O_{\Pp}(1)\) by Section~\ref{sec:heuristics}
and \(V_E\pto vI_k\), \eqref{eq:conditional-law} gives uniformly in \(t\)
\[
 \log\frac{p_\theta(t\mid\mathcal G)}{p_\theta(T\mid\mathcal G)}
 =-\frac{h^\top V_E^{-1}\{2(T-\theta)+h\}}{2\sigma^2}
 =O_{\Pp}(n^{-1/2}).
\]
Comparing the density to its average \(1/\operatorname{Vol}(\mathcal A_E)\)
proves \eqref{eq:information} since \(\Pp(\mathcal C_n)\to1\).
For \(k=1\), boundedness of \(\mathsf R_n\) gives
\(\Var_\theta(\mathsf R_n\mid\mathcal G)\pto1/12\).
On \(\mathcal C_n\),
\(\mathcal I_\theta=W_n^2\Var_\theta(\mathsf R_n\mid\mathcal G)/(\sigma^2V_E)^2\).
Thus \eqref{eq:rawendpoint} and \(V_E\pto v\) yield
Proposition~\ref{prop:retained-information}.
\end{proof}

\subsection{Joint endpoint limits, coverage and interval lengths}
\label{sec:pair-proof}
The \(k\)th moments of the proportion covered and of the empirical
distribution function of length both involve \(k\) targets sampled
from the same active set. We use the sections of the common region
described in Section~\ref{sec:geometry}.

\begin{proposition}
\label{prop:pair}
Suppose that Assumption~\ref{ass:proportional} holds and fix \(k\ge1\).
For \(i=1,\ldots,k\), let \(\Delta_i^-\) and \(\Delta_i^+\) be
the distances from the origin to the boundary of \(\sqrt v\mathcal Z\)
in the negative and positive directions along the \(i\)th coordinate
axis, respectively. Then, as \(n\to\infty\), we have in \([0,\infty]^{2k}\)
\[
 \bigl(\sqrt n\{T(J_i)-L_n(J_i)\},\sqrt n\{U_n(J_i)-T(J_i)\}\bigr)_{i=1}^k
 \dto \bigl(\Delta_i^-,\Delta_i^+\bigr)_{i=1}^k .
\]
For \(k=2\), write \(a_\pm=\max\{\pm a,0\}\) and let
\(g=(g_1,g_2)\sim\gamma_2\). For \(u_1,\ldots,u_4\ge0\), taking
the expectation over this single vector gives
\begin{equation}
 \begin{split}
 &\Pp\{\Delta_1^->u_1,\Delta_1^+>u_2,\Delta_2^->u_3,\Delta_2^+>u_4\}\\
 &\qquad=\exp\Bigl[-\Lambda v^{-1/2}\E\max\bigl\{u_1(g_1)_-, u_2(g_1)_+,
                                   u_3(g_2)_-, u_4(g_2)_+\bigr\}\Bigr].
 \end{split}
 \label{eq:pair-survival}
\end{equation}
\end{proposition}

\proofgroup{Proof of Proposition \ref{prop:pair} (endpoint distances)}
\begin{proof}[Proof of Proposition~\ref{prop:pair}]
\proofstep[4]{1}{Joint convergence of the endpoint distances}
By Section~\ref{sec:geometry}, changing \(T(J_i)\) by \(a/\sqrt n\)
moves \(z\) from zero to \(a u_{n,i}\), where
\(u_{n,i}=V_E^{1/2}e_i/(V_E)_{ii}\pto e_i/\sqrt v\)
by \eqref{eq:calibration} and \(e_i\) is the \(i\)th coordinate vector.
Thus on \(\mathcal C_n\) the rescaled distances are
\(1/h_n(\pm u_{n,i})\). By Steps~2--3 of Section~\ref{sec:complete-cells},
positive homogeneity and continuity of evaluation in both function
and direction, they converge jointly in law to
\(\sqrt v/h(\pm e_i)=\Delta_i^\pm\).

\proofstep[4]{2}{The joint survival function}
For \(k=2\), all four distances exceed the thresholds exactly when
no atom satisfies
\[
 x\le v^{-1/2}\max\{u_1(g_1)_-,u_2(g_1)_+,u_3(g_2)_-,u_4(g_2)_+\},
\]
since only finitely many hyperplanes meet each bounded ball almost surely.
The Poisson void probability gives \eqref{eq:pair-survival}.
\end{proof}

\Needspace{6\baselineskip}\phantomsection\label{sec:coverage-proof}
\proofgroup{Proof of Corollary \ref{cor:coverage-fraction} (coverage proportion)}
\begin{proof}[Proof of Corollary~\ref{cor:coverage-fraction}]
Conditional on the offsets \(\Xi\) in
Section~\ref{sec:main-results}, attach independent standard
normal marks \(g_{x,i}\) across
\(x\in\Xi\) and \(i\ge1\).
By the marking theorem \cite{LP18}, for each fixed \(k\) the limiting
distances in Proposition~\ref{prop:pair}
and the corresponding relative positions have the representation
\[
 \Delta_i^\pm=\sqrt v\min_{x\in\Xi:\pm g_{x,i}>0}
                     \frac{x}{|g_{x,i}|},\qquad
 \mathsf R^{(i)}=\frac{\Delta_i^-}{\Delta_i^-+\Delta_i^+},
 \quad i=1,\ldots,k .
\]
The rescaled offsets \(\{\Lambda x:x\in\Xi\}\) form a
Poisson process of unit intensity and generate the same
\(\sigma\)-field as \(\Xi\). In these coordinates, the
factor \(\sqrt v/\Lambda\) is common to both distances and
cancels in \(\mathsf R^{(i)}\). Thus, for
\(I_\alpha=[\alpha/2,1-\alpha/2]\), the law of
\(q_\alpha(\Xi)=\Pp\{\mathsf R^{(1)}\in I_\alpha\mid\Xi\}\)
depends only on \(\alpha\). We first consider intervals obtained
by conditioning on the signs.

\proofstep[4]{1}{Estimating the coverage indicators}
On \(\mathcal C_n\), Theorem~\ref{thm:information} bounds
\(|F_n(\theta;T)-\mathsf R_n|\) by the total variation distance
to uniformity, which is \(\oP(1)\). As
\(\Pp(\mathcal C_n^c)=o(1)\) and the limit in \eqref{eq:rawendpoint}
gives no mass to \(\partial I_\alpha\), the two membership indicators
disagree with probability \(o(1)\). By \eqref{eq:ci-exact-roots} and
uniform target sampling this probability is the expected fraction
of disagreements (zero for empty \(E\)), bounding
\(\E|\widehat Q_n-Q_n|\). Removing sign conditioning adds at most
the probability of disagreement in Theorem~\ref{thm:signs}.

\proofstep[4]{2}{Moments of within-sample proportions}
Let \(P_n\) average indicators indexed by \(E\) and determined by \(X,Y\),
with \(P_n=0\) for empty \(E\). Given \(X,Y\) with \(|E|\ge k\),
\(P_n^k\) is the probability of \(k\) successes in uniform draws
with replacement. Sampling without replacement changes this by at most
\(\binom{k}{2}/|E|\), and \(|E|\pto\infty\). If for each fixed \(k\)
the latter indicators converge jointly in law to iid Bernoulli draws
conditional on \(\Xi\) with success probability \(P=P(\Xi)\),
then \(\E P_n^k\to\E P^k\). Hence \(P_n\dto P\) by moment determinacy on \([0,1]\).

For \(\widehat Q_n\), Proposition~\ref{prop:pair} and
\(\Pp\{\mathsf R^{(i)}\in\partial I_\alpha\}=0\) give this joint convergence
with \(P=q_\alpha(\Xi)\). Step~1 gives the same limit for
\(Q_n\) under either procedure. In particular,
\(\E q_\alpha(\Xi)=1-\alpha\), with variance given by
\begin{equation}
 \Var\{q_\alpha(\Xi)\}
 =\Pp\{\mathsf R^{(1)},\mathsf R^{(2)}\in I_\alpha\}-(1-\alpha)^2 .
 \label{eq:coverage-variance}
\end{equation}

\proofstep[4]{3}{A single small offset}
Condition on \(A_\epsilon\), one offset in \((0,\epsilon)\) and
none in \([\epsilon,1]\), of probability \(\Lambda\epsilon e^{-\Lambda}\).
Couple these laws by adjoining \(\epsilon U\) with the same
independent uniform \(U\in(0,1)\) and Gaussian mark to a fixed
marked process above one. The latter has positive finite nearest
crossings on both sides almost surely by local finiteness and the
presence of both signs. Only one distance tends to zero, so
\(\mathsf R^{(1)}\) tends to an endpoint. Bounded convergence gives
\(\E[q_\alpha(\Xi)\mid A_\epsilon]\to0\), proving nonconstancy since
\(\E q_\alpha(\Xi)=1-\alpha>0\).
\end{proof}

Taking the uncovered fraction to be zero for empty \(E\) gives false
coverage-statement rate \(\alpha\Pp(E\ne\varnothing)\) \cite{BY05,FST14}.

\paragraph*{A one-dimensional integral for the limiting variance}
By conditional independence and symmetry under reversal of either axis,
\(\E[(1-q_\alpha(\Xi))^2]=4\Pp\{\Delta_i^+>t\Delta_i^-,\ i=1,2\}\)
with \(t=(2-\alpha)/\alpha\). In \eqref{eq:pair-survival}, the independent
signs of \(g_1,g_2\) select one pair \((i,j)\) uniformly from
\(\{1,2\}\times\{3,4\}\). Since
\(\E\max\{u_i|g_1|,u_j|g_2|\}=
\tfrac12\sum_{\pm}\E|u_i g_1\pm u_j g_2|=
\sqrt{2/\pi}\sqrt{u_i^2+u_j^2}\),
the survival function is \(e^{-H(u)}\) with
\[
 H(u)=\frac{c_\Lambda}{2}\sum_{i=1,2}\ \sum_{j=3,4}\sqrt{u_i^2+u_j^2}.
\]
All four distances are positive and finite almost surely. On this
orthant \(e^{-H}\) is smooth, so its mixed fourth derivative is the
joint density. Integrating first in \(u_2>tu_1,\ u_4>tu_3\) yields
\[
 \Pp\{\Delta_i^+>t\Delta_i^-,\ i=1,2\}
 =\int_0^\infty\int_0^\infty
      (\partial_1\partial_3 e^{-H})(x,tx,y,ty)\dd x\dd y .
\]
Here the derivatives precede substitution, and the upper boundary terms
vanish by exponential decay for fixed \(x,y>0\). Put
\((x,y)=r(\cos\phi,\sin\phi)\). Since \(H\) is homogeneous of degree one,
the integrand including the Jacobian becomes
\(e^{-rH}\{r(\partial_1 H)(\partial_3 H)-\partial_1\partial_3 H\}\)
with all functions evaluated at
\((\cos\phi,t\cos\phi,\sin\phi,t\sin\phi)\).
Integrating in \(r\) gives the variance in \eqref{eq:coverage-variance},
\[
 \Var\{q_\alpha(\Xi)\}
 =4\int_0^{\pi/2}
 \left\{\frac{(\partial_1 H)(\partial_3 H)}{H^2}
             -\frac{\partial_1\partial_3 H}{H}\right\}\dd\phi-\alpha^2 .
\]

\paragraph*{Empirical distribution of interval lengths}
In terms of the distances \(\Delta_i^\pm\) in the proof of
Corollary~\ref{cor:coverage-fraction}, the limiting normalized
length for target \(i\) is
\(D_{\alpha,i}=d_\alpha(\mathsf R^{(i)})/\{c_\Lambda(\Delta_i^-+\Delta_i^+)\}\).
Given \(\Xi\), these lengths have the common distribution
function \(F_{\alpha,\Xi}\).
We set empirical quantiles to zero when the active set is empty.

\begin{corollary}
\label{cor:empirical-length}
Under Assumption~\ref{ass:proportional}, for either equal-tailed interval in
Section~\ref{sec:ci-length} and fixed \(0<\alpha<1\), \(x>0\),
the following statements hold as \(n\to\infty\).
\[
 \widehat F_{n,\alpha}(x)\dto F_{\alpha,\Xi}(x),\qquad
 \E F_{\alpha,\Xi}(x)=\Pp\{D_\alpha\le x\},\qquad
 \Var\{F_{\alpha,\Xi}(x)\}>0.
\]
Almost surely \(F_{\alpha,\Xi}\) is continuous and strictly
increasing on \((0,\infty)\). For fixed \(0<q<1\), we have as \(n\to\infty\)
\[
 \widehat F_{n,\alpha}^{-1}(q)\dto F_{\alpha,\Xi}^{-1}(q),\qquad
 \Pp\{F_{\alpha,\Xi}^{-1}(q)>x\}>0\quad(x>0).
\]
\end{corollary}
\proofgroup{Proof of Corollary \ref{cor:empirical-length} (empirical quantiles)}
\begin{proof}
\proofstep[4]{1}{Convergence of the empirical distribution function}
For fixed \(k\), Proposition~\ref{prop:pair}, \eqref{eq:calibration}
and \eqref{eq:ci-uniform-length-error} give joint convergence of
\(\ell_{n,\alpha}(J_i)/s_n\) to \(D_{\alpha,i}\). The limits have continuous
marginals and are iid given \(\Xi\). Applying Step~2 of the proof of
Corollary~\ref{cor:coverage-fraction} to the indicators of
\(\ell_{n,\alpha}(j)/s_n\le x\) proves the asserted convergence and mean
identity. Theorem~\ref{thm:signs} transfers both to inversion without signs.

\proofstep[4]{2}{The conditional distribution and its quantiles}
For every positive integer \(M\),
\[
 \E\sum_{x\in\Xi}
 \Pp\{\sqrt v x/|g_{x,1}|\le M\mid\Xi\}
 =\Lambda M\sqrt{2/(\pi v)}<\infty .
\]
For almost every \(\Xi\) the sum is finite for all such \(M\).
Both signs occur almost surely, so by Borel--Cantelli the two minima
are attained at distinct points. Each pair of ratios at distinct points
has a joint density. A countable union over pairs therefore gives absolute
continuity of the conditional law of \((\Delta_1^-,\Delta_1^+)\).
Any open rectangle in \((0,M)^2\) contains the ratios at the two smallest
offsets with marks of signs \(-,+\), respectively, with positive probability.
Independently, all remaining ratios exceed \(M\) with positive probability,
since the factors in the infinite product are positive with summable
complements. This proves full support in the positive quadrant.

Changing variables to \(r=\mathsf R^{(1)},w=\Delta_1^-+\Delta_1^+\)
preserves absolute continuity. The continuous function \(d_\alpha(r)/(c_\Lambda w)\)
ranges over \((0,\infty)\) and each level set has planar measure zero,
giving continuity and strict increase of \(F_{\alpha,\Xi}\).
At each continuity point \(x>0\) of the limiting quantile law we thus have
\(\Pp\{F_{\alpha,\Xi}(x)=q\}=0\), so Step~1 gives
\[
 \Pp\{\widehat F_{n,\alpha}^{-1}(q)\le x\}
 =\Pp\{\widehat F_{n,\alpha}(x)\ge q\}+o(1)
 \longrightarrow\Pp\{F_{\alpha,\Xi}^{-1}(q)\le x\}.
\]

\proofstep[4]{3}{Nondegeneracy}
Under the coupling in Step~3 of the proof of
Corollary~\ref{cor:coverage-fraction}, one distance tends to zero
and the other stays positive and finite. By \eqref{eq:ci-shape-boundary}
and symmetry, \(d_\alpha(\mathsf R^{(1)})\to\infty\), hence
\(D_{\alpha,1}\to\infty\) almost surely as \(\epsilon\downarrow0\).
Thus for every fixed \(x>0\),
\[
 \E[F_{\alpha,\Xi}(x)\mid A_\epsilon]
 =\Pp\{D_{\alpha,1}\le x\mid A_\epsilon\}\longrightarrow0.
\]
Since \(A_\epsilon\) has positive probability, for every \(q>0\)
the event \(F_{\alpha,\Xi}(x)<q\) has positive probability.
For \(0<q<1\) this gives the quantile claim, and the variance is
positive since \(\E F_{\alpha,\Xi}(x)=\Pp\{D_\alpha\le x\}>0\)
by \eqref{eq:ci-length-limit}.
\end{proof}
\section{Proofs of Theorems~\ref{thm:ci-length}, \ref{thm:conservative}, \ref{thm:active-only}\textup{(a)}, \ref{thm:sharp-length} and Corollary~\ref{cor:relative-length}}
\label{sec:ci-length-proof}

\subsection{Exact inversion with and without sign conditioning}
\label{sec:exact-inversion}
Under the assumptions of Proposition~\ref{prop:experiment} with \(k=1\) and \(E\ne\varnothing\),
let \(\Pp_m\) denote the \(N(m,\sigma^2 V_E)\) law truncated to
\((L_n,U_n)\) given \(\mathcal G\) or to \(\mathcal U_E(J)\) given \(\mathcal G^0\).
In either case \(\dd\Pp_m/\dd\Pp_0\propto\exp\{mT/(\sigma^2 V_E)\}\).
At any interior \(t\), the cdf \(\Pp_m(T\le t)\) decreases strictly
in \(m\) by monotone likelihood ratio and is continuous by local Gaussian
domination. For \(m>0\) and small \(\epsilon>0\), comparing weights on
\(T\le t\) and \(t+\epsilon<T<t+2\epsilon\) bounds it by
\(C_t e^{-m\epsilon/(\sigma^2V_E)}\). Thus it tends to zero as \(m\to\infty\)
and, by reflection, to one as \(m\to-\infty\). Both confidence limits
are finite and the probability integral transform gives exact coverage
under the respective conditioning.

\subsection{Proof of Theorem~\ref{thm:ci-length}}
\label{sec:length-proof-details}
Section~\ref{sec:exact-inversion} gives exact coverage.
Since \(\mathsf H_0\) is continuous and strictly decreasing in \(w\),
\(w_a(r)\) is continuous on \(0<r<1\). The comparison of roots preceding
\eqref{eq:ci-uniform-length-error} gives, for \(F_n(m;T)=a\)
with \(0<a<1\) on \(\mathcal C_n\),
\begin{equation}
 0\le m-L_n-\frac{\sigma^2 V_E}{W_n}w_a(\mathsf R_n)
 \le \frac{\sigma^2 V_E}{W_n}\delta_n=W_n .
 \label{eq:ci-root-error}
\end{equation}
By \eqref{eq:rawendpoint} and \eqref{eq:calibration}, as \(n\to\infty\),
\begin{equation}
 (\mathsf R_n,\sqrt nW_n,V_E)\dto(\mathsf R,\Delta^-+\Delta^+,v).
 \label{eq:ci-joint-input}
\end{equation}
As \(\Pp(\mathcal C_n)\to1\) and \(W_n/s_n\pto0\),
\eqref{eq:ci-uniform-length-error} and continuous mapping yield the
limit \(D_\alpha\) evaluated in Section~\ref{sec:ci-length}.
Since \(0<d_\alpha(r)<\infty\), the gamma integral gives a continuous,
strictly increasing cdf on \((0,\infty)\), and \(\ell_{n,\alpha}\pto\infty\).
Theorem~\ref{thm:signs} transfers the conclusions to inversion without
signs.\hfill\(\square\)

\subsection{Tail and moments of the limiting length}
Let \(\bar d_\alpha=\log\{(2-\alpha)/\alpha\}\) and write
\(\Gamma(\cdot)\) for the gamma function.
\begin{corollary}
\label{cor:ci-length-tail}
The normalized limit in Section~\ref{sec:ci-length} satisfies
\(x\Pp\{D_\alpha>x\}\to2\bar d_\alpha\) as \(x\to\infty\).
Its positive moments are finite exactly for \(0<\gamma<1\).
In this range they are given by
\[
 \E D_\alpha^\gamma=\Gamma(2-\gamma)\int_0^1d_\alpha(r)^\gamma\dd r .
\]
\end{corollary}
\begin{proof}
\proofstep{1}{Behavior at the endpoints}
As \(r\downarrow0\), we have \(\mathsf H_0(w;r)\to0\) for every
fixed \(w\), which forces \(w_a(r)\to-\infty\) for \(0<a<1\).
The defining equation then gives \(e^{r w_a(r)}=1-a+a e^{w_a(r)}\to1-a\),
so substitution into \eqref{eq:ci-shape-scale} yields
\begin{equation}
 r d_\alpha(r)\longrightarrow\bar d_\alpha\quad(r\downarrow0).
 \label{eq:ci-shape-boundary}
\end{equation}
This agrees with the boundary asymptotics in \cite[Lemma A.4]{KL21}.
At the other endpoint, \((1-r)d_\alpha(r)\to\bar d_\alpha\)
as \(r\uparrow1\), since \(w_a(1-r)=-w_{1-a}(r)\) implies
\(d_\alpha(1-r)=d_\alpha(r)\).

\proofstep{2}{Integration over the limiting width}
By symmetry, continuity and \eqref{eq:ci-shape-boundary},
\(A(u)=u\Pp\{d_\alpha(\mathsf R)>u\}\) is bounded and tends to
\(2\bar d_\alpha\) as \(u\to\infty\). Indeed, near zero bracket
\(rd_\alpha(r)\) by \(\bar d_\alpha\pm\epsilon\).
Conditioning on the independent gamma denominator gives
\(x\Pp\{D_\alpha>x\}=\int_0^\infty A(xg)e^{-g}\dd g\to2\bar d_\alpha\)
by dominated convergence as \(x\to\infty\). This determines the moment
range, and independence gives the formula.
\end{proof}

Under the finite-sample assumptions of Theorem~\ref{thm:ci-length}, for \(E\ne\varnothing\), the sign of \(J\)
bounds the truncation interval on at least one side, so
\(\E[\ell_{n,\alpha}\mid\mathcal G]=\infty\)
by \cite[Proposition~1]{KL21}. The same holds without signs given
\(\mathcal G^0\) whenever only one sign vector is feasible.
Under Assumption~\ref{ass:proportional} this event has probability
tending to one by Theorem~\ref{thm:signs}, hence both unconditional
expectations are infinite for all sufficiently large \(n\).

\subsection{Length and power bounds with the orthogonal component fixed}
\label{sec:lower-bound-proof}
Take \(k=1\). Write \(\Pp_m,\E_m\) for probability and expectation
under \eqref{eq:conditional-law} at mean \(m\), including independent randomization.

\begin{proposition}
\label{prop:any-interval}
Under Assumption~\ref{ass:proportional}, \eqref{eq:short-sets} holds for
confidence sets with measurable graphs and coverage given \(\mathcal G\)
at least \(1-\alpha\) almost surely at each \(m\) on \(E\ne\varnothing\).
Let \(h_n\) be \(\mathcal G\)-measurable with \(h_n/\sqrt n\pto0\).
On \(E\ne\varnothing\), the bound below is uniform over pairs
\((m,\psi)\) with \(0\le\psi\le1\) and \(\E_m[\psi\mid\mathcal G]\le\alpha\)
at the given realization of the conditioning variables.
\begin{equation}
 \E_{m+h_n}[\psi\mid\mathcal G]\le\alpha+\oP(1).
 \label{eq:local-power}
\end{equation}
\end{proposition}

\begin{proof}
On \(\mathcal C_n\), put \(M=|m'-m|W_n/(\sigma^2 V_E)\).
Applying the likelihood ratio argument of Section~\ref{sec:information}
in both directions gives, for every event \(B\),
\begin{equation}
 e^{-M}\Pp_m(B\mid\mathcal G)\le\Pp_{m'}(B\mid\mathcal G)
 \le e^M\Pp_m(B\mid\mathcal G).
 \label{eq:density-ratio}
\end{equation}
For \(m'=m+h_n\), \eqref{eq:ci-joint-input} gives \(M=\oP(1)\), so
integration over the level sets of \(\psi\) proves \eqref{eq:local-power}.
Joint measurability and Fubini give the coverage bound almost surely
for Lebesgue-almost every \(m\). This justifies the integration
following \eqref{eq:short-sets}, where \eqref{eq:density-ratio}
applies to \(\{m\notin\widetilde C_n\}\) with \(m'=\theta\).
\end{proof}

Proposition~\ref{prop:any-interval} extends to \(\mathcal G^0\) because
the laws agree at every mean on the \(\mathcal G^0\)-measurable event
of bounded truncation and a unique feasible sign vector. Its probability
tends to one by Theorems~\ref{thm:cell} and~\ref{thm:signs}.

\subsection{Similar tests and Neyman structure}
\label{sec:neyman-proof}
We work under the assumptions of Proposition~\ref{prop:experiment}
with the same design law for all regression vectors. For asymptotic
statements we impose Assumption~\ref{ass:proportional} at the
true vector \(\beta\). A test is similar at level \(\alpha\)
if its conditional rejection probability under the null equals
\(\alpha\) for every nuisance mean.

\begin{remark}
\label{rem:neyman}
Take \(k=1\) and \(E\ne\varnothing\). Given \(\mathcal S\) or
\(\mathcal S^0\), suppose that almost surely a test of a fixed null
value \(m\) has rejection probability \(\alpha\) for every mean in
\(\col(X)\) with target \(m\). The same equality holds after further
conditioning on \(\Gamma_X\), the projection of \(\Gamma\) onto
\(\col(X)\). Thus \eqref{eq:local-power} applies under this additional
conditioning. Likewise, \eqref{eq:short-sets} holds for confidence
sets with measurable graphs and exact conditional coverage
\(1-\alpha\) given \(\mathcal S\) or \(\mathcal S^0\) almost surely for
every regression vector.
\end{remark}

\proofstep{1}{Reduction to the column space of the design}
For the orthogonal projection \(P_X\) onto \(\col(X)\),
\(X^\top\Gamma_X=X^\top\Gamma\), so the Lasso truncation set is
unchanged and \eqref{eq:conditional-law} holds given \((\mathcal S,\Gamma_X)\).
Given \(X\), the residual \((I-P_X)Y\sim N(0,\sigma^2(I-P_X))\)
is independent of \((P_XY,J)\). Its likelihood ratio is one,
so \eqref{eq:density-ratio} applies even to procedures using all of \(Y\).

\proofstep{2}{Completeness in the conditional family}
Fix a realization of \(\mathcal S\) for which the selection event
has positive probability given \(X\) and hence, by equivalence of
the Gaussian laws, positive probability for every regression vector.
For a candidate regression vector \(b\) with \(m=\eta_E^\top Xb\),
the mean and projected response admit the orthogonal decompositions
\[
 Xb=\eta_EV_E^{-1}m+\nu,\qquad
 P_XY=\eta_EV_E^{-1}T+\Gamma_X,\qquad
 \nu,\Gamma_X\in\mathcal L_0=\col(X)\cap\eta_E^\perp .
\]
It follows that the conditional density of \(P_XY\) at
\(z=\eta_EV_E^{-1}t+\gamma\), \(\gamma\in\mathcal L_0\), on the
region of \(\col(X)\) selecting \(E,s_E\) satisfies
\begin{equation}
 p_{m,\nu}(z)\propto
 \exp\left\{-\frac{\|z\|^2}{2\sigma^2}
           +\frac{mt}{\sigma^2V_E}+\frac{\nu^\top\gamma}{\sigma^2}\right\}.
 \label{eq:neyman-family}
\end{equation}
Since \((m,\nu)\) ranges over \(\R\times\mathcal L_0\), the family
at fixed \(m\) is a full exponential family. Its natural statistic
\(\Gamma_X\) is therefore complete and sufficient for \(\nu\)
by \cite[Section~4.3]{LR05}. When \(\mathcal L_0=\{0\}\), the
statistic is constant and there is no nuisance parameter.

\proofstep{3}{Conditional rejection probability under the null}
For a similar test \(\psi\) at \(m\), sufficiency gives
\(\E_m[\psi-\alpha\mid\mathcal S,\Gamma_X]\) a common version
for all \(\nu\). Its mean given \(\mathcal S\) vanishes for every
\(\nu\), so by completeness the function itself vanishes almost
surely. By equivalence the exceptional set remains null under
\(\theta\ne m\), allowing \eqref{eq:local-power} given \((\mathcal S,\Gamma_X)\).

\proofstep{4}{Exact coverage for almost every target value}
For a confidence set with a measurable graph, the conditional
coverage requirement given \(\mathcal S\) may have a different
exceptional null set for each \(b\). The coverage probability
is jointly measurable in \((\mathcal S,m,\nu)\) by integrating
the indicator over the selection region and any independent
randomization, then dividing by the positive selection probability.
For fixed \(\mathcal S,m\), the indicator does not involve \(\nu\).
Gaussian domination on compact sets gives continuity in \(\nu\).

By equivalence of the laws of \(\mathcal S\), Fubini with the true
law and Lebesgue measure on \(\R^p\) gives the requirement almost
surely for almost every \(b\). It depends on \(b\) only through
\(Xb\). Decompose \(\R^p=(\ker X)^\perp\oplus\ker X\) and apply
Fubini along the kernel. On its orthogonal complement \(b\mapsto(m,\nu)\)
in Step~2 is a linear bijection onto \(\R\times\mathcal L_0\).
For almost every \(m\), the requirement holds for almost every \(\nu\)
and hence by continuity for all \(\nu\). This applies to both exact
coverage and a lower bound on coverage.

Under equality apply Step~3 to \(\ind_{\{m\notin\widetilde C_n\}}\)
at each such \(m\). Integrating over \(T\) in \eqref{eq:conditional-law},
the independent residual in Step~1 and any randomization gives
joint measurability in \((m,\mathcal S,\Gamma_X)\).
Equivalence makes each exceptional set of \(\Gamma_X\) null under
the true conditional law. Fubini therefore gives, almost surely,
\[
 \Pp_m\{m\in\widetilde C_n\mid\mathcal S,\Gamma_X\}=1-\alpha
 \quad\text{for Lebesgue-almost every }m.
\]
The exceptional values of \(m\) do not affect the integral in
the proof of Proposition~\ref{prop:any-interval}.

\proofstep{5}{Similarity without sign conditioning}
For \(\mathcal S^0\), take the union over signs in
\eqref{eq:neyman-family}. Its support is independent of the mean
and the residual in Step~1 stays independent, so Steps~2--4 apply.
The pair \((\mathcal S^0,\Gamma_X)\) determines whether a unique
sign vector is feasible (Section~\ref{sec:experiment-proof}).
With probability tending to one this holds and the interval is bounded
(Theorems~\ref{thm:cell} and~\ref{thm:signs}), so Proposition~\ref{prop:any-interval}
applies on this event. For similar tests with \((m-\theta)/\sqrt n\pto0\),
\((\E_\beta[\psi\mid\mathcal S^0,\Gamma_X]-\alpha)_+\) tends to zero
in probability and hence in \(L_1\) by boundedness. Conditional Jensen
gives the same \(L_1\) conclusion given \(\mathcal S^0\).

\subsection{Finite-sample length bounds with and without sign conditioning}
\label{sec:target-sign-tail}
\emph{A common tail bound.}
We adapt the argument of \cite{QBSL26} for the largest Gaussian
score. Fix the conditioning variables, set \(a=\sigma^2V_E\),
\(c=1-\alpha\) and \(L=\operatorname{Leb}(C)\) for a possibly randomized
confidence set \(C\) with measurable graph. Suppose a shift to target
\(\theta+eat\), \(e\in\{-1,1\}\), has conditional likelihood ratio
\(e^{-tD}/M(t)\), where \(D\ge0\) has bounded density \(f\) with
\(f(0+)>0\) and \(M(t)=\E e^{-tD}\) under the true conditional law.
If coverage is at least \(c\) for almost every \(t>0\), then
\(\E[e^{-tD}\ind_{\{\theta+eat\in C\}}]\ge cM(t)\).
On \(L\le\delta u\) the indicator integrates to at most \(\delta u/a\)
over \([u,2u]\). By monotonicity of \(e^{-tD}\), integration gives
\[
 cuM(2u)\le(\delta/a)uM(u)+u\Pp\{L>\delta u\}.
\]
Since \(tM(t)=\int_0^\infty e^{-z}f(z/t)\dd z\to f(0+)\)
by dominated convergence as \(t\to\infty\), taking \(\delta=ac/4\)
and \(x=\delta u\) yields
\[
 \liminf_{x\to\infty}x\Pp\{L>x\}\ge ac^2f(0+)/16>0 .
\]

\emph{Conditioning on the target sign.}
Under the finite-sample assumptions of Section~\ref{sec:neyman-proof},
suppose coverage given \(X,E,J,s_J\) is at least \(c\) almost surely
on \(E\ne\varnothing\) for every regression vector. Fix this conditioning
and the true vector \(\beta\). By the KKT equations,
\(s_JT=|\widehat b_J|+s_J\lambda(K_E^{-1}s_E)_J\).
Put
\[
 D=s_JT-\min_s s_J\lambda(K_E^{-1}s)_J ,
\]
minimizing over sign vectors of positive conditional probability.
For a prespecified \(E\), \(P_EY\) and \((I_n-P_E)Y\) are independent
given \(X\) before selection. With signs \(s\) fixed, active and inactive
constraints involve only the first and second components, respectively.
Thus conditional on \(X,E,J,s_E=s\), the active coefficients have
a nonsingular Gaussian law truncated to the orthant of \(s\).
The density of \(|\widehat b_J|\) on \((0,\infty)\) is proportional
to the untruncated Gaussian density of \(s_J\widehat b_J\) times the conditional
probability of the other active signs, continuous and positive at zero.
The resulting finite mixture of translates for \(D\) has bounded
density with positive right limit at zero, since a minimizing sign
vector has positive weight.

Shifting \(X\beta\) by \(-\sigma^2s_Jt\eta_E\) gives precisely
the tilt above with \(e=-s_J\). Step~4 of
Section~\ref{sec:neyman-proof} applies to the union over signs with
\(s_J\) fixed, giving coverage for almost every target and all nuisance
means, hence almost every \(t>0\). The tail bound gives infinite
conditional expected length. With all signs fixed the same argument
uses a single mixture component.
\paragraph*{Proof of Theorem~\ref{thm:active-only}\textup{(a)}}
Fix \(n,p\ge2\) and the true regression vector \(\beta\).
Write \(K=(\mathcal S^0,\Gamma_X)\), \(L=\operatorname{Leb}(C)\) and
\(\mathcal U=\mathcal U_E(J)\). By Step~1 of Section~\ref{sec:neyman-proof},
\(K\) determines \(\mathcal U\), a finite union of open intervals up to
null boundaries. By Steps~4--5, almost surely on \(E\ne\varnothing\),
coverage given \(K\) equals \(1-\alpha\) for almost every \(m\).

\emph{A finite outer endpoint.}

Let \(A\) be the event that \(E\ne\varnothing\) and \(\mathcal U\)
is bounded on at least one side. On \(A\), choose \(e=1\)
if the upper endpoint is finite and \(e=-1\) otherwise.
Set \(D=\sup_{t\in\mathcal U}et-eT\), \(a=\sigma^2 V_E\)
and \(c=1-\alpha\).
Given \(K\), the law of \(T\) is \(N(\theta,a)\) truncated to
\(\mathcal U\). The interval adjacent to the chosen endpoint
gives \(D\) a bounded density \(f_K\) with \(f_K(0+)>0\).
At \(m=\theta+eat\) the conditional likelihood ratio relative
to the true law is \(e^{-tD}/\E_\beta[e^{-tD}\mid K]\).
Applying the common tail bound conditionally on \(K\) yields
\[
 \liminf_{x\to\infty}x\Pp_\beta\{L>x\mid K\}
 \ge ac^2 f_K(0+)/16>0\qquad\text{on }A.
\]
Thus the lower limit given \(\mathcal S^0\) is positive wherever
\(\Pp_\beta(A\mid\mathcal S^0)>0\). Indeed, apply conditional Fatou
along the positive integers, taking the lower bound to be zero
off \(A\), and use \(x/\lceil x\rceil\to1\) and monotonicity of the
tail. The same argument applies given \(X\).

\emph{Signs at the two ends of the line.}
Fix \(E\) with linearly independent columns and \(j\in E\).
Write \(M=K_E^{-1}\), \(w=Me_j\), \(q=\operatorname{sign}(w)\),
where \(e_j\) denotes the coordinate vector for \(j\) within \(E\).
Almost surely every component of \(w\) is nonzero. Diagonal entries
of \(M\) are positive. Each off-diagonal cofactor is a nonzero
polynomial in the entries of \(X_E\), as seen by choosing a Gram
matrix with just one correlated pair.
For \(J=j\) we have \(\eta_E=X_Ew\), \(V_E=M_{jj}\).
Along the line \(P_XY=\Gamma_X+\eta_E t/V_E\), the active KKT
equations for a proposed sign vector \(s\) give
\[
 \widehat b_E(t;s)=MX_E^\top\Gamma_X+(w/V_E)t-\lambda Ms.
\]
Since there are finitely many signs, the active constraints admit exactly
\(q\) for sufficiently large positive \(t\) and exactly \(-q\)
for sufficiently large negative \(t\).

Let \(P_E\) project orthogonally onto \(\operatorname{col}(X_E)\).
For \(i\notin E\), put
\[
 z=(I_n-P_E)\Gamma_X,\qquad
 h_i=(I_n-P_E)X_i,\qquad a_i=X_i^\top X_E Mq.
\]
The residual projected onto \(\operatorname{col}(X)\) is
\(z+\lambda X_E Ms\). Thus the positive and negative tails require,
respectively,
\[
 |h_i^\top z+\lambda a_i|\le\lambda,\qquad
 |h_i^\top z-\lambda a_i|\le\lambda\qquad(i\notin E).
\]

\emph{A positive probability of a finite endpoint.}
Suppose \(1\le |E|<\min(n,p)\).
For fixed \(E,j\) before selection, conditional on \(X_E\), each
\(a_i\) is a nondegenerate Gaussian independent of \(h_i\), and
\(\|h_i\|>0\) almost surely. The pairs are independent across
inactive columns. Hence \(|a_i|\notin\{0,1\}\) and the quantities
\(d_i=\lambda(1-|a_i|)/\|h_i\|\) are distinct almost surely.
A finite union excludes the exceptional designs simultaneously
for all such \(E,j\).

If some \(|a_i|>1\), no \(z\) satisfies both tail inequalities for
that \(i\). Thus \(A\) holds whenever this \(E,j\) is observed.
Otherwise let \(\ell\) minimize \(d_i\) and take
\[
 z_*=(d_\ell+\epsilon)\operatorname{sign}(a_\ell)h_\ell/\|h_\ell\|.
\]
At \(\epsilon=0\) the two absolute values for \(\ell\) are
\(\lambda\) and \(\lambda\bigl|1-2|a_\ell|\bigr|<\lambda\), respectively.
For every other inactive column, both inequalities are strict by
\(|h_i^\top z_*|\le\|h_i\|d_\ell<\|h_i\|d_i\).
For sufficiently small \(\epsilon>0\), the positive tail is
therefore excluded while all negative-tail inequalities are strict.

Take \(\Gamma_X=z_*\) and \(t\) sufficiently negative.
All KKT inequalities for \(-q\) are strict and one inactive
inequality for \(q\) fails strictly. These properties persist in
a relative neighborhood of \((\Gamma_X,t)\) in
\((\operatorname{col}(X)\cap\eta_E^\perp)\times\R\).
This neighborhood maps to an open subset of \(\operatorname{col}(X)\)
selecting \(E\) with \(\sup\mathcal U<\infty\), even if other signs
contribute bounded intervals. It has positive Gaussian probability
given \(X\) for every \(\beta\), and \(J=j\) is drawn with probability
\(1/|E|\). This proves \(\Pp_\beta(A\mid\mathcal S^0)>0\) for every
feasible pair in the stated range, and hence the conditional tail bound.

Finally, take \(j\) maximizing \(\|X_j\|\) and \(E=\{j\}\). Then
\(|a_i|=|X_i^\top X_j|/\|X_j\|^2<1\) almost surely for all \(i\ne j\).
This model has positive probability by the construction above.
Consequently \(\liminf_{x\to\infty}x\Pp_\beta\{L>x\mid X\}>0\)
for almost every design. Integration gives \(\E_\beta[L\mid X]=\infty\).

\paragraph*{Models of size \(\min(n,p)\)}
Here either \(E=[p]\) or \(P_E=I_n\). Put
\(A_*=\max_{i\notin E}|a_i|\) (empty maximum zero).
If \(A_*>1\), both tails are excluded and the conditional bound
in \textup{(a)} holds. Almost surely \(A_*\ne1\).
If \(A_*<1\), the active KKT equations give
\(\mathcal U\supseteq\{|t|>R\}\) for
\[
 R=\max_{i\in E}\frac{V_E}{|w_i|}
 \left(\big|(MX_E^\top\Gamma_X)_i\big|+\lambda\sum_{h\in E}|M_{ih}|\right).
\]
For \(s_0=\sigma\sqrt{V_E}\), the \(N(m,s_0^2)\) mass outside
\([-R,R]\) is smallest at \(m=0\). Thus for \(m>T+R+d\), \(d>0\),
the cdf after truncation to \(\mathcal U\) satisfies
\[
 F_{m,\mathcal U}(T)
 \le\frac{\bar\Phi((R+d)/s_0)}{2\bar\Phi(R/s_0)}
 \le \tfrac12\exp\{-d^2/(2s_0^2)\},
 \qquad \bar\Phi=1-\Phi .
\]
By reflection, the equal-tailed interval given \(K\) has length at most
\(2R+2s_0\sqrt{2\log(1/\alpha)}\), integrable given \(X,E,J\)
since \(R\le C_{X,E,j}(1+\|\Gamma_X\|)\) and selection has positive probability.

\begin{remark}[Sign feasibility in a one-variable model]
\label{rem:one-variable}
For the truncation set defined by the selection event, the following
is a counterexample to the singleton assertion of Kivaranovic and
Leeb~\cite[Corollary~1]{KL21}. Their Appendix~D takes the union of two rays.
The zero-slope constraints in Appendix~C determine which rays
are feasible at the observed orthogonal component.

Fix \(n=p=2\), \(\lambda=1\), and let
\[
 X=\begin{pmatrix}1&1/2\\0&1/2\end{pmatrix},\qquad
 Y=(T,Z)^\top\sim N((m,\nu)^\top,\sigma^2 I_2).
\]
The columns are in general position and every mean is \(Xb\)
with \(b=(m-\nu,2\nu)^\top\). For \(E=\{1\}\) and contrast
\(\gamma_{\{1\}}=1\), the target is \(m\) and the statistic is \(T\).
For sign
\(s\in\{-1,1\}\), the KKT conditions, up to null boundaries, are
\[
 \widehat b_1=T-s,\qquad sT>1,\qquad r=(s,Z)^\top,\qquad
 |X_2^\top r|=|s+Z|/2<1 .
\]
In the notation of their Appendix~C,
\(\mathcal V^0_{\{1\},s}((0,Z)^\top)=1-|s+Z|/2\).
Both signs have positive probability, but the selection event is
\[
 \{E=\{1\}\}=\{T<-1,\ -1<Z<3\}\ \cup\ \{T>1,\ -3<Z<1\}.
\]
Hence for \(1<Z<3\) only \(s=-1\) is feasible and
\(\mathcal U=(-\infty,-1)\). The event
\(\{1<Z<3,\ T<-1\}\) has positive probability under every mean.

For a direct calculation, write \(T=-1-d\) on this event. For each
fixed \(a>0\), the normal tail asymptotics give
\[
 F_{a/d,\mathcal U}(-1-d)
 =\frac{\Phi((-1-d-a/d)/\sigma)}{\Phi((-1-a/d)/\sigma)}
 \longrightarrow e^{-a/\sigma^2}\qquad(d\downarrow0).
\]
By strict monotonicity in the candidate mean, the equal-tailed
length \(\ell\) satisfies
\(d\ell\to\sigma^2\log\{(2-\alpha)/\alpha\}>0\).
The conditional density of \(d\) has a positive right limit at zero.
Hence \(\E[\ell\mid E=\{1\}]=\infty\) for this fixed design.

If one uses the union determined by \(\mathcal V^\pm\) alone,
both rays are always present. The resulting interval has finite
expected length by the bound above with \(R=1\), but its
conditional coverage can be arbitrarily small. Choose \(m\) so large that
\(P_m^T(T<-1\mid |T|>1)<\alpha/2\) under the untruncated marginal law \(P_m^T=N(m,\sigma^2)\).
The equal-tailed interval based on both rays then excludes \(m\)
whenever \(T<-1\). Write \(P_{m,\nu}\) for the joint law in this
example and \(P_\nu^Z\) for the marginal law of \(Z\). By independence, as \(\nu\to\infty\),
\[
 P_{m,\nu}\{T>1\mid E=\{1\}\}
 \le
 \frac{P_m^T(T>1)}{P_m^T(T<-1)}
 \frac{P_\nu^Z(-3<Z<1)}{P_\nu^Z(-1<Z<3)}
 \longrightarrow 0.
\]
Indeed, the ratio of the densities of \(Z\) at \(z+2\) and \(z\) is \(\exp\{2(\nu-z-1)/\sigma^2\}\).
This ratio diverges uniformly for \(-3<z<1\).
The displayed probability bounds the coverage given \(E=\{1\}\)
from above.
\end{remark}

\subsection{Proof of Theorem~\ref{thm:conservative}}
\label{app:conservative}
Given \(\mathcal S=(X,E,s_E,J)\), two candidate means with the same
projection coefficient \(m\) give the same event
\(\{m\in\widetilde C_n\}\). We weight
the coverage inequalities to cancel the normalizing constants in
the conditional likelihood ratios. For the sum of the weights
we use the unconditional moment limits in \eqref{eq:factorial}.
On \(\{E=\varnothing\}\) we set \(\psi_n=0\) and
\(\widetilde C_n=\varnothing\).

\proofstep{1}{Mean shifts and conditional likelihood ratios}
Fix a realization of \(\mathcal S\) with \(E\ne\varnothing\) for
which \(E,s_E,J\) have positive conditional probability given \(X\).
For each \(j\in E\setminus J\), the hyperplane normal \(g_{n,j}\)
is then fixed while the offset \(a_{n,j}\) remains random. Fix
\(0<d<L<\infty\) and restrict attention to indices with
\(d\le |g_{n,j}|\le L\). For each such \(j\) and \(t>0\), consider
the mean \(X\beta+\Delta_j(t)\), where the shift is given by
\[
 \Delta_j(t)=-\frac{nt s_j}{(K_E^{-1})_{jj}|g_{n,j}|}
                  X_E(K_E^{-1})_{\cdot j}\in\col(X).
\]
Lemma~\ref{lem:cell} gives
\(\eta_E^\top X_E(K_E^{-1})_{\cdot j}=(K_E^{-1})_{Jj}=V_E\omega_j\),
which together with \eqref{eq:observed-marks} yields
\[
 \eta_E^\top(X\beta+\Delta_j(t))=\theta+\sign(g_{n,j})t\sqrt{nV_E}.
\]

On the selection event, the KKT equalities imply
\((K_E^{-1}X_E^\top Y)_j=\widehat b_j+\lambda(K_E^{-1}s_E)_j\).
Given \(\mathcal S\), this identity allows us to write the likelihood
ratio for \(X\beta+\Delta_j(t)\) relative to \(X\beta\) as
\[
 \frac{W_j(t)}{\E_\beta[W_j(t)\mid\mathcal S]},\qquad
 W_j(t)=\exp\{-t a_{n,j}/(\sigma^2|g_{n,j}|)\}.
\]
The only term in the log likelihood ratio from \eqref{eq:neyman-family}
that depends on \(Y\) is \(\Delta_j(t)^\top Y/\sigma^2\). By the KKT identity
and \(s_j\widehat b_j=|\widehat b_j|\), this term reduces to
\(\log W_j(t)\) plus a constant given \(\mathcal S\).
For a sum of two shifts the linear terms add, so the likelihood
ratio is the product of the two weights divided by the conditional
mean of that product under \(\Pp_\beta\). Both formulas extend to
randomized procedures based on the full response by Step~1 of
Section~\ref{sec:neyman-proof}.

\proofstep{2}{Moments of the sums of likelihood weights}
We average over \(X,Y,J\) under \(\Pp_\beta\), with \(\beta\)
the deterministic sequence in Assumption~\ref{ass:proportional}.
Grouping the shifts by sign and restricting to
\(\Omega_n\) in \eqref{eq:fulllocalization}, we define
\[
 I_\pm=\{j\in E\setminus J:\ \pm g_{n,j}\in[d,L]\},\qquad
 Z_n^\pm(t)=t\ind_{\Omega_n}\sum_{j\in I_\pm}W_j(t).
\]
With \(c_*=\Lambda\sigma^2\int_d^L g\varphi(g)\dd g\), we claim
that as \(n\to\infty\) with \(d,L\) and \(t>0\) fixed,
\[
 \E_\beta Z_n^\pm(t)\longrightarrow c_*>0,\qquad
 \E_\beta[(Z_n^\pm(t)-c_*)^2]\longrightarrow c_*t/2 .
\]
For offsets restricted to \([\delta,R]\), the weights are continuous
on the resulting rectangles with null boundary intensity.
Approximate their indicators from above and below by continuous
functions of compact support in \eqref{eq:factorial}, then shrink
the boundary strips. Orders \(q=1,2\) give the diagonal and
off-diagonal terms of the second moment, respectively.

On \(\Omega_n\), deleting \(q=1,2\) columns with offsets at most \(R\)
places their scores within \(CR/n\) of the signed thresholds by
\eqref{eq:reverse-window}. Summing \eqref{eq:window} over signs
and ordered tuples bounds the corresponding factorial moment
by \(C(R^q+n^qe^{-cn})\). Thus
\[
 \E_\beta\bigl[\ind_{\Omega_n} N_n((0,R]\times\R)^2\bigr]
 \le C(R+R^2)+Cn^2e^{-cn}
\]
uniformly in \(R>0\), since \eqref{eq:window} applies to arbitrary
deterministic intervals.

Offsets below \(\delta<1\) thus contribute at most \(Ct\sqrt\delta+o(1)\)
in \(L_2(\Pp_\beta)\) as \(n\to\infty\) for fixed \(t,\delta\).
For integer \(R\), applying the same estimate on successive
intervals \((\ell,\ell+1]\) and summing bounds the \(L_2\) norm of
the contribution from offsets above \(R\) by
\[
 Ct\sum_{\ell\ge R} e^{-t\ell/(L\sigma^2)}(1+\ell).
\]
Thus for fixed \(t>0\) the limit superior as \(n\to\infty\) of the combined
\(L_2\) error tends to zero as \(\delta\downarrow0\) and \(R\to\infty\).

We can now evaluate the limiting moments by integrating over all
positive offsets. For \(\ell=1,2\) and \(g\ne0\), we have
\[
 \int_0^\infty\bigl(t e^{-t x/(\sigma^2|g|)}\bigr)^\ell\dd x
 =\frac{t^{\ell-1}\sigma^2|g|}{\ell}.
\]
Integrating against \(\Lambda\varphi(g)\dd g\) over
\(\pm g\in[d,L]\) gives \(c_*\) for the first moment and
\(tc_*/2\) for the diagonal terms of the second moment. The
off-diagonal terms converge to \(c_*^2\) as \(n\to\infty\) by the product form of
the limiting second factorial moment measure.

\proofstep{3}{Exclusion probabilities at shifted target values}
By Step~4 of Section~\ref{sec:neyman-proof}, for almost every
realization of \(\mathcal S\) with \(E\ne\varnothing\), the coverage
inequality in part~\textup{(a)} holds for Lebesgue-almost every
target value and all nuisance means at each such value. Fix such
a realization and for \(t>0\) let
\[
 A_{n,t}^\pm=\{|E|\ge1,\ \theta\pm t\sqrt{nV_E}\in\widetilde C_n\}.
\]
Since \(t\mapsto\theta\pm t\sqrt{nV_E}\) is affine with nonzero slope,
for almost every \(t>0\) the inequality holds at \(X\beta+\Delta_j(t)\)
for all \(j\in I_\pm\) with the common inclusion event \(A_{n,t}^\pm\).
As \(\mathcal S\) determines
\(\Omega_n\), we may multiply each conditional inequality by
\(t\ind_{\Omega_n}\E_\beta[W_j(t)\mid\mathcal S]\). Summing over
\(j\in I_\pm\) and using Step~1 gives
\[
 \E_\beta[Z_n^\pm(t)(1-\ind_{A_{n,t}^\pm})\mid\mathcal S]
 \le\alpha\E_\beta[Z_n^\pm(t)\mid\mathcal S].
\]
As in Step~4 of Section~\ref{sec:neyman-proof}, both sides admit
jointly measurable versions in \((\mathcal S,t)\). By Fubini, for
almost every \(t>0\) this inequality holds almost surely for every
\(n\) and both signs. Taking expectations and applying Cauchy--Schwarz
to the covariance gives
\[
 \bigl\{\Pp_\beta((A_{n,t}^\pm)^c)-\alpha\bigr\}\E_\beta Z_n^\pm(t)
 \le \sqrt{\Var_\beta(Z_n^\pm(t))\Var_\beta(\ind_{A_{n,t}^\pm})}.
\]
For each such fixed \(t>0\), Step~2 implies that any subsequential
limit \(q>\alpha\) of the exclusion probabilities as \(n\to\infty\)
satisfies \((q-\alpha)^2\le tq(1-q)/(2c_*)\), which
excludes \(q=1\). Since \((q-\alpha)^2/\{q(1-q)\}\) increases
strictly from zero to infinity as \(q\) increases from \(\alpha\) to \(1\), for almost every
\(t>0\) we obtain
\[
 \limsup_{n\to\infty}\Pp_\beta((A_{n,t}^\pm)^c)\le r(t),\qquad
 \frac{(r(t)-\alpha)^2}{r(t)(1-r(t))}=\frac{t}{2c_*},
 \quad \alpha<r(t)<1 .
\]

\proofstep{4}{Integration over shifts and the length bound}
Fix \(x>0\) and let \(\mathcal E_n=\{\operatorname{Leb}(\widetilde C_n)\le x\sqrt n\}\).
Choose a subsequence along which \(\Pp_\beta(\mathcal E_n)\to p_x\)
as \(n\to\infty\). Along this subsequence we subtract the exclusion probability
from \(\Pp_\beta(\mathcal E_n)\) and apply Step~3 to obtain
\(\liminf_{n\to\infty}\Pp_\beta(\mathcal E_n\cap A_{n,t}^\pm)\ge(p_x-r(t))_+\)
for almost every \(t>0\). To integrate this lower bound, observe that
on \(\mathcal E_n\cap\{|E|\ge1\}\) the two affine maps from \(0<t<R\)
to the shifted targets have disjoint ranges and slopes of absolute
value \(\sqrt{nV_E}\). For fixed \(R>0\), we change variables and take
expectations. As \(n\to\infty\) along the chosen subsequence,
\[
 \begin{split}
 &\int_0^R\bigl\{\Pp_\beta(\mathcal E_n\cap A_{n,t}^+)
             +\Pp_\beta(\mathcal E_n\cap A_{n,t}^-)\bigr\}\dd t\\
 &\quad\le \E_\beta\left[\ind_{\mathcal E_n\cap\{|E|\ge1\}}
              \min\{2R,x/\sqrt{V_E}\}\right]
 \longrightarrow p_x\min\{2R,x/\sqrt v\}.
 \end{split}
\]
Indeed the minimum (zero for \(E=\varnothing\)) converges in
\(L_1\) by boundedness and \(V_E\pto v>0\).
For \(p_x>\alpha\), apply Fatou's lemma along the subsequence,
then monotone convergence as \(R\uparrow\infty\), to obtain
\[
 \frac{p_x x}{\sqrt v}
 \ge 2\int_0^\infty (p_x-r(t))_+\dd t
 =4c_*\int_\alpha^{p_x}\frac{(q-\alpha)^2}{q(1-q)}\dd q .
\]
The equality follows by integrating first in \(t\) over
\(\{(t,q):r(t)<q<p_x\}\), since \(r(t)<q\) is equivalent to
\(t<2c_*(q-\alpha)^2/\{q(1-q)\}\) for \(q>\alpha\), \(q<1\).
The integral diverges at one, so \(p_x<1\).
Let \(d\downarrow0,L\uparrow\infty\) to obtain the stated bound
with \(c_*\uparrow\sigma^2\sqrt v c_\Lambda\). It forces
\(\lim_{x\downarrow0}p_x\le\alpha\), since \(xp_x\to0\).
Any \(x_n\downarrow0\) eventually lies below each fixed \(x>0\),
which proves part~\textup{(a)}.

\proofstep{5}{Paired shifts to the null value}
For part~\textup{(b)}, we combine shifts of opposite signs so that
the target equals the prescribed null value \(m_n\) for every \(t\).
Take \(d=1\) and \(L=2\), and set \(h=(m_n-\theta)/\sqrt{nV_E}\)
on \(E\ne\varnothing\) and \(h=0\) otherwise. Given \(\mathcal S\),
both \(m_n\) and \(\theta=\eta_E^\top X\beta\) are fixed. The assumption
in part~\textup{(b)} and \(V_E\pto v>0\) give \(h\pto0\) under
\(\Pp_\beta\) as \(n\to\infty\).

For fixed \(0<t<1\) and each \(j\in I_+\) and \(l\in I_-\), the mean
\(X\beta+\Delta_j(t+h_+)+\Delta_l(t+(-h)_+)\) has target \(m_n\)
because \(h_+-(-h)_+=h\). The conditional size bound applies to
every such pair, since it holds simultaneously for all nuisance
means given almost every realization of \(\mathcal S\). We weight
each bound by the conditional expectation of the product of the
two weights in Step~1, sum over pairs and multiply by
\(t^2\ind_{\Omega_n}\) to obtain
\[
 \begin{gathered}
 \E_\beta[Z(\psi_n-\alpha)\mid\mathcal S]\le0,\\
 Z=t^2\ind_{\Omega_n}
 \sum_{j\in I_+}\sum_{l\in I_-}W_j(t+h_+)W_l(t+(-h)_+).
 \end{gathered}
\]

\proofstep{6}{Upper bound on conditional power}
Write \(D_s=Z_n^+(s)Z_n^-(s)\). Monotonicity yields
\[
 \ind_{\{|h|\le t^2\}}D_{t+t^2}/(1+t)^2\le Z\le D_t .
\]
Step~2 and Cauchy--Schwarz give
\(\limsup_n\E_\beta|D_s-c_*^2|\le2c_*\sqrt{c_*s/2}+c_*s/2\).
Bounding the positive and negative deviations separately gives
\[
 \E_\beta|Z-c_*^2|\le \E_\beta|D_t-c_*^2|
 +\E_\beta|D_{t+t^2}/(1+t)^2-c_*^2|+c_*^2\Pp_\beta\{|h|>t^2\}.
\]
For fixed \(t\), \(h\pto0\), so the limit superior is \(O(\sqrt t)\).
By Step~5 the left side dominates
\(c_*^2\E_\beta[(\E_\beta[\psi_n\mid\mathcal S]-\alpha)_+]\).
Let \(t\downarrow0\) to prove part~\textup{(b)}.
\hfill\(\square\)

\Needspace{7\baselineskip}
The capped length in Theorem~\ref{thm:sharp-length}\textup{(b)}
requires a bound for large shifts. For that purpose it suffices to
retain the largest likelihood weight.

\begin{proposition}
\label{prop:poisson-length-bound}
Under the assumptions of Theorem~\ref{thm:conservative}\textup{(a)}, with the notation of
Steps~2--3 above, for fixed \(0<d<L\) and almost every \(s>0\),
\[
 \liminf_{n\to\infty}\Pp_\beta(A_{n,c_*s}^\pm)
 \ge 1-\frac{s}{s+1}\alpha^{1/s}-\frac1s .
\]
\end{proposition}
\proofgroup{Proof of Proposition \ref{prop:poisson-length-bound} (inclusion probabilities)}
\begin{proof}
For either sign, put
\(D_n^\star=\min_{j\in I_\pm} c_*a_{n,j}/(\sigma^2|g_{n,j}|)\)
on \(\Omega_n\), taking \(D_n^\star=\infty\) off this event or for
an empty minimum. Then \(D_n^\star\dto D^\star\sim\operatorname{Exp}(1)\).
Indeed, the limiting intensity of
\(\{\pm g\in[d,L],\ 0<a\le u\sigma^2|g|/c_*\}\)
is \(u\Lambda\sigma^2\int_d^L g\varphi(g)\dd g/c_*=u\).
For \(u>0\), restrict to \(a\ge\delta>0\) and use
Theorem~\ref{thm:poisson} for this bounded continuity set.
The count bound in Step~2 makes the probability of omitting a point
on \(\Omega_n\) at most \(C\delta+o(1)\) for \(\delta<1\).
Since \(\Pp_\beta(\Omega_n^c)\to0\), letting \(\delta\downarrow0\)
gives the void probability \(e^{-u}\).

For fixed \(s>0\) write \(Z=Z_n^\pm(c_*s)/c_*\) and
\(A=A_{n,c_*s}^\pm\). Since \(Z\ge se^{-sD_n^\star}\), we have
\((\alpha s)\wedge se^{-sD_n^\star}\le\alpha s\ind_A+Z\ind_{A^c}\).
For almost every \(s\), Step~3 gives
\(\E_\beta[Z\ind_{A^c}]\le\alpha\E_\beta Z\), so
\[
 \alpha s\,\Pp_\beta(A)
 \ge \E_\beta[(\alpha s)\wedge se^{-sD_n^\star}]-\alpha\E_\beta Z
 \longrightarrow \alpha s\left(1-\frac{s}{s+1}\alpha^{1/s}\right)-\alpha .
\]
Here \(\E_\beta Z\to1\) by Step~2, and the first expectation
converges to \(\int_0^{\alpha s}\{1-(z/s)^{1/s}\}\dd z\)
by bounded continuity and the law of \(D^\star\).
\end{proof}
\Needspace{8\baselineskip}
\subsection{Proof of Theorem~\ref{thm:sharp-length}}
\label{app:sharp-length}
We use units \(s_n=\sigma^2v c_\Lambda\sqrt n\), taking \(n\to\infty\)
at fixed \(\alpha,R\) before letting \(R\to\infty\). For endpoint convergence only, set both endpoints of \(I_{n,\alpha}\) to zero if \(E=\varnothing\), an event of vanishing probability.

\proofstep{1}{Exact conditional coverage}
For \(E\ne\varnothing\), the endpoints are measurable by continuity
and strict monotonicity of \(F_n(m;T)-a(m)\) in \(m\) and measurability
at each \(m\). Exact coverage given \(\mathcal G\) follows from the
uniform pivot as in Section~\ref{sec:sharp-length}, hence also given
\(\mathcal G^0,\mathcal S\) or \(\mathcal S^0\) by iterated expectation.

\proofstep{2}{Comparison of inclusion probabilities}
Averaging over signs reduces part~\textup{(a)} to two cases,
exact coverage given \(\mathcal S^0\) and coverage at least
\(1-\alpha\) given \(\mathcal G^0\). In either case we claim that,
almost surely on \(\{E\ne\varnothing\}\),
\[
 \Pp_m\{m\in\widetilde C_n\mid\mathcal S^0,\Gamma_X\}\ge1-\alpha
 \quad\text{for Lebesgue-almost every }m .
\]
Under exact coverage given \(\mathcal S^0\), Steps~4--5 of
Section~\ref{sec:neyman-proof} give equality. In the other case, take conditional expectations of the bound given \(\mathcal G^0\) with respect to \((\mathcal S^0,\Gamma_X)\).
The conditional law depends on \(b\) only through \(m=\eta_E^\top Xb\).
Equivalence and Fubini give the claim as in Step~4, since
\(\eta_E^\top X_J=1\) makes \(b\mapsto m\) surjective.

The conditioning determines whether only one sign vector is feasible.
If so, \(T\) has cdf \(F_n(m;\cdot)\) under \(m\), and the likelihood
ratio relative to \(\theta\) increases in \(T\) for \(m>\theta\)
and decreases for \(m<\theta\), even with randomization and the
independent residual. By Neyman--Pearson, among events of probability
at least \(1-\alpha\) under \(m\), the upper and lower tails
\(\{F_n(m;T)\ge\alpha\}\) and \(\{F_n(m;T)\le1-\alpha\}\), respectively,
minimize probability under \(\theta\). These are the inclusion events of
\(I_{n,\alpha}\) for \(m>\max\{\theta,\sigma\}\) and \(m<\min\{\theta,-\sigma\}\).
Hence, on the uniqueness event, for almost every such \(m\),
\[
 \Pp_\beta\{m\in\widetilde C_n\mid\mathcal S^0,\Gamma_X\}
 \ge \Pp_\beta\{m\in I_{n,\alpha}\mid\mathcal S^0,\Gamma_X\}.
\]
In the intervening range the loss in integrating over \(m/s_n\)
in \([-R,R]\) is at most \(2R\wedge\{(2\sigma+|\theta|)/s_n\}\).
This vanishes in \(L_1\) by boundedness. Indeed, the averaging argument
of Section~\ref{sec:heuristics} applied to \(z=X\beta,Y\), for which
\(\E_\beta\|z\|^2=O(n)\), gives \(\theta,T=O_{\Pp_\beta}(1)\).
Several feasible sign vectors cost at most \(2R\) on an event of
probability \(o(1)\) by Theorem~\ref{thm:signs}.
Integrating the inclusion probabilities and averaging as in
Pratt~\cite{Pratt61} gives
\[
 \E_\beta\operatorname{Leb}\bigl((\widetilde C_n/s_n)\cap[-R,R]\bigr)
 \ge \E_\beta\operatorname{Leb}\bigl((I_{n,\alpha}/s_n)\cap[-R,R]\bigr)-o(1).
\]

\proofstep{3}{Expected length inside a fixed interval}
On \(E\ne\varnothing\), let \(F_n(m_q;T)=q\).
The lower endpoint solves \(F_n(m;T)-a(m)=1-\alpha\).
It equals \(m_{1-\alpha}\) if \(m_{1-\alpha}\le-\sigma\) and
otherwise lies in \([-\sigma,\min\{\sigma,m_{1-\alpha}\}]\)
by monotonicity and \(a(-\sigma)=0,a(\sigma)=\alpha\).
By reflection the upper endpoint satisfies the analogous bound.
Thus the endpoints differ by at most \(\sigma\) from
\(\min\{0,m_{1-\alpha}\}\) and \(\max\{0,m_\alpha\}\), respectively.

On \(\mathcal C_n\), we have \(|T-L_n|\le W_n=O_{\Pp_\beta}(n^{-1/2})\),
which together with \(T=O_{\Pp_\beta}(1)\) implies
\(L_n/s_n\pto0\) for any finite extension on \(\mathcal C_n^c\).
Combining the endpoint bounds with
\eqref{eq:ci-root-error}, \eqref{eq:ci-joint-input} and
\(w_{1-\alpha}(r)=-w_\alpha(1-r)\), we find that the endpoints of
\(I_{n,\alpha}/s_n\) converge jointly in distribution as \(n\to\infty\) to
\[
 \frac{\bigl(-[w_\alpha(1-\mathsf R)]_+,[w_\alpha(\mathsf R)]_+\bigr)}
      {c_\Lambda(\Delta^-+\Delta^+)} .
\]
Expected length inside \([-R,R]\) converges by bounded continuity
in the endpoints. The limiting interval contains zero, so by symmetry the limit is \(2\int_0^R\pi_\alpha(t)\dd t\),
where \(\pi_\alpha(t)\) is the probability that the upper endpoint
exceeds \(t>0\). Given the independent gamma denominator \(g\),
\(w_\alpha(\mathsf R)>tg\) if and only if
\(\mathsf R>\log(1-\alpha+\alpha e^{tg})/(tg)\).
Integrating over the uniform \(\mathsf R\) and density \(ge^{-g}\)
and then integrating by parts gives
\[
 \begin{aligned}
 \pi_\alpha(t)
 &=-\frac1t\int_0^\infty e^{-g}\log\{\alpha+(1-\alpha)e^{-tg}\}\dd g\\
 &=\int_0^1\frac{(1-\alpha)u^t}{\alpha+(1-\alpha)u^t}\dd u .
 \end{aligned}
\]
The boundary terms vanish at \(0,\infty\). The last step uses \(u=e^{-g}\).
Together with Step~2 this proves \eqref{eq:sharp-window} and attainment.

\proofstep{4}{Expected capped length under the assumptions of part (a)}
In the first integral for \(\pi_\alpha(t)\), we factor out
\(\alpha\) inside the logarithm and apply \(\log(1+x)\le x\) to obtain
\[
 0\le \frac{\log(1/\alpha)}{t}-\pi_\alpha(t)
 \le\frac{1-\alpha}{\alpha t(1+t)} .
\]
Thus \(2\int_0^R\pi_\alpha(t)\dd t=2\log(1/\alpha)\log R+O_\alpha(1)\)
as \(R\to\infty\), since \(\pi_\alpha\le1\) on \((0,1)\).
For fixed \(R\ge2\), part~\textup{(a)} on \([-R/2,R/2]\) gives
\eqref{eq:sharp-truncated} since length in this window is bounded
by capped length. For the limiting interval, which contains zero,
capped length is at most the sum of both endpoint magnitudes capped
at \(R\). Bounded continuity and Step~3 therefore give
\[
 2\int_0^{R/2}\pi_\alpha(t)\dd t
 \le \lim_{n\to\infty} \E_\beta[\operatorname{Leb}(I_{n,\alpha}/s_n)\wedge R]
 \le 2\int_0^R\pi_\alpha(t)\dd t .
\]
Both bounds equal \(2\log(1/\alpha)\log R+O_\alpha(1)\)
as \(R\to\infty\). For the equal-tailed interval, the expected
capped length on the same scale converges to \(\E[D_\alpha\wedge R]\)
as \(n\to\infty\) for fixed \(R\). By Corollary~\ref{cor:ci-length-tail},
\(\E[D_\alpha\wedge R]\sim2\bar d_\alpha\log R\) as \(R\to\infty\).

\proofstep{5}{Coverage conditional on the signs}
When we have only a lower bound on coverage given \(\mathcal S\),
the completeness argument in Step~2 no longer applies. Fix
\(0<d<L<\infty\). For the restriction \(d\le |g_{n,j}|\le L\),
we use the constant \(c_*\) and the inclusion events \(A_{n,t}^\pm\)
from Steps~2 and~3 of the proof of Theorem~\ref{thm:conservative}.
On \(\{E\ne\varnothing\}\), for \(0<s<R/2\) the maps
\(s\mapsto(\theta\pm c_*s\sqrt{nV_E})/s_n\) have disjoint ranges
and absolute slope \(c_*\sqrt{V_E}/(\sigma^2v c_\Lambda)\).
Restricting \(\widetilde C_n/s_n\) to these ranges gives
\[
 \operatorname{Leb}(\widetilde C_n/s_n)\wedge R
 \ge \min\left\{1,\frac{c_*\sqrt{V_E}}{\sigma^2v c_\Lambda}\right\}
 \int_0^{R/2}\bigl(\ind_{A_{n,c_*s}^+}+\ind_{A_{n,c_*s}^-}\bigr)\dd s .
\]
Indeed, the integral is at most \(R\), and multiplying it by the
absolute slope gives the length inside the two intervals.

By \eqref{eq:calibration} and boundedness, the coefficient
(zero for \(E=\varnothing\)) converges in \(L_1\) to
\(c_*/(\sigma^2\sqrt v c_\Lambda)\le1\). Replacing it by this
limit costs at most \(R\) times the \(L_1\) error in expectation.
For fixed \(R\ge2\), apply Fatou's lemma and
Proposition~\ref{prop:poisson-length-bound} on \(1<s<R/2\),
then let \(d\downarrow0,L\uparrow\infty\) so the coefficient
tends to one. This gives
\[
 \liminf_{n\to\infty}\E_\beta[\operatorname{Leb}(\widetilde C_n/s_n)\wedge R]
 \ge 2\int_1^{R/2}\left(1-\frac{s}{s+1}\alpha^{1/s}-\frac1s\right)\dd s .
\]
The integrand equals \(\log(1/\alpha)/s+O_\alpha(s^{-2})\) as
\(s\to\infty\), proving \eqref{eq:sharp-truncated}.
\hfill\(\square\)

\Needspace{8\baselineskip}
\subsection{Proof of Corollary~\ref{cor:relative-length}}
\label{app:relative-length}
\proofstep{1}{A lower bound on the exceedance probability}
Apply the subsequence argument immediately before Corollary~\ref{cor:relative-length},
using \((x\wedge R)-(y\wedge R)\le R\ind_{\{x>y\}}\) for nonnegative
\(x,y\). A zero lower limit for the exceedance probability would imply
\(c\ge c_\alpha^{\rm opt}\) by \eqref{eq:sharp-truncated} and
Corollary~\ref{cor:ci-length-tail}.

\proofstep{2}{Limit of the length ratio}
Write \(h_\alpha(r)=[w_\alpha(r)]_++[w_\alpha(1-r)]_+\).
Apply Step~3 of Section~\ref{app:sharp-length} and
\eqref{eq:ci-uniform-length-error} to the same joint limit
\eqref{eq:ci-joint-input}. The limiting scales cancel and
\(d_\alpha(\mathsf R)>0\), so
\(\operatorname{Leb}(I_{n,\alpha})/\ell_{n,\alpha}
\dto h_\alpha(\mathsf R)/d_\alpha(\mathsf R)\).

\proofstep{3}{Comparison of the two length functions}
For \(0<r<1\), we have
\(\mathsf H_0(w;r)=e^{-(1-r)w}\mathsf H_0(-w;r)\), where the second
factor increases strictly in \(w\) and is less than one.
For \(0<q<q'<1\), evaluating at \(w_q(r)>w_{q'}(r)\) and comparing
the two expressions by division gives
\[
 w_q(r)<\frac{\log(1/q)}{1-r},\qquad
 w_q(r)-w_{q'}(r)>\frac{\log(q'/q)}{1-r}.
\]
If only one root contributes to \(h_\alpha\), take by symmetry
\(h_\alpha(r)=w_\alpha(r)>0\). With \(q=\alpha/2,q'=1-\alpha/2\)
the difference bound gives \(d_\alpha(r)>\bar d_\alpha/(1-r)\),
so the ratio is below \(c_\alpha^{\rm opt}\).
If both roots contribute, write
\(d_\alpha(r)=w_{\alpha/2}(r)+w_{\alpha/2}(1-r)\).
Summing the bounds for \(w_\alpha\) and \(w_{\alpha/2}-w_\alpha\)
at \(r\) and \(1-r\) yields
\[
 h_\alpha(r)<\frac{\log(1/\alpha)}{r(1-r)},\qquad
 d_\alpha(r)-h_\alpha(r)>\frac{\log 2}{r(1-r)} .
\]
Thus the ratio is below \(\log(1/\alpha)/\log(2/\alpha)<c_\alpha^{\rm opt}\).
Including \(h_\alpha(r)=0\), the limit in Step~2 gives no mass to
the closed set \([c_\alpha^{\rm opt},\infty)\), proving
\eqref{eq:relative-length} by the portmanteau theorem.

For small enough \(r>0\), \(w_\alpha(r)<0<w_\alpha(1-r)\).
As \(r\downarrow0\), the derivation of \eqref{eq:ci-shape-boundary} gives
\(rh_\alpha(r)=-r w_{1-\alpha}(r)\to\log(1/\alpha)\) and
\(rd_\alpha(r)\to\bar d_\alpha\). Since the ratio is continuous and
strictly below its boundary limit on \((0,1)\), uniformity of
\(\mathsf R\) gives a nondegenerate law with essential supremum
\(c_\alpha^{\rm opt}\).\hfill\(\square\)
\Needspace{8\baselineskip}
\section{Proof of Theorem~\ref{thm:active-only}\textup{(b)}}
\label{app:active-only}
Given \(\mathcal S^0=(X,E,J)\), likelihood ratios yield a confidence
interval of finite expected length for every \(n,p\). For \(p<n\),
we use both signs of each active coefficient to restrict the
candidates further and obtain \eqref{eq:active-rates}.

\subsection{A confidence interval for all sample sizes}
\label{sec:active-finite}
\hypertarget{active-finite}{}%
\proofstep{1}{Conditional coverage and integrability}
For almost every \(X\), the rank is \(\min(n,p)\) and the Lasso
solution is unique for every response \cite{Tib13}.
We work with such designs, \(E\ne\varnothing\) and \(Y\) off
the selection boundaries. Otherwise set \(C_n^\circ=\{0\}\)
and \(R_\alpha=0\).

For \(\mu=Xb\), put \(a=X_E^\top\mu\), \(g=(K_E^{-1})_{\cdot J}\),
so the target is \(\eta_E^\top\mu=g^\top a\).
For each such \(X\) and feasible \(E,J\), normalizing the Gaussian
density over all responses selecting \(E\) defines the conditional
laws for all \(b\) simultaneously. The sampling factor \(1/|E|\)
cancels, giving the likelihood ratio relative to \(b=0\),
\[
 L_b=\frac{\exp(\mu^\top Y/\sigma^2)}
 {\E_0[\exp(\mu^\top Y/\sigma^2)\mid\mathcal S^0]} .
\]
Since \(\E_b[L_b^{-1}\mid\mathcal S^0]=1\),
Markov's inequality gives
\begin{equation}
 \Pp_b\{L_b\le\alpha/2\mid\mathcal S^0\}\le\alpha/2 .
 \label{eq:active-radius}
\end{equation}

Thus \([-R_\alpha,R_\alpha]\), with
\(R_\alpha=\max\{\sigma\sqrt n,\sup_{b:L_b>\alpha/2}|g^\top a|\}\),
has conditional coverage at least \(1-\alpha/2\).
Gaussian domination gives continuity of \(L_b\) in \(b\), so the
supremum over this open set can be taken over rational vectors
and \(R_\alpha\) is measurable.

Suppose every response in \(B(Y,r_{\rm in})\), \(0<r_{\rm in}\le1\),
selects \(E,s_E\). If all responses in \(B(h,r_{\rm in}/2)\) select \(E\),
then for every \(b\) with \(L_b>\alpha/2\),
\[
 \mu^\top(h-Y)\le \|h\|^2/2+ Cn\log(Cn/r_{\rm in}).
\]
Restrict the denominator of \(L_b\) to the cube of side
\(r_{\rm in}/\sqrt n\) centered at \(h\). Conditioning divides by
a probability at most one. For \(x\) uniform on the cube, Jensen's inequality gives
\(\sigma^2\log\E\exp\{(\mu^\top x-\|x\|^2/2)/\sigma^2\}
\ge\mu^\top h-\|h\|^2/2-r_{\rm in}^2/24\).
Include the volume and Gaussian normalizer to get the bound.

Write \(D_{\rm in}=(1+\|Y\|)^2+n\log(Cn/r_{\rm in})\).
Taking \(h=Y+r_{\rm in}\mu/(2\|\mu\|)\) for \(\mu\ne0\) gives
\(\|\mu\|\le CD_{\rm in}/r_{\rm in}\).
Next project \(\mu\) onto \(\operatorname{span}(X_i)\), \(i\in E\),
and write the projection as \(w_i=tX_i\).
Take \(h=\pm Y+w_i\), choosing the sign so the \(i\)th Lasso
coefficient at \(\pm Y\) has the sign of \(t\) if \(t\ne0\).
Reflection reverses all signs, and translation by \(tX_i\) adds
\(t\) to this coefficient throughout the chosen ball, preserving
the residual and active set. Since \(\mu^\top w_i=\|w_i\|^2\), we get
\[
 \|w_i\|^2/2\le C D_{\rm in}+3\|Y\|\|\mu\|
 \le C(1+\|Y\|)D_{\rm in}/r_{\rm in}.
\]
Since \(\|\eta_E\|^2=(K_E^{-1})_{JJ}\) and
\(\eta_E=X_Eg\) with \(\|g\|\le s_{\min}(X_E)^{-2}\), we obtain
\[
 |\eta_E^\top\mu|
 \le\min\left\{\frac{\|\mu\|}{s_{\min}(X_E)},
 \frac{\sqrt{|E|}\|X\|_{\op}\max_{i\in E}\|w_i\|}{s_{\min}(X_E)^2}\right\}.
\]

Taking the geometric mean of these bounds and using
\(\|\mu\|\le CD_{\rm in}/r_{\rm in}\) and
\(\log(Cn/r_{\rm in})\le C'nr_{\rm in}^{-1/15}\), we obtain
\[
 R_\alpha\le P(n,1+\|X\|_{\op},1+\|Y\|)\{1+s_{\min}(X_E)^{-1}\}^{3/2}r_{\rm in}^{-4/5}
\]
for a fixed polynomial \(P\). Take \(r_{\rm in}\) to be the
smaller of one and half the distance to the nearest boundary
hyperplane of any signed selection event in response space. Given \(X\),
the Gaussian probability of a strip of width \(u\) about any
hyperplane is at most \(Cu\). Since the number of hyperplanes
is bounded in terms of \(n,p\), a union bound and integration
give \(\E_b[r_{\rm in}^{-q}\mid X]\le C_{n,p,q}\) for \(0<q<1\).

When \(|E|=n\), a fixed square Gaussian submatrix has a nonintegrable
reciprocal smallest singular value. Selection allows us to remove one direction.
Fix a candidate set \(E\) with \(1\le |E|\le n\) and signs \(s_E\).
Choose a deterministic matrix \(U\) with orthonormal columns spanning
\(s_E^\perp\) in \(\R^{|E|}\), taking \(s_{\min}(X_EU)^{-1}=0\)
if \(|E|=1\).
Whenever \(E,s_E\) are selected, every \(v\in\R^{|E|}\) satisfies
\(\lambda|s_E^\top v|=|r^\top X_Ev|\le \|Y\|\|X_Ev\|\).
Decomposing \(v\) along \(s_E\) and \(s_E^\perp\) gives
\[
 \frac{1}{s_{\min}(X_E)}
 \le \frac{\|Y\|}{\lambda}+
 \frac{1+\|X\|_{\op}\|Y\|/\lambda}{s_{\min}(X_EU)} .
\]
Under the marginal law of \(X\) for these fixed indices and
signs, \(X_EU\) has \(|E|-1\le n-1\) independent Gaussian columns
with covariance \(I_n/n\), so
\(s_{\min}(X_EU)^{-1}\) has moments of all orders below two.
To see this, observe that for \(l\le n\) such columns the squared
reciprocal of the smallest singular value is bounded by the
trace of the inverse Gram matrix. Each diagonal entry of this
inverse is the reciprocal squared distance of one column from
the span of the others and hence has law \(n/\chi^2_{n-l+1}\).

On the event that \(E,s_E\) are selected, we substitute the KKT
bound for \(s_{\min}(X_E)^{-1}\) before bounding the selection
indicator by one. Since \((4/5)(9/8)<1\), the factor
\(r_{\rm in}^{-4/5}\) has bounded \(L^{9/8}\) norm conditional
on \(X\). Applying H\"older's inequality with exponents \(9/8\)
and \(9\), we obtain
\[
 \E_b[R_\alpha\ind_{\{\text{selection of }E,s_E\}}\mid X]
 \le C_{n,p,b}(1+\|X\|_{\op})^C\{1+s_{\min}(X_EU)^{-1}\}^{3/2}.
\]
The right-hand side is integrable by H\"older's inequality since
\(3/2<2\) and \(\|X\|_{\op}\) has moments of every order. Summing
over \(E,s_E\) proves \(\E_b R_\alpha<\infty\).

\subsection{Additional restrictions and conditional coverage}
\label{sec:active-coverage}
\hypertarget{active-coverage}{}%
For \(p<n\) take the least \(j\ge2\) with \(2^{-j}\le p/n\le1-2^{-j}\).
Use \(c_0=\varsigma_-^2,\ C_0=\varsigma_+^2\) from Lemma~\ref{lem:gap}
at \(\bar\kappa=1,\ \bar\rho=1-2^{-j}\) and \(A=32\).
Unless \(p<n,\ c_0 I_p\preceq K=X^\top X\preceq C_0 I_p\) and
\(n^{-A}\le\alpha/16\), keep \(C_n^\circ=[-R_\alpha,R_\alpha]\).

Otherwise apply the tests in Step~5. Choose \(d,D_0,h\) in order,
then \(C_*\) from the Gaussian tail bounds in Step~11.
Next choose \(\delta_*\), then \(C_A,C_\alpha\). All depend only on
\(\alpha,\lambda,\sigma,c_0,C_0\).

\proofstep{2}{Two conditional laws}
Write \(I=[p]\setminus E\) and \(z=X^\top r\).
Empty sums and maxima of nonnegative quantities are zero.
The KKT conditions give
\[
 X^\top Y=K\widehat b+z,\qquad
 z_E=\lambda s_E,\qquad z_I\in(-\lambda,\lambda)^{|I|}.
\]

As \(X^\top\) is onto, each orthant is feasible for every interior
\(z_I\). On each orthant the map \((\widehat b_E,z_I)\mapsto X^\top Y\)
has absolute Jacobian \(\det K_E\). With \(z_E=\lambda\sign(t)\),
expanding the Gaussian exponent gives the conditional density at
\((t,z_I)\) given \(\mathcal S^0\),
\begin{equation}
 \frac1{N_b}\exp\left\{
 \frac{a^\top t+b^\top z-t^\top K_Et/2-\lambda\|t\|_1
                  -z^\top K^{-1}z/2}{\sigma^2}\right\}.
 \label{eq:active-density}
\end{equation}
With \(N_b\) the normalizing constant over all orthants and the
cube, the likelihood ratio in these coordinates is
\(L_b=(N_0/N_b)\exp\{(a^\top\widehat b_E+b^\top z)/\sigma^2\}\).

For the tests based on \(e=X_E^\top Y-a\),
condition on \(\mathcal S^0,\widehat b_{E\setminus\{i\}},z_I\) for \(i\in E\).
Under this conditioning both signs of \(\widehat b_i\) remain
feasible, and \eqref{eq:active-density} gives a density for
\(\widehat b_i\) at \(x\) proportional to
\[
 \exp\left\{\frac{-K_{ii}(x-\bar\mu_i)^2/2+\xi_i\sign x-\lambda|x|}{\sigma^2}\right\},
\]
where we set
\[
 \bar\mu_i=\frac{a_i-\sum_{j\in E\setminus\{i\}}K_{ij}\widehat b_j}{K_{ii}},
 \quad
 \xi_i=\lambda\left(b_i-\sum_{j\ne i}(K^{-1})_{ij}z_j\right).
\]
For \(u=\sqrt{K_{ii}}(x-\bar\mu_i)/\sigma\), subtract a constant from
the log density relative to a standard normal. The remainder has absolute value
\(\bigl|\xi_i\sign x-\lambda(|x|-|\bar\mu_i|)\bigr|/\sigma^2
\le |\xi_i|/\sigma^2+C|u|\). Bounding the numerator and denominator
of the conditional mean of \(e^{u^2/4}\) by Gaussian integration
therefore gives an upper bound \(Ce^{2|\xi_i|/\sigma^2}\).
Since \(e_i=\sigma\sqrt{K_{ii}}u+\lambda\sign x\), Markov's inequality gives
\begin{equation}
 \Pp_b\{e_i^2>v\mid\mathcal S^0,\widehat b_{E\setminus\{i\}},z_I\}
 \le C\exp(C|\xi_i|-cv),\qquad v>0.
 \label{eq:active-sign-test}
\end{equation}

For the remaining tests, condition on \(\mathcal S^0,s_E\).
The active estimates and inactive scores \(y=(\widehat b_E,z_I)\) range over
\(\prod_i\mathcal I_i\), where
\(\mathcal I_i=\{x:s_i x>0\}\) for \(i\in E\) and
\(\mathcal I_i=(-\lambda,\lambda)\) for \(i\in I\).
By \eqref{eq:active-density}, the density of \(y\) on this product is
proportional to \(\exp\{(q^\top y-y^\top D y/2)/\sigma^2\}\) with
\[
 D=\diag(K_E,(K^{-1})_{II}),\qquad
 q=(a-\lambda s_E,\ b_I-(K^{-1})_{IE}\lambda s_E).
\]
To make the coordinates conditionally independent, fix
\(d>\max(C_0,c_0^{-1})\) and set
\[
 F=(dI_p-D)^{1/2},\qquad Z=Fy/\sigma+W,\qquad W\sim N(0,I_p)
\]
with \(W\) independent of the data and \(J\).
Conditioning on \(Z\) multiplies the density by a factor proportional
to \(\exp(-\|Z-Fy/\sigma\|^2/2)\). Since \(D+F^\top F=dI_p\),
completing the square gives independent \(N(\nu_i,\sigma_*^2)\)
coordinates truncated to \(\mathcal I_i\), where
\[
 \nu=(q+\sigma FZ)/d,\qquad \sigma_*^2=\sigma^2/d,\qquad
 d_i=1+\dist(\nu_i,\mathcal I_i).
\]
Denote expectation given \(\mathcal S^0,s_E,Z\) by \(\E_\nu\).
Superscript \(\beta\) evaluates quantities at \(b=\beta\) with the same
\(s_E,Z\). For \(H=K_E^{-1}X_E^\top X_I\), substituting
\(b_E=K_E^{-1}a-Hb_I\) gives
\begin{equation}
 \begin{aligned}
 b_E-\beta_E&=d\{K_E^{-1}(\nu_E-\nu_E^\beta)-H(\nu_I-\nu_I^\beta)\},\\
 \eta_E^\top Xb&=g^\top\{d\nu_E+\lambda s_E-\sigma(FZ)_E\}.
 \end{aligned}
 \label{eq:active-linear}
\end{equation}

\proofstep{3}{Boundary bias correction and inactive scores}
For the truncated normal density \(f_i\) on \(\mathcal I_i=(l_i,u_i)\),
integration by parts using \(\sigma_*^2 f_i'(x)=-(x-\nu_i)f_i(x)\)
gives
\[
 \begin{aligned}
 \E_\nu y_i-\nu_i&=\sigma_*^2\{f_i(l_i)-f_i(u_i)\},\\
 \Var_\nu y_i&=\sigma_*^2\left\{1-
 [(x-\E_\nu y_i)f_i(x)]_{l_i}^{u_i}\right\}\le\sigma_*^2.
 \end{aligned}
\]
Use interior limits at finite endpoints and zero at infinity.
Every exponential tilt simply shifts \(\nu_i\), so the log moment
generating function has second derivative at most \(\sigma_*^2\).
Thus \(y_i-\E_\nu y_i\) is sub-Gaussian with proxy \(\sigma_*^2\).
Also \(\sup f_i\le Cd_i\), since \(f_i\ge c\sup f_i\) within \(c/d_i\) of a maximizer on the closed interval.

Set \(N=2\lceil10(1+\log n)\rceil\) and \(w=\min(1,\lambda)\).
Step~5 uses two bandwidths to estimate the endpoint densities.
The first identity in \eqref{eq:active-linear} mixes active and inactive
coordinates, so the row tests in \eqref{eq:active-tests} use a fixed
bandwidth \(h\) that fits even the bounded inactive intervals.
At fixed \(s_E,Z\), the target depends on \(\nu\) only through
\(\nu_E\). On the half-lines for \(i\in E\setminus J\), Step~4 widens
the bandwidth to order \(\sqrt N\). This reduces the variance bound
from \(CN^2d_i\) to \(CN^{3/2}d_i\), giving the \(N^{3/4}\) scale
in \eqref{eq:active-target-tests}.

In Steps~3 and~4, let \(P_j\) be the Legendre polynomial of degree \(j\)
with \(P_j(1)=1\). For \(i\in I\), the density concentrates near an
endpoint when \(d_i\) is large. To detect this, measure the distance
\(x=\lambda\pm z_i\) from either endpoint and define
\[
 \psi(x)=\ind_{[0,w]}(x)\exp\{x^2/(2\sigma_*^2)\}P_N(1-2x/w).
\]
The density \(f\) of \(x\) is \(f(0)e^{\gamma x-x^2/(2\sigma_*^2)}\)
on \((0,2\lambda)\), with \(\gamma=(\lambda\pm\nu_i)/\sigma_*^2\)
using matching signs. Rodrigues' formula, \(N\) integrations by
parts and evenness of \(N\) give
\[
 \E_\nu\psi(x)=f(0)\frac{(-\gamma)^N}{N! w^N}
       \int_0^w x^N(w-x)^N e^{\gamma x}\dd x\ge0 .
\]
For \(|\nu_i|\le C\sqrt N\), \(|\gamma|+f(0)\le C'\sqrt N\)
implies \(\E_\nu\psi(x)\le C'\sqrt N e^{C'\sqrt N}(C'\sqrt N)^N/N!=O(n^{-3})\).

For \(|\nu_i|>\lambda\), measure \(x\) from the nearer endpoint
so that \(-\gamma=(d_i-1)/\sigma_*^2>0\). Integrating the upper
bound \(f(0)e^{\gamma x}\) for the density gives \(f(0)\ge|\gamma|\).
Changing variables to \(|\gamma|x\) and applying Markov's inequality
to \(U\sim\operatorname{Gamma}(N+1,1)\), we obtain
\[
 \E_\nu\psi(x)\ge\E(1-U/(|\gamma|w))_+^N
 \ge\tfrac12\{1-2(N+1)/(|\gamma|w)\}_+^N .
\]
With \(R=D_0N\), the ratio \(2(N+1)/(|\gamma|w)\) is at most
\(C/D_0\) for \(d_i\ge R\) and at most \(C/N\) for \(d_i\ge N^2\).
Since \(N=O(\log n)\) as \(n\to\infty\), we can choose a fixed \(D_0\) large enough
that for all sufficiently large \(n\),
\begin{equation}
 \E_\nu\psi(x)\ge n^{-1/20}\quad(d_i\ge R),\qquad
 \E_\nu\psi(x)\ge c\quad(d_i\ge N^2).
 \label{eq:active-detect}
\end{equation}

To correct \(\E_\nu y_i-\nu_i\) for every coordinate, fix
\(0<h\le w\) sufficiently small and use the kernel
\[
 \mathcal K_h(x)=h^{-1}\ind_{[0,h]}(x)
 \sum_{j=0}^{N-1}(2j+1)P_j(1-2x/h).
\]
Integration against \(\mathcal K_h\) reproduces evaluation at
zero for polynomials of degree below \(N\). Orthogonality
and \(|P_j|\le1\) on \([-1,1]\) give
\(\|\mathcal K_h\|_\infty\le N^2/h\),
\(\int\mathcal K_h^2=N^2/h\) and \(\int|\mathcal K_h|\le N\).
Taking \(\mathcal K_h(\infty)=0\), we define the bias-corrected
estimator, its bias and its centered part by
\[
 \widehat\nu_i=y_i-\sigma_*^2\{\mathcal K_h(y_i-l_i)-\mathcal K_h(u_i-y_i)\},
 \quad B_i=\E_\nu\widehat\nu_i-\nu_i,\quad
 \zeta_i=\widehat\nu_i-\E_\nu\widehat\nu_i.
\]
Uniformly in the means, we have
\begin{equation}
 \Var_\nu\widehat\nu_i\le C N^2 d_i,\qquad
 |B_i|\le\begin{cases}
 C n^{-3},&d_i<R,\\
 C(d_i+N\sqrt{d_i}),&d_i\ge R .
 \end{cases}
 \label{eq:active-kernel}
\end{equation}
The variance and large-\(d_i\) bias bounds follow by
Cauchy--Schwarz from the integration by parts identities,
\(\sup f_i\le Cd_i\) and \(\int\mathcal K_h^2=N^2/h\).

For \(d_i<R\) the normalized Gaussian extends analytically to the
disk of radius \(2h\) about either finite endpoint with modulus at
most \(M=CR\exp(CRh+Ch^2)\). Indeed, the truncation probability is
bounded below for interior means, and exterior means lie within
\(R+2\lambda\) of each finite endpoint with \(f_i\le CR\) there.
On the inward segment of length \(h\), Cauchy's estimate bounds the
remainder after degree \(N-1\) by \(2^{1-N}M\). Polynomial reproduction
and \(\int|\mathcal K_h|\le N\) give
\(|B_i|\le CNM2^{-N}=O(n^{-3})\) for fixed \(CD_0h<(\log 2)/2\).

\proofstep{4}{A larger bandwidth for estimating the projection coefficient}
For \(i\in E\setminus J\), we use the even-degree terms of the
wider kernel to control its bias. Fix \(\delta_*>0\) sufficiently
small, put \(h_*=\delta_*\sqrt N\) and define
\[
 \begin{gathered}
 U_j(x)=h_*^{-1}\ind_{[0,h_*]}(x)
 \exp\{(x^2-h_*x)/(2\sigma_*^2)\}(2j+1)P_j(1-2x/h_*),\\
 \mathcal K_*(x)=\sum_{0\le j<2N}U_j(x),\qquad
 \Psi(x)=\sum_{\substack{N\le j<2N\\j\ {\rm even}}}U_j(x),\\
 \widetilde\nu_i=\widehat b_i-s_i\sigma_*^2\mathcal K_*(|\widehat b_i|).
 \end{gathered}
\]
Since the exponential factor is at most one on the support of
the kernel, orthogonality of the unweighted polynomials gives
\(\int\mathcal K_*^2+\int\Psi^2\le C N^2/h_*\). Together with
\(\sup f_i\le C d_i\), this yields
\begin{equation}
 \Var_\nu\widetilde\nu_i+\Var_\nu\Psi(|\widehat b_i|)\le C N^{3/2}d_i .
 \label{eq:active-wide-var}
\end{equation}
To bound \(\widetilde B_i=\E_\nu\widetilde\nu_i-\nu_i\), we use
the fact that \(\E_\nu\Psi(|\widehat b_i|)\ge0\) for every mean.
We show that for any given \(C_*>0\) we can choose \(\delta_*\)
sufficiently small that
\begin{equation}
 \begin{aligned}
 |\widetilde B_i|+\E_\nu\Psi(|\widehat b_i|)&\le C n^{-3}
                   &&(s_i\nu_i\ge-C_*\sqrt N),\\
 |\widetilde B_i|&\le C\E_\nu\Psi(|\widehat b_i|)
                   &&(s_i\nu_i<0,\ d_i<R),\\
 |\widetilde B_i|&\le C d_i
                   &&(s_i\nu_i<0).
 \end{aligned}
 \label{eq:active-wide-bias}
\end{equation}
Multiplication by the exponential in \(U_j\) turns the density of
\(x=|\widehat b_i|\) into \(f_i(0)\exp\{(s_i\nu_i-h_*/2)x/\sigma_*^2\}\).
Rodrigues' formula gives nonnegative expectations for even \(j\).
For \(s_i\nu_i\ge-C_*\sqrt N\), the modified density on \(|x|\le2h_*\)
has modulus at most \(C\sqrt N\exp\{C(C_*\delta_*+\delta_*^2)N\}\).
Use \(f_i(0)\le Cd_i\) for \(s_i\nu_i<0\) and complete the square
with \(f_i(0)\le Ce^{-\nu_i^2/(2\sigma_*^2)}\) otherwise.
The polynomial parts of \(\mathcal K_*\) and \(\Psi\) have \(L_1\)
norms at most \(CN\) by orthogonality and integrate the degree-\((N-1)\)
Taylor polynomial to \(f_i(0)\) and zero, respectively.
The remainder bound in Step~3 gives the first line of
\eqref{eq:active-wide-bias} for small \(\delta_*\).

For \(s_i\nu_i<0\) the bias is determined by just two coefficients.
With \(a_*=(h_*/2-s_i\nu_i)h_*/\sigma_*^2>0\), put
\[
 I_j=\int_0^1 e^{-a_*u}P_j(1-2u)\dd u
 =\frac{a_*^j}{j!}\int_0^1u^j(1-u)^j e^{-a_*u}\dd u>0.
\]
The polynomial identity
\(\sum_{j=0}^{m-1}(2j+1)P_j=P_m'+P_{m-1}'\)
telescopes. Integrating by parts at \(m=2N\) gives
\[
 \frac{|\widetilde B_i|}{\sigma_*^2 f_i(0)}
 =1-\sum_{j<2N}(2j+1)I_j
 =\frac{a_*}{2}(I_{2N-1}+I_{2N})\le 1 .
\]
This gives the last bound in \eqref{eq:active-wide-bias}. Also,
integrating the derivative of \(u^{j+1}(1-u)^{j+1}e^{-a_*u}\)
gives \(I_{j+1}/I_j=\E_j(1-2u)\le1\), with density proportional to
\(u^j(1-u)^j e^{-a_*u}\) for \(\E_j\). For \(d_i<R\),
\(a_*\le CN^{3/2}\), whereas
\[
 \E_\nu\Psi(|\widehat b_i|)/f_i(0)
 =\sum_{\substack{N\le j<2N\\j\ {\rm even}}}(2j+1)I_j
 \ge cN^2 I_{2N-1}.
\]
This proves the middle bound as well.

\proofstep{5}{Test inversion and conditional coverage}
To separate the diagonal contribution in \eqref{eq:active-linear},
let \(v_i^\top\) be row \(i\in E\) of \((K_E^{-1},-H)\) with
\(v_{ii}\) set to zero. The two blocks act on \(\zeta_E,\zeta_I\)
from the fixed-bandwidth correction in Step~3. For \(C_A\)
sufficiently large, we require
\begin{equation}
 \begin{gathered}
 e_i^2<C_A(N+|\xi_i|),\\
 |v_i^\top\zeta|< C_A\left[N^{3/2}
 (1+\textstyle\sum_j v_{ij}^2 d_j)^{1/2}+N^3\|v_i\|_\infty\right],\\
 \left|\sum_{j\in I}\{\psi(\lambda\pm z_j)-\E_\nu\psi(\lambda\pm z_j)\}\right|
 < C_A\sqrt{nN}.
 \end{gathered}
 \label{eq:active-tests}
\end{equation}
Require the first two bounds for all \(i\in E\) and the third
for both signs. For the first, conditioning on
\(\mathcal S^0,\widehat b_{E\setminus\{i\}},z_I\) fixes \(\xi_i\)
while \(s_i\) can vary. Apply \eqref{eq:active-sign-test}
at the stated threshold since \(e_i^2\) has no atoms.

For the other two, condition on \(\mathcal S^0,s_E,Z\).
The linear term \(v_i^\top(y-\E_\nu y)\) is sub-Gaussian with
bounded proxy since \(\|v_i\|\le C\). Apply Bernstein's inequality
to the independent centered corrections, with total variance at
most \(CN^2\sum_jv_{ij}^2d_j\) and individual bound \(CN^2\|v_i\|_\infty\),
and Hoeffding's inequality to the bounded \(\psi\) terms.
Averaging each bound back to \(\mathcal S^0\) and summing gives
failure probability at most \(n^{-A}\) under \(\Pp_b\) for \eqref{eq:active-tests}.

For \(g^\top\nu_E\) in \eqref{eq:active-linear}, we test \(\nu_J\)
separately. The two sums over \(i\in E\setminus J\) use the wider
kernel and its even-degree terms from Step~4. We require
\begin{equation}
 \begin{aligned}
 |\nu_J-\widehat b_J|&<C_\alpha(1+|\widehat b_J|^{-1}),\\
 \left|\sum_i g_i(\widetilde\nu_i-\E_\nu\widetilde\nu_i)\right|
 &< C_\alpha N^{3/4}\left(1+\sum_i g_i^2d_i\right)^{1/2},\\
 \left|\sum_i |g_i|\{\Psi(|\widehat b_i|)-\E_\nu\Psi(|\widehat b_i|)\}\right|
 &< C_\alpha N^{3/4}\left(1+\sum_i g_i^2d_i\right)^{1/2}.
 \end{aligned}
 \label{eq:active-target-tests}
\end{equation}

Conditional on \(\mathcal S^0,s_E,Z\), each failure probability
is at most \(\alpha/64\) for large enough \(C_\alpha\). For the sums
this follows from independence, \eqref{eq:active-wide-var} and
Chebyshev's inequality. For \(s_J\nu_J\ge0\) use the Gaussian tail
bound with truncation probability at least \(1/2\). Otherwise put
\(u=-s_J\nu_J\), \(x=|\widehat b_J|\). Integrating the derivative
of \(x\exp\{-(x+u)^2/(2\sigma_*^2)\}\) over the positive half-line gives
\(\E_\nu[x(x+u)]=\sigma_*^2\). Since
\((x+u)/(1+1/x)\le x(x+u)\), Markov's inequality suffices.

Given \(X,Y,J\), let \(\pi_b\) be the probability over \(W\) of passing
\eqref{eq:active-tests} and \eqref{eq:active-target-tests}. Let \(C_n^\circ\) be the closed convex hull of
\begin{equation}
 \{g^\top a:\ b\in\R^p,\ L_b>\alpha/2,\ \pi_b>3/4\},
 \label{eq:active-interval}
\end{equation}
or \(\{0\}\) if empty. Thus \(\operatorname{Leb}(C_n^\circ)\le2R_\alpha\).
Gaussian integration makes \(\pi_b\) measurable for fixed \(b\).
For fixed data and \(W\), local Gaussian domination makes both sides of
each test continuous in \(b\). Strict inequalities and Fatou's lemma
make \(\pi_b\) lower semicontinuous. The accepted vectors form an open
set, so restricting \(b\) to \(\mathbb Q^p\) preserves emptiness and
the closed convex hull. Hence \(C_n^\circ\) has a measurable graph.

Averaging the last three bounds over \(s_E,Z\) and using
\(n^{-A}\le\alpha/16\), Markov's inequality gives
\[
 \Pp_b\{\pi_b\le3/4\mid\mathcal S^0\}
 \le4\E_b[1-\pi_b\mid\mathcal S^0]
 \le4(\alpha/16+3\alpha/64)\le\alpha/2 .
\]
Together with \eqref{eq:active-radius} this proves coverage.

\subsection{Uniform length bounds in proportional dimensions}
\label{sec:active-rates}
\hypertarget{active-rates}{}%
We work under \(\Pp_\beta\) uniformly over the ratios and signals
in \eqref{eq:active-rates} as \(n\to\infty\). Our goal is
\eqref{eq:active-distance}, a bound on \(|g^\top a-\theta|\) for
every \(b\) with \(L_b>\alpha/2\) passing the tests at fixed auxiliary noise.
Steps~6--10 bound the candidate norms and design quantities.
Steps~11--12 control the bias from inactive and active coordinates.
Step~13 averages over the noise and bounds the interval length.

\proofstep{6}{Bounds on candidate vectors from the likelihood ratio}
Suppose \(p<n\), \(c_0I_p\preceq K\preceq C_0I_p\)
and \(\|\widehat b\|\le C\sqrt n\). We also assume that for
some \(\xi>0\),
\begin{equation}
 \lambda(\|Hu\|_1+s_E^\top Hu)+\lambda\|u\|_1-z_I^\top u
 \ge \xi\sqrt n\|u\|\qquad (u\in\R^{|I|}).
 \label{eq:active-slack}
\end{equation}
This condition is vacuous for \(I=\varnothing\). Steps~7--8 verify
the hypotheses outside an event of probability \(Ce^{-cn}\).
We show that \(L_b>\alpha/2\) forces \(\|a\|+\|b\|\le C\sqrt n\).
Applying \eqref{eq:active-slack} to \(b_I\) and substituting
\(b_E=K_E^{-1}a-Hb_I\) gives
\[
 \lambda\|b\|_1-b^\top z
 \ge \xi\sqrt n\|b_I\|-2\lambda\|K_E^{-1}a\|_1
 \ge \xi\sqrt n\|b_I\|-C\sqrt n\|a\| .
\]

In \eqref{eq:active-density} integrate each inactive score over the
interval of length \(0<\epsilon<\lambda\) at \(\lambda\sign b_i\)
(here \(\sign(0)=1\) on both \(E\) and \(I\)).
Then \(b_I^\top z_I\ge\lambda\|b_I\|_1-\epsilon\sqrt n\|b_I\|\)
and \(z^\top K^{-1}z\le Cn\). Compare two unit cubes for \(t\).
On \(0<t_i\sign b_i<1\) for \(i\in E\), \(b_E^\top z_E=\lambda\|b_E\|_1\)
and \(\|t\|\le\sqrt n\). On \(\omega a+[0,1]^{|E|}\) with
\(0<\omega<C_0^{-1}\), \(b_E^\top z_E\ge-\lambda\|b_E\|_1\)
and \(a^\top t-t^\top K_Et/2-\lambda\|t\|_1
\ge c\|a\|^2-C\sqrt n\|a\|-Cn\).
Taking the larger lower bound, including the volume \(\epsilon^{|I|}\),
gives
\[
 \begin{aligned}
 \sigma^2\log N_b\ge{}& \lambda\|b\|_1-\epsilon\sqrt n\|b_I\|-C_\epsilon n
                  -C\sqrt n\|a\|\\
 &+\max\{0,c\|a\|^2-2\lambda\|b_E\|_1\}.
 \end{aligned}
\]
To retain part of this quadratic term, we bound the maximum from
below by \(\gamma\) times its second argument for any
\(\gamma\in(0,1)\). Using \(|a^\top\widehat b_E|\le C\sqrt n\|a\|\),
\(\|b_E\|_1\le C\sqrt n(\|a\|+\|b_I\|)\) and
\(N_0\le(2\lambda)^{|I|}(2\pi\sigma^2/c_0)^{|E|/2}\) gives
\[
 \sigma^2\log L_b\le C_\epsilon n+C\sqrt n\|a\|
 -(\xi-\epsilon-C\gamma)\sqrt n\|b_I\|-c\gamma\|a\|^2 .
\]
Choose \(\epsilon,\gamma\) with \(\xi-\epsilon-C\gamma>0\).
Completing the square shows that \(L_b>\alpha/2\) forces
\(\sqrt n\|b_I\|+\|a\|^2\le Cn\). Substitute in \(b_E=K_E^{-1}a-Hb_I\)
to conclude.

\proofstep{7}{Design bounds, active set size and inactive scores}
Except on an event of probability at most
\(Ce^{-cn}\), we have
\begin{equation}
 c_0I_p\preceq K\preceq C_0I_p,\qquad
 \|Y\|\le C\sqrt n,\qquad \|(I_n-P_X)Y\|\ge c\sqrt n .
 \label{eq:active-design}
\end{equation}
Only finitely many \(j\) in Section~\ref{sec:active-coverage} occur.
Apply Lemma~\ref{lem:gap} for each, and chi-square concentration to
\(\|Y\|^2/(\sigma^2+\|\beta\|^2/n)\sim\chi_n^2\) and
\(\|(I_n-P_X)Y\|^2/\sigma^2\mid X\sim\chi^2_{n-p}\).
As \(\|r\|\le\|Y\|\), on \eqref{eq:active-design} we have
\(\|\widehat b\|\le C\sqrt n\) and
\(\|(I_n-P_E)r\|\ge\|(I_n-P_X)Y\|\ge c\sqrt n\).

To bound the size of the active set from below, fix \(X\)
satisfying the spectral bounds and consider a deterministic set
\(B\subseteq[p]\) with signs \(v\) on \(B\). Selection of
\(B,v\) requires
\[
 X_{-B}^\top\{(I_n-P_B)Y+\lambda X_BK_B^{-1}v\}
 \in[-\lambda,\lambda]^{p-|B|},
\]
with the active term omitted for \(B=\varnothing\). Before selection
the covariance dominates \(\sigma^2c_0 I_{p-|B|}\), since
\(\min_w\|X_{-B}u-X_Bw\|^2\ge c_0\|u\|^2\). Split off an independent
\(N(0,\sigma^2 c_0 I_{p-|B|})\) component. Given the remainder, the
cube probability is at most \(q_0^{p-|B|}\), where
\(q_0=\Pp\{|N(0,\sigma^2 c_0)|\le\lambda\}<1\).
Summing over sets and signs for small \(a_0\in(0,\kappa_-)\) gives
\[
 \Pp_\beta\{|E|\le a_0 n\mid X\}
 \le\sum_{j\le a_0 n}\binom pj 2^j q_0^{p-j}\le Ce^{-cn},
\]
as \(a_0\log(2e\kappa_+/a_0)+(\kappa_--a_0)\log q_0<0\).

The same decomposition limits the number of inactive scores
near the boundary of the cube. For each fixed \(\gamma>0\), we
can choose \(0<\eta<\lambda\) so small that, except with conditional
probability at most \(Ce^{-cn}\) given \(X\),
\begin{equation}
 \#\{i\in I:\lambda-|z_i|\le\eta\}\le\gamma n .
 \label{eq:active-band}
\end{equation}
A violation puts at least \(\lceil\gamma n\rceil\) inactive scores
in the union of two bands of total length \(2\eta\). There are at most \(4^p\) choices of
support, signs and marked inactive subset. The conditional
probability of violating \eqref{eq:active-band} is thus at most
\(4^p(2\eta/(\sigma\sqrt{2\pi c_0}))^{\lceil\gamma n\rceil}
\le e^{-cn}\) by the Gaussian density bound.

\proofstep{8}{Inactive directions and submatrix bounds}
For unit vectors \(u\) with large \(\|u\|_1\), \eqref{eq:active-band}
controls the inactive part of \eqref{eq:active-slack}.
For smaller \(\|u\|_1\) we use the active term \(\|Hu\|_1+s_E^\top Hu\).

Suppose \(I\ne\varnothing\). We condition on the variables in
Step~1 of Section~\ref{sec:sign-proof} and also on the inactive
scores, giving \(\mathcal D_I=\sigma(E,s_E,X_E,Y,z_I)\).
The full spectral bounds
in Step~7 depend on \(X_I\), so we first use only the
\(\mathcal D_I\)-measurable bounds \(|E|\ge a_0n\),
\(c_0I_{|E|}\preceq K_E\preceq C_0I_{|E|}\), \(\|Y\|,\|r\|\le C\sqrt n\)
and \(\|(I_n-P_E)r\|\ge c\sqrt n\).

For fixed \(E,s_E\), the active equations determine \(\widehat b,r\)
from \(X_E,Y\), so selection restricts \(X_I\) only through \(z_I\).
Before imposing these restrictions, \(P_rX_I\) and \((I_n-P_r)X_I\) are conditionally
independent given \(X_E,Y\) by \eqref{eq:posterior}, where
\(P_r=rr^\top/\|r\|^2\). Conditioning on \(z_I\) thus fixes
the first projection at \(rz_I^\top/\|r\|^2\) while preserving
the law of the second. It follows that for each fixed unit
vector \(u\in\R^{|I|}\), the conditional law of \(Hu\) given
\(\mathcal D_I\) is Gaussian with mean and covariance
\[
 \begin{aligned}
 \E_\beta[Hu\mid\mathcal D_I]
 &=K_E^{-1}X_E^\top\left\{(I_n-P_r)(Y-X_E\beta_E)
      \frac{\beta_I^\top u}{n\sigma_I^2}
              +r\frac{z_I^\top u}{\|r\|^2}\right\},\\
 \Cov_\beta(Hu\mid\mathcal D_I)
 &=\frac{u^\top\Sigma_Iu}{n}K_E^{-1}X_E^\top(I_n-P_r)X_EK_E^{-1} ,
 \end{aligned}
\]
where \(\sigma_I^2\) and \(\Sigma_I\) are as in Section~\ref{sec:posterior}.
The mean has norm at most
\(C(|\beta_I^\top u|+|z_I^\top u|)/\sqrt n\le C\).
The covariance eigenvalues lie in \([c/n,C/n]\) by
\eqref{eq:sigma-lower} and the inequality
\(\|(I_n-P_r)x\|\ge\|(I_n-P_E)r\|\|x\|/\|r\|\) for
\(x\in\col(X_E)\).

\emph{Lower bound for the slack.}
Set \(V=\diag(s_E)Hu\). Since \(\|\E_\beta[V\mid\mathcal D_I]\|\le C\)
and \(|E|\ge a_0 n\), at least half the coordinates have conditional
mean at least \(-C'/\sqrt n\). Each has conditional variance at
least \(c/n\), so its positive part has conditional mean at least
\(c'/\sqrt n\). Thus \(2\sum_i(V_i)_+\) has conditional mean at
least \(2c_1\sqrt n\). This function of \(V\) is \(2\sqrt{|E|}\)-Lipschitz
and the conditional covariance has norm at most \(C/n\).
Gaussian concentration therefore gives
\[
 \Pp_\beta\{\|Hu\|_1+s_E^\top Hu<c_1\sqrt n\mid\mathcal D_I\}
 \le Ce^{-c_2n}.
\]

Cover the unit spheres on supports of size at most
\(m=\lfloor\delta n\rfloor\) by \(\epsilon\)-nets of total size at most
\(\sum_{j=1}^m\binom{|I|}j(1+2/\epsilon)^j
\le\exp\{C_\epsilon\delta n\log(e/\delta)\}\).
Average the union bound over \(\mathcal D_I\) before intersecting
with \eqref{eq:active-design}, where the Lipschitz constant in
\(u\) is at most \(2\sqrt{|E|}\|H\|_{\op}\le C_2\sqrt n\).
Choose \(C_2\epsilon<c_1/4\), then \(C_\epsilon\delta\log(e/\delta)<c_2/2\).
Except with probability \(Ce^{-cn}\), the active sum is then at least
\(3c_1\sqrt n/4\) on every such sphere.

Keeping the \(m\) largest entries of \(u\) in modulus (or all if fewer)
and normalizing changes a unit vector by at most \(2\|u\|_1/\sqrt m\).
Thus for small fixed \(r_0>0\), the active sum is at least
\(c_1\sqrt n/2\) when \(\|u\|_1\le r_0\sqrt n\).
Otherwise \eqref{eq:active-band} with \(\gamma=r_0^2/4\)
and Cauchy--Schwarz give
\[
 \lambda\|u\|_1-z_I^\top u
 \ge\eta\sum_{i\in I:\lambda-|z_i|>\eta}|u_i|
 \ge\eta(\|u\|_1-\sqrt{\gamma n})\ge\eta r_0\sqrt n/2.
\]
Since both contributions to \eqref{eq:active-slack} are
nonnegative, the two cases give \eqref{eq:active-slack} by
homogeneity with
\(\xi=\min\{\lambda c_1/2,\eta r_0/2\}\).

\emph{Upper bounds on submatrices.}
With probability \(1-O(n^{-A})\), simultaneously
for all nonempty \(S\subseteq E\) and \(T\subseteq I\), we have
\begin{equation}
 \|H_{S,T}\|_{\op}\le C\sqrt{(|S|+|T|)N/n}.
 \label{eq:active-submatrix}
\end{equation}
We work on the \(\mathcal D_I\)-measurable event
\(\{\max_{i\in I}|\beta_i|\le C\sqrt N\}\). Column deletion in Step~9
bounds its failure probability by \(O(n^{-A})\). On this event the formula for the
conditional mean of \(Hu\) gives
\(\|\E_\beta[Hu\mid\mathcal D_I]\|\le C\sqrt{|T|N/n}\)
for unit \(u\) supported on \(T\).

For fixed support sizes, \(1/4\)-nets on the two unit spheres
give at most \((9p)^{|S|+|T|}\) pairs over all supports.
The bilinear form in \(H_{S,T}\) corresponding to each pair
has conditional variance at most \(C/n\). A Gaussian tail bound
and a union bound over all pairs and sizes therefore give
conditional probability \(O(n^{-A})\) that any form exceeds
\(C'\sqrt{(|S|+|T|)N/n}\) in absolute value for sufficiently
large \(C'\). Since the operator norm is at most twice the
maximum absolute value over the nets, averaging over \(\mathcal D_I\)
proves \eqref{eq:active-submatrix}.

\proofstep{9}{Row and small-coefficient bounds by column deletion}
With probability \(1-O(n^{-A})\),
the rows in \eqref{eq:active-tests} satisfy
\begin{equation}
 \max_{i\in E}\|v_i\|_\infty\le C\sqrt{N/n},\qquad
 \max_{i\in E}\sum_l v_{il}^4\le C/n .
 \label{eq:active-rows}
\end{equation}
The same deletion argument controls \(1/|\widehat b_J|\) in
\eqref{eq:active-target-tests}. Specifically, for
\(\mathcal B=\{c_0I_p\preceq K\preceq C_0I_p,\ |E|\ge a_0n\}\)
we show that
\begin{equation}
 \Pp_\beta\{\mathcal B,\ |\widehat b_J|\le u\}\le Cu \qquad (u>0).
 \label{eq:active-small}
\end{equation}

\emph{Scores after column deletion.}
Write \(r^{[-i]}(y)\) for the residual at response \(y\) with
column \(i\) deleted and let
\[
 Q_i(x)=X_i^\top r^{[-i]}(Y+(x-\beta_i)X_i).
\]
By the KKT conditions, \(i\in E\) if and only if
\(|Q_i(\beta_i)|>\lambda\). At \(x=\beta_i-\widehat b_i\), the
Lasso solution for the reduced design equals the restriction
of the original solution to the remaining coordinates, so
\(Q_i(\beta_i-\widehat b_i)=z_i\).

Conditioning on \(X\) and the projection of \(Y\) onto
\(\col(X_{-i})\) fixes the Lasso solution for design \(X_{-i}\)
and response \(Y\). Under this conditioning \(Q_i(\beta_i)\)
is Gaussian with variance
\(\sigma^2\|(I_n-P_{-i})X_i\|^2\ge\sigma^2s_{\min}(X)^2\),
where \(P_{-i}\) projects onto \(\col(X_{-i})\) and \(s_{\min}\)
denotes the smallest singular value. Bounding the Gaussian density
by its maximum gives
\begin{equation}
 \Pp_\beta\{\bigl||Q_i(\beta_i)|-\lambda\bigr|\le u\mid X\}
 \le Cu/s_{\min}(X),\qquad u>0 .
 \label{eq:active-deleted}
\end{equation}

To relate this probability bound to small coefficients, we use
Lasso duality. The reduced residual map acts as the identity
on \(\col(X_{-i})^\perp\) and as a monotone nonexpansive projection
on \(\col(X_{-i})\), so on the spectral event we have, for \(x\ne x'\),
\[
 c_0\le\|(I_n-P_{-i})X_i\|^2
 \le\frac{Q_i(x)-Q_i(x')}{x-x'}\le\|X_i\|^2\le C_0.
\]
For \(i\in E\), the upper slope bound implies
\(0<|Q_i(\beta_i)|-\lambda\le C_0|\widehat b_i|\). On designs
satisfying the spectral bounds, uniform sampling and
\eqref{eq:active-deleted} therefore give
\[
 \Pp_\beta\{\mathcal B,\ |\widehat b_J|\le u\mid X\}
 \le\frac{1}{a_0n}\sum_{i=1}^p
 \Pp_\beta\{0<|Q_i(\beta_i)|-\lambda\le C_0u\mid X\}\le Cu ,
\]
which proves \eqref{eq:active-small}.

\emph{A deterministic grid for the reduced problem.}
Given \(X_{-i},\varepsilon\), \(Q_i(0)\) is centered Gaussian of
variance at most \(\|Y-X_i\beta_i\|^2/n\), uniformly bounded outside
an exponentially rare event by the signal norm bound.
The lower slope bound gives \(c_0|\beta_i-\widehat b_i|\le\lambda+|Q_i(0)|\).
Thus with probability \(1-O(n^{-A})\), \(\max_i|\beta_i-\widehat b_i|
\le C_3\sqrt N\), including the inactive bound of Step~8.

By \eqref{eq:active-deleted} and a union bound on the spectral event,
\(\min_i\bigl||Q_i(\beta_i)|-\lambda\bigr|\ge n^{-A-3}\)
except with probability \(O(n^{-A-2})\). Thus inactive slacks and
active magnitudes are at least \(cn^{-A-3}\) by the upper slope bound.
For block inversion we need the reduced support at the random
\(x=\beta_i-\widehat b_i\). At this \(x\), reduced coefficients and
scores coincide with their full counterparts. They are uniformly
Lipschitz in \(x\) by nonexpansiveness of fitted values and residuals
and the spectral bounds. Hence on a deterministic grid of mesh
\(n^{-A-4}\) in \([-C_3\sqrt N,C_3\sqrt N]\), the nearest point
preserves the reduced support \(E\setminus\{i\}\) for all \(i\in E\).

\emph{Conditional law of the deleted column.}
At each deterministic grid point \(x\), conditioning on \(X_{-i}\)
and \(U=\varepsilon+xX_i\) fixes the active set \(B\) for the
reduced design and response \(X_{-i}\beta_{-i}+U\). Including
only nonempty blocks, write
\[
 L=\begin{pmatrix}
 -K_B^{-1}X_B^\top\\ -X_{-(B\cup\{i\})}^\top(I_n-P_B)
 \end{pmatrix},\qquad
 X_i\mid X_{-i},U\sim N\left(\frac{xU}{n\sigma^2+x^2},
                            \frac{\sigma^2I_n}{n\sigma^2+x^2}\right).
\]
Under the spectral bounds on \(X_{-i}\) and \(\|U\|\le C\sqrt n\),
\(\|L\|_{\op}\le C\), so \(LX_i\) has conditional mean of norm
\(O(\sqrt{N/n})\) and covariance bounded by \(CI_{p-1}/n\).
Summing fourth central moments gives conditional expectation
\(O(n^{-1/4})\) for \(\|LX_i\|_4\). Gaussian concentration for this
\(1\)-Lipschitz norm and coordinatewise tails give
\(\|LX_i\|_4\le C_Mn^{-1/4}\), \(\|LX_i\|_\infty\le C_M\sqrt{N/n}\)
except with conditional probability \(O(n^{-M})\) for any fixed \(M>0\).
Integrate and sum over the polynomially many grid points and columns
before imposing the full spectral bounds and \(\|\varepsilon\|\le C\sqrt n\),
which ensure these conditions on \(X_{-i},U\) throughout the grid.
For \(i\in E\) the nearest point has \(B=E\setminus\{i\}\), so block
inversion gives
\[
 \begin{pmatrix}(K_E^{-1})_{B,i}\\ -H_{i,I}^\top\end{pmatrix}
 =(K_E^{-1})_{ii}LX_i,\qquad
 (K_E^{-1})_{ii}=\|(I_n-P_B)X_i\|^{-2}\le c_0^{-1}.
\]
The left-hand side is \(v_i\) with its zero entry removed, proving
\eqref{eq:active-rows}.

\proofstep{10}{The contribution of exceptional designs and responses}
We need a polynomial moment bound to discard rare events in Step~13.
Use the radius
\[
 r_{\rm in}=\min\left\{1,\frac{\min_{i\le p}\bigl||Q_i(\beta_i)|-\lambda\bigr|}
                             {2\|X\|_{\op}}\right\}.
\]
Since each score is \(\|X\|_{\op}\)-Lipschitz in \(Y\), the
active set is constant on this ball, and continuity of the Lasso
coefficients ensures that their signs are constant as well.
A union bound using \eqref{eq:active-deleted} gives
\[
 \Pp_\beta\{r_{\rm in}\le u\mid X\}\le Cnu\|X\|_{\op}/s_{\min}(X)
 \qquad (0<u<1).
\]

The second projection bound in Step~1 with \(s_{\min}(X_E)\ge s_{\min}(X)\) and
\(\log(Cn/r_{\rm in})\le C'nr_{\rm in}^{-1/5}\) gives
\[
 R_\alpha r_{\rm in}^{3/5}
 \le C\sqrt n (1+s_{\min}(X)^{-1})^2(1+\|X\|_{\op})(1+\|Y\|+n)^{3/2}.
\]
In every fixed \(L^q\), \(q\ge1\), the norms of \(s_{\min}(X)^{-1}\),
\(\|X\|_{\F}\) and \(\|Y\|\) are \(O(\sqrt n)\). For the first,
apply the trace bound in Step~1 with \(l=p\le\kappa_+n\), so all
fixed moments of \(n/\chi^2_{n-p+1}\) are eventually bounded.
Thus the right side is \(O(n^{7/2})\) in \(L^{12}\). Integrating
the strip bound gives
\(\E_\beta r_{\rm in}^{-9/10}\le 1+Cn\E[\|X\|_{\op}/s_{\min}(X)]=O(n^2)\).
H\"older's inequality now gives
\begin{equation}
 \E_\beta R_\alpha^{4/3}
 \le \|R_\alpha r_{\rm in}^{3/5}\|_{L^{12}}^{4/3}
     (\E_\beta r_{\rm in}^{-9/10})^{8/9}
 \le Cn^{14/3+16/9}\le Cn^7.
 \label{eq:active-moment}
\end{equation}

\proofstep{11}{A common event for the length bounds}
Let \(\mathcal A\) be the intersection of \(\{|E|\ge a_0n\}\),
the events in \eqref{eq:active-design}, \eqref{eq:active-slack},
\eqref{eq:active-submatrix} and \eqref{eq:active-rows},
the event that \(\beta\) satisfies \eqref{eq:active-tests},
and the event defined by the inequalities
\[
 \|W\|\le C\sqrt n,\qquad
 \|FW\|_\infty+\|X^\top\varepsilon\|_\infty+
 \|K^{-1}X^\top\varepsilon\|_\infty\le C\sqrt N .
\]
Thus \(\Pp_\beta(\mathcal A^c)=O(n^{-A})\) under the joint law,
by Gaussian tails for the \(W\) terms given the data and the noise
scores given \(X\). Neither \(L_\beta>\alpha/2\) nor
\eqref{eq:active-target-tests} at \(\beta\) is required, since their
failure bounds need not vanish.

On \(\mathcal A\), we have \(\|y\|+\|Z\|\le C\sqrt n\). Applying
the affine formula for \(\nu\) with the norm bound on \(\beta\)
and the bound on \(b\) from Step~6 gives
\begin{equation}
 \sum_i(d_i^\beta)^2\le C n,\qquad
 \sum_i d_i^2\le C n\quad\text{whenever }L_b>\alpha/2.
 \label{eq:active-energy}
\end{equation}
Since \(X^\top Y=K\widehat b+z\), we have
\[
 d(\nu^\beta-y)=q^\beta-Dy+\sigma FW
 =(-X_E^\top\varepsilon,-(K^{-1}X^\top\varepsilon)_I)+\sigma FW .
\]
The noise bounds thus imply
\(\max_i d_i^\beta\le C\sqrt N\),
\(\max_{i\in I}|\nu_i^\beta|\le C\sqrt N\) and
\(s_i\nu_i^\beta\ge-C_*\sqrt N\) for all \(i\in E\).
Thus \(C_*\) in \eqref{eq:active-wide-bias} depends only on
\(A,\sigma,d,c_0,C_0\).

\emph{Bias from inactive coordinates.}
Fix \(W\) on \(\mathcal A\), and any \(b\) satisfying \(L_b>\alpha/2\)
and \eqref{eq:active-tests}. Put \(T_1=\{i\in I:R\le d_i<N^2\}\)
and \(T_2=\{i\in I:d_i\ge N^2\}\). Apply the triangle inequality to the last test at \(b\) and
\(\beta\), canceling the observed scores. Summing over both endpoints
and using Step~3 gives
\[
 n^{-1/20}|T_1|+c|T_2|
 \le\sum_{\pm}\sum_{i\in I}\E_\nu\psi(\lambda\pm z_i)
 \le4 C_A\sqrt{nN}+Cn^{-2}
\]
by \eqref{eq:active-detect}. By \eqref{eq:active-kernel} and \eqref{eq:active-energy},
\(\|B_{T_1}\|\le C N^2\sqrt{|T_1|}\) and \(\|B_{T_2}\|\le C\sqrt n\).
Applying
\eqref{eq:active-submatrix} separately to the two sets yields,
for every \(S\subseteq E\),
\begin{equation}
 \begin{aligned}
 \|H_{S,I}B_I\|
 &\le Cn^{-2}+CN^2\sqrt{|T_1|(|S|+|T_1|)N/n}
                    +C\sqrt{(|S|+|T_2|)N}\\
 &\le C\{\sqrt{N|S|}+n^{1/4}N^{3/4}\}.
 \end{aligned}
 \label{eq:active-inactive-bias}
\end{equation}
For \(i\in I\setminus(T_1\cup T_2)\), we have \(d_i<R\) and
hence \(|B_i|\le Cn^{-3}\) by \eqref{eq:active-kernel}, so
the operator norm bound on \(H\) gives the \(Cn^{-2}\) term.
In the second inequality, substituting the bound on
\(|T_1|\) reduces the contribution from \(T_1\) to
\(O(n^{-9/40}N^{11/4}\sqrt{|S|}+n^{1/20}N^3)\).

\proofstep{12}{Distances of candidate means from the active half-lines}
For the same \(W,b\), put \(S=\{i\in E:d_i\ge R\}\) and
\(D_i=d_i^2+\widehat b_i^2\). On \(S\),
\(|\nu_i-\widehat b_i|=d_i-1+|\widehat b_i|\), so
\(d(\nu_i-\widehat b_i)=-e_i+\sigma(FW)_i\) gives \(e_i^2\ge cD_i\).
Substituting \(K^{-1}z=\beta-\widehat b+K^{-1}X^\top\varepsilon\)
into \(\xi_i\) in the first test of \eqref{eq:active-tests} yields
\[
 cD_i\le e_i^2\le C(N+|b_i-\beta_i|+|\widehat b_i|).
\]
Since \(d_i\ge D_0N\), \(N+\sqrt{D_i}=o(D_i)\) uniformly on \(S\).
On the other hand, \(\widehat\nu\) is common to \(b,\beta\). Substituting
\(\nu-\nu^\beta=-(\zeta-\zeta^\beta+B-B^\beta)\) off the diagonal in
\eqref{eq:active-linear} gives
\[
 b_i-\beta_i=d(K_E^{-1})_{ii}(\nu_i-\nu_i^\beta)
        -d v_i^\top(\zeta-\zeta^\beta+B-B^\beta).
\]
The diagonal term is \(O(\sqrt{D_i}+\sqrt N)=o(D_i)\).
By \eqref{eq:active-rows} and \eqref{eq:active-energy},
\(\sum_jv_{ij}^2d_j\le\|v_i\|_4^2\|(d_j)_j\|_2\le C\)
and \(N^3\|v_i\|_\infty=o(1)\), also at \(\beta\).
The row tests thus bound \(|v_i^\top(\zeta-\zeta^\beta)|\) by \(CN^{3/2}\).
Absorbing the lower order terms yields
\(D_i\le C(N^{3/2}+|v_i^\top(B-B^\beta)|)\).

For the active block of the matrix with rows \(v_i^\top\), we
use its bounded operator norm together with the estimates
\(\|B^\beta\|\le C n^{-5/2}\) and
\(\|B_E\|\le C(N\sum_{i\in S}d_i^2)^{1/2}+Cn^{-5/2}\) from
\eqref{eq:active-kernel}. Using \eqref{eq:active-inactive-bias}
for the inactive block, we compare the two bounds and take
norms over \(S\) to obtain
\[
 \left(\sum_{i\in S}d_i^4\right)^{1/2}
 \le C\left\{N^{3/2}\sqrt{|S|}
      +\left(N\sum_{i\in S}d_i^2\right)^{1/2}+n^{1/4}N^{3/4}\right\}.
\]
Since \(d_i\ge D_0N\) on \(S\), the first two terms are together
at most \(CN^{-1/2}\) times the left-hand side. Absorbing them gives
\begin{equation}
 \sum_{i\in S}d_i^4\le C\sqrt n N^{3/2}.
 \label{eq:active-large}
\end{equation}

\proofstep{13}{Length bound after averaging over the auxiliary noise}
Fix the auxiliary noise and sum over \(i\in E\setminus J\). Put
\[
 M_\beta=\left|\sum_i |g_i|\Psi(|\widehat b_i|)\right|
          +\left|\sum_i g_i(\widetilde\nu_i-
                              \E_{\nu^\beta}\widetilde\nu_i)\right|.
\]
On \(\mathcal A\), consider any \(b\) satisfying \(L_b>\alpha/2\),
\eqref{eq:active-tests} and \eqref{eq:active-target-tests}.
Since \(g_i=v_{Ji}\) for \(i\in E\setminus J\), the
Cauchy--Schwarz argument in Step~12 gives
\(\sum_i g_i^2d_i\le C\). The third inequality in
\eqref{eq:active-target-tests} then yields
\(\sum_i |g_i|\E_\nu\Psi(|\widehat b_i|)\le M_\beta+CN^{3/4}\).
Using \(\E_\nu\Psi(|\widehat b_i|)\ge0\) and
\eqref{eq:active-wide-bias}, we obtain
\(\sum_{i:d_i<R}|g_i\widetilde B_i|\le C(M_\beta+N^{3/4})\),
since \(n^{-3}\|g\|_1=O(n^{-5/2})\).
For \(d_i\ge R\), we combine \(|\widetilde B_i|\le Cd_i\)
with \eqref{eq:active-rows} and \eqref{eq:active-large} to obtain
\[
 \sum_{i\in S\setminus J}|g_i\widetilde B_i|
 \le C\sqrt{N/n}\sum_{i\in S}d_i^4/R^3\le C/N .
\]
At \(\beta\), Step~11 ensures that the first bound in
\eqref{eq:active-wide-bias} applies throughout, giving
\(\sum_i|g_i\widetilde B_i^\beta|\le Cn^{-3}\|g\|_1\).

To compare the two targets, we evaluate the second identity in
\eqref{eq:active-linear} at \(b\) and \(\beta\) and subtract,
obtaining
\[
 \begin{aligned}
 \frac{g^\top a-\theta}{d}
 &=g_J(\nu_J-\nu_J^\beta)+\sum_i g_i(\widetilde B_i^\beta-\widetilde B_i)\\
 &\quad+\sum_i g_i(\E_\nu\widetilde\nu_i-\E_{\nu^\beta}\widetilde\nu_i).
 \end{aligned}
\]
The first inequality in \eqref{eq:active-target-tests} and
\(|\nu_J^\beta-\widehat b_J|\le C\sqrt N\) give
\(|\nu_J-\nu_J^\beta|\le C(\sqrt N+|\widehat b_J|^{-1})\).
In the last sum we subtract \(\widetilde\nu_i\) from both
expectations, so the second inequality in
\eqref{eq:active-target-tests} bounds its absolute value by
\(CN^{3/4}+M_\beta\). Combining the three bounds, we obtain
\begin{equation}
 |g^\top a-\theta|
 \le C\{N^{3/4}+M_\beta+|\widehat b_J|^{-1}\}.
 \label{eq:active-distance}
\end{equation}

To use conditional independence, we enlarge
\(\mathcal A\) to an event measurable with respect to
\(\mathcal S^0,s_E,Z\). We retain only \(\mathcal B\),
\eqref{eq:active-rows}, the bound \(\sum_{i=1}^p(d_i^\beta)^2\le Cn\)
and the lower bound on \(s_i\nu_i^\beta\)
in Step~11. On this larger event, conditional independence and
\eqref{eq:active-wide-var} bound the conditional variance of
each sum in \(M_\beta\) by
\(C N^{3/2}\sum_i g_i^2d_i^\beta\le C'N^{3/2}\).
By \eqref{eq:active-wide-bias} the first sum has conditional
mean at most \(Cn^{-3}\|g\|_1\) in absolute value, while the
second is conditionally centered. It follows that
\(\E_\beta[\ind_{\mathcal A}M_\beta]\le C N^{3/4}\).

Let \(\mathcal A_0=\{\Pp_W(\mathcal A)>1/2\}\), integrating over
\(W\) alone at fixed \(X,Y,J\). Then
\(\Pp_\beta(\mathcal A_0^c)\le 2\Pp_\beta(\mathcal A^c)=O(n^{-A})\).
On \(\mathcal A_0\subseteq\mathcal B\), every accepted candidate passes
jointly with \(\mathcal A\) with probability at least
\(\pi_b+\Pp_W(\mathcal A)-1>1/4\). Integrate \eqref{eq:active-distance}
on this intersection using that the target difference is fixed.
Using \(|g^\top a|\le C\sqrt n\) from Step~6, taking the closed
convex hull and allowing for the fallback \(\{0\}\) gives
\[
 \sup_{u\in C_n^\circ}|u-\theta|
 \le C\{N^{3/4}+\E_W[\ind_{\mathcal A}M_\beta]+|\theta|
             +\min(\sqrt n,|\widehat b_J|^{-1})\}.
\]
On \(\mathcal B\), \(\E_J\theta^2\le\|X\beta\|^2/(|E|c_0)\le C\).
Thus Fubini, Markov and \eqref{eq:active-small} give the asserted
probability bound. Twice this radius bounds the length.
By \eqref{eq:active-small} the last term contributes at most
\(C+C\int_1^{\sqrt n}u^{-1}\dd u=O(\log n)\) in expectation on
\(\mathcal A_0\). On \(\mathcal A_0^c\), H\"older's inequality
and \eqref{eq:active-moment} yield
\[
 \E_\beta[\ind_{\mathcal A_0^c}\operatorname{Leb}(C_n^\circ)]
 \le 2(\E_\beta R_\alpha^{4/3})^{3/4}
        \Pp_\beta(\mathcal A_0^c)^{1/4}
 =O(n^{21/4-A/4})=o(1).
\]
The last equality uses \(A=32\). This proves \eqref{eq:active-rates}.
\hfill\(\square\)
\FloatBarrier
\Needspace{12\baselineskip}
\section*{Funding}
This work was supported by JSPS KAKENHI Grant Number JP25K23133.
\section*{Statement on AI use}
OpenAI's ChatGPT assisted in reviewing and revising the manuscript
and numerical code and in developing and checking mathematical
arguments, including the estimator in
Corollary~\ref{cor:coverage-fraction}, the proofs of Theorems~\ref{thm:signs}
and~\ref{thm:conservative}, the construction and proof in
Theorem~\ref{thm:active-only}, and the proofs of
Theorem~\ref{thm:sharp-length}, Corollary~\ref{cor:relative-length}
and Proposition~\ref{prop:poisson-length-bound}.
\Needspace{6\baselineskip}
\bibliographystyle{alpha}
\bibliography{references}

@article{BBB13,
  author  = {Berk, Richard and Brown, Lawrence and Buja, Andreas and Zhang, Kai and Zhao, Linda},
  title   = {Valid post-selection inference},
  journal = {The Annals of Statistics},
  volume  = {41},
  number  = {2},
  pages   = {802--837},
  year    = {2013},
  doi     = {10.1214/12-AOS1077}
}

@article{BM11,
  author  = {Bayati, Mohsen and Montanari, Andrea},
  title   = {The dynamics of message passing on dense graphs, with applications to compressed sensing},
  journal = {IEEE Transactions on Information Theory},
  volume  = {57},
  number  = {2},
  pages   = {764--785},
  year    = {2011},
  doi     = {10.1109/TIT.2010.2094817}
}

@article{BM12,
  author        = {Bayati, Mohsen and Montanari, Andrea},
  title         = {The {LASSO} risk for {G}aussian matrices},
  journal       = {IEEE Transactions on Information Theory},
  volume        = {58},
  number        = {4},
  pages         = {1997--2017},
  year          = {2012},
  note          = {Corrected author version: arXiv:1008.2581v3 (2015)},
  doi           = {10.1109/TIT.2011.2174612},
  archivePrefix = {arXiv},
  eprint        = {1008.2581},
  url           = {https://arxiv.org/abs/1008.2581v3}
}

@article{BZ21stein,
  author  = {Bellec, Pierre C. and Zhang, Cun-Hui},
  title   = {Second-order {Stein}: {SURE} for {SURE} and other applications in high-dimensional inference},
  journal = {The Annals of Statistics},
  volume  = {49},
  number  = {4},
  pages   = {1864--1903},
  year    = {2021},
  doi     = {10.1214/20-AOS2005}
}

@article{CMW23,
  author  = {Celentano, Michael and Montanari, Andrea and Wei, Yuting},
  title   = {The {L}asso with general {G}aussian designs with applications to hypothesis testing},
  journal = {The Annals of Statistics},
  volume  = {51},
  number  = {5},
  pages   = {2194--2220},
  year    = {2023},
  doi     = {10.1214/23-AOS2327}
}

@misc{FST14,
  author        = {Fithian, William and Sun, Dennis L. and Taylor, Jonathan},
  title         = {Optimal inference after model selection},
  year          = {2014},
  note          = {arXiv:1410.2597v4, revised 2017},
  doi           = {10.48550/arXiv.1410.2597},
  archivePrefix = {arXiv},
  eprint        = {1410.2597},
  primaryClass  = {math.ST},
  url           = {https://arxiv.org/abs/1410.2597v4}
}

@article{GZ00,
  author  = {Guionnet, Alice and Zeitouni, Ofer},
  title   = {Concentration of the spectral measure for large matrices},
  journal = {Electronic Communications in Probability},
  volume  = {5},
  pages   = {119--136},
  year    = {2000},
  doi     = {10.1214/ECP.v5-1026}
}

@article{HS23,
  author  = {Han, Qiyang and Shen, Yandi},
  title   = {Universality of regularized regression estimators in high dimensions},
  journal = {The Annals of Statistics},
  volume  = {51},
  number  = {4},
  pages   = {1799--1823},
  year    = {2023},
  doi     = {10.1214/23-AOS2309}
}

@article{HugSchneider19,
  author  = {Hug, Daniel and Schneider, Rolf},
  title   = {{Poisson} hyperplane processes and approximation of convex bodies},
  journal = {Mathematika},
  volume  = {66},
  number  = {3},
  pages   = {713--732},
  year    = {2020},
  doi     = {10.1112/mtk.12040}
}

@book{HugSchneider24,
  author    = {Hug, Daniel and Schneider, Rolf},
  title     = {Poisson Hyperplane Tessellations},
  series    = {Springer Monographs in Mathematics},
  publisher = {Springer},
  address   = {Cham},
  year      = {2024},
  doi       = {10.1007/978-3-031-54104-9}
}

@article{KL21,
  author  = {Kivaranovic, Danijel and Leeb, Hannes},
  title   = {On the length of post-model-selection confidence intervals conditional on polyhedral constraints},
  journal = {Journal of the American Statistical Association},
  volume  = {116},
  number  = {534},
  pages   = {845--857},
  year    = {2021},
  doi     = {10.1080/01621459.2020.1732989}
}

@article{KL24,
  author  = {Kivaranovic, Danijel and Leeb, Hannes},
  title   = {A (tight) upper bound for the length of confidence intervals with conditional coverage},
  journal = {Electronic Journal of Statistics},
  volume  = {18},
  number  = {1},
  pages   = {1677--1701},
  year    = {2024},
  doi     = {10.1214/24-EJS2232}
}

@misc{MB26,
  author        = {Manikantan, Sudarshan and Bhattacharjee, Abhishek},
  title         = {Adaptive Random Matrices in {Gaussian} Bandits: Spectral Universality and Selection-Induced Outliers},
  year          = {2026},
  note          = {arXiv:2609.30321},
  doi           = {10.48550/arXiv.2609.30321},
  archivePrefix = {arXiv},
  eprint        = {2609.30321},
  primaryClass  = {stat.ML},
  url           = {https://arxiv.org/abs/2609.30321}
}

@book{LP18,
  author    = {Last, G{\"u}nter and Penrose, Mathew},
  title     = {Lectures on the {Poisson} Process},
  series    = {Institute of Mathematical Statistics Textbooks},
  volume    = {7},
  publisher = {Cambridge University Press},
  year      = {2018},
  isbn      = {9781107088016},
  doi       = {10.1017/9781316104477}
}

@article{LSST16,
  author  = {Lee, Jason D. and Sun, Dennis L. and Sun, Yuekai and Taylor, Jonathan E.},
  title   = {Exact post-selection inference, with application to the {L}asso},
  journal = {The Annals of Statistics},
  volume  = {44},
  number  = {3},
  pages   = {907--927},
  year    = {2016},
  doi     = {10.1214/15-AOS1371}
}

@article{LTTT14,
  author  = {Lockhart, Richard and Taylor, Jonathan and Tibshirani, Ryan J. and Tibshirani, Robert},
  title   = {A significance test for the lasso},
  journal = {The Annals of Statistics},
  volume  = {42},
  number  = {2},
  pages   = {413--468},
  year    = {2014},
  doi     = {10.1214/13-AOS1175}
}

@article{MM21,
  author  = {Miolane, L{\'e}o and Montanari, Andrea},
  title   = {The distribution of the {L}asso: Uniform control over sparse balls and adaptive parameter tuning},
  journal = {The Annals of Statistics},
  volume  = {49},
  number  = {4},
  pages   = {2313--2335},
  year    = {2021},
  doi     = {10.1214/20-AOS2038}
}

@article{MP67,
  author  = {Marchenko, V. A. and Pastur, L. A.},
  title   = {Distribution of eigenvalues for some sets of random matrices},
  journal = {Mathematics of the USSR-Sbornik},
  volume  = {1},
  number  = {4},
  pages   = {457--483},
  year    = {1967},
  doi     = {10.1070/SM1967v001n04ABEH001994}
}

@article{SBC17,
  author  = {Su, Weijie and Bogdan, Ma{\l}gorzata and Cand{\`e}s, Emmanuel},
  title   = {False discoveries occur early on the {L}asso path},
  journal = {The Annals of Statistics},
  volume  = {45},
  number  = {5},
  pages   = {2133--2150},
  year    = {2017},
  doi     = {10.1214/16-AOS1521}
}

@article{TT12df,
  author  = {Tibshirani, Ryan J. and Taylor, Jonathan},
  title   = {Degrees of freedom in lasso problems},
  journal = {The Annals of Statistics},
  volume  = {40},
  number  = {2},
  pages   = {1198--1232},
  year    = {2012},
  doi     = {10.1214/12-AOS1003}
}

@article{Tib13,
  author  = {Tibshirani, Ryan J.},
  title   = {The lasso problem and uniqueness},
  journal = {Electronic Journal of Statistics},
  volume  = {7},
  pages   = {1456--1490},
  year    = {2013},
  doi     = {10.1214/13-EJS815}
}

@article{WPY15,
  author  = {Wang, Jie and Wonka, Peter and Ye, Jieping},
  title   = {{Lasso} Screening Rules via Dual Polytope Projection},
  journal = {Journal of Machine Learning Research},
  volume  = {16},
  number  = {32},
  pages   = {1063--1101},
  year    = {2015},
  url     = {https://jmlr.org/papers/v16/wang15a.html}
}

@misc{vH16,
  author = {van Handel, Ramon},
  title  = {{Probability in High Dimension}},
  year   = {2016},
  note   = {APC 550 Lecture Notes, Princeton University, version of December 21, 2016},
  url    = {https://web.math.princeton.edu/~rvan/APC550.pdf}
}

@article{TT18,
  author  = {Tian, Xiaoying and Taylor, Jonathan},
  title   = {Selective inference with a randomized response},
  journal = {The Annals of Statistics},
  volume  = {46},
  number  = {2},
  pages   = {679--710},
  year    = {2018},
  doi     = {10.1214/17-AOS1564}
}

@misc{LMT18,
  author        = {Liu, Keli and Markovic, Jelena and Tibshirani, Robert},
  title         = {More powerful post-selection inference, with application to the {L}asso},
  year          = {2018},
  note          = {arXiv:1801.09037},
  archivePrefix = {arXiv},
  eprint        = {1801.09037},
  url           = {https://arxiv.org/abs/1801.09037}
}

@article{PFT24,
  author  = {Panigrahi, Snigdha and Fry, Kevin and Taylor, Jonathan},
  title   = {Exact selective inference with randomization},
  journal = {Biometrika},
  volume  = {111},
  number  = {4},
  pages   = {1109--1127},
  year    = {2024},
  doi     = {10.1093/biomet/asae019}
}

@misc{DOW25,
  author        = {Dzemski, Andreas and Okui, Ryo and Wang, Wenjie},
  title         = {Location characteristics of conditional selective confidence intervals via polyhedral methods},
  year          = {2025},
  note          = {arXiv:2502.20917. Forthcoming in \emph{Statistical Science}},
  archivePrefix = {arXiv},
  eprint        = {2502.20917},
  url           = {https://arxiv.org/abs/2502.20917}
}

@article{HL20,
  author  = {Hu, Hong and Lu, Yue M.},
  title   = {The limiting {P}oisson law of massive {MIMO} detection with box relaxation},
  journal = {IEEE Journal on Selected Areas in Information Theory},
  volume  = {1},
  number  = {3},
  pages   = {695--704},
  year    = {2020},
  doi     = {10.1109/JSAIT.2020.3039964}
}

@article{CL09,
  author  = {Chatterjee, Sourav and Ledoux, Michel},
  title   = {An observation about submatrices},
  journal = {Electronic Communications in Probability},
  volume  = {14},
  pages   = {495--500},
  year    = {2009},
  doi     = {10.1214/ECP.v14-1504}
}

@book{BS10,
  author    = {Bai, Zhidong and Silverstein, Jack W.},
  title     = {Spectral Analysis of Large Dimensional Random Matrices},
  series    = {Springer Series in Statistics},
  edition   = {Second},
  publisher = {Springer},
  address   = {New York},
  year      = {2010},
  doi       = {10.1007/978-1-4419-0661-8}
}

@article{LPRT05,
  author  = {Litvak, Alexander E. and Pajor, Alain and Rudelson, Mark and Tomczak-Jaegermann, Nicole},
  title   = {Smallest singular value of random matrices and geometry of random polytopes},
  journal = {Advances in Mathematics},
  volume  = {195},
  number  = {2},
  pages   = {491--523},
  year    = {2005},
  doi     = {10.1016/j.aim.2004.08.004}
}

@article{Tib96,
  author  = {Tibshirani, Robert},
  title   = {Regression shrinkage and selection via the lasso},
  journal = {Journal of the Royal Statistical Society. Series B},
  volume  = {58},
  number  = {1},
  pages   = {267--288},
  year    = {1996},
  doi     = {10.1111/j.2517-6161.1996.tb02080.x}
}

@article{BY05,
  author  = {Benjamini, Yoav and Yekutieli, Daniel},
  title   = {False discovery rate-adjusted multiple confidence intervals for selected parameters},
  journal = {Journal of the American Statistical Association},
  volume  = {100},
  number  = {469},
  pages   = {71--81},
  year    = {2005},
  doi     = {10.1198/016214504000001907}
}

@article{LP05,
  author  = {Leeb, Hannes and P{\"o}tscher, Benedikt M.},
  title   = {Model selection and inference: facts and fiction},
  journal = {Econometric Theory},
  volume  = {21},
  number  = {1},
  pages   = {21--59},
  year    = {2005},
  doi     = {10.1017/S0266466605050036}
}

@article{TTLT16,
  author  = {Tibshirani, Ryan J. and Taylor, Jonathan and Lockhart, Richard and Tibshirani, Robert},
  title   = {Exact post-selection inference for sequential regression procedures},
  journal = {Journal of the American Statistical Association},
  volume  = {111},
  number  = {514},
  pages   = {600--620},
  year    = {2016},
  doi     = {10.1080/01621459.2015.1108848}
}

@article{ZZ14,
  author  = {Zhang, Cun-Hui and Zhang, Stephanie S.},
  title   = {Confidence intervals for low dimensional parameters in high dimensional linear models},
  journal = {Journal of the Royal Statistical Society. Series B},
  volume  = {76},
  number  = {1},
  pages   = {217--242},
  year    = {2014},
  doi     = {10.1111/rssb.12026}
}

@article{vdGBRD14,
  author  = {van de Geer, Sara and B{\"u}hlmann, Peter and Ritov, Ya'acov and Dezeure, Ruben},
  title   = {On asymptotically optimal confidence regions and tests for high-dimensional models},
  journal = {The Annals of Statistics},
  volume  = {42},
  number  = {3},
  pages   = {1166--1202},
  year    = {2014},
  doi     = {10.1214/14-AOS1221}
}

@article{JM14,
  author  = {Javanmard, Adel and Montanari, Andrea},
  title   = {Confidence intervals and hypothesis testing for high-dimensional regression},
  journal = {Journal of Machine Learning Research},
  volume  = {15},
  number  = {82},
  pages   = {2869--2909},
  year    = {2014},
  url     = {https://jmlr.org/papers/v15/javanmard14a.html}
}

@article{DMM09,
  author  = {Donoho, David L. and Maleki, Arian and Montanari, Andrea},
  title   = {Message-passing algorithms for compressed sensing},
  journal = {Proceedings of the National Academy of Sciences},
  volume  = {106},
  number  = {45},
  pages   = {18914--18919},
  year    = {2009},
  doi     = {10.1073/pnas.0909892106}
}

@article{TAH18,
  author  = {Thrampoulidis, Christos and Abbasi, Ehsan and Hassibi, Babak},
  title   = {Precise error analysis of regularized {$M$}-estimators in high dimensions},
  journal = {IEEE Transactions on Information Theory},
  volume  = {64},
  number  = {8},
  pages   = {5592--5628},
  year    = {2018},
  doi     = {10.1109/TIT.2018.2840720}
}

@article{EK13,
  author  = {El Karoui, Noureddine and Bean, Derek and Bickel, Peter J. and Lim, Chinghway and Yu, Bin},
  title   = {On robust regression with high-dimensional predictors},
  journal = {Proceedings of the National Academy of Sciences},
  volume  = {110},
  number  = {36},
  pages   = {14557--14562},
  year    = {2013},
  doi     = {10.1073/pnas.1307842110}
}

@misc{EK13rig,
  author        = {El Karoui, Noureddine},
  title         = {Asymptotic behavior of unregularized and ridge-regularized high-dimensional robust regression estimators: rigorous results},
  year          = {2013},
  note          = {arXiv:1311.2445},
  archivePrefix = {arXiv},
  eprint        = {1311.2445},
  url           = {https://arxiv.org/abs/1311.2445}
}

@article{McC24,
  author  = {McCloskey, Adam},
  title   = {Hybrid confidence intervals for informative uniform asymptotic inference after model selection},
  journal = {Biometrika},
  volume  = {111},
  number  = {1},
  pages   = {109--127},
  year    = {2024},
  doi     = {10.1093/biomet/asad023}
}

@article{AKM24,
  author  = {Andrews, Isaiah and Kitagawa, Toru and McCloskey, Adam},
  title   = {Inference on winners},
  journal = {The Quarterly Journal of Economics},
  volume  = {139},
  number  = {1},
  pages   = {305--358},
  year    = {2024},
  doi     = {10.1093/qje/qjad043}
}

@article{TT15,
  author  = {Taylor, Jonathan and Tibshirani, Robert J.},
  title   = {Statistical learning and selective inference},
  journal = {Proceedings of the National Academy of Sciences},
  volume  = {112},
  number  = {25},
  pages   = {7629--7634},
  year    = {2015},
  doi     = {10.1073/pnas.1507583112}
}

@article{KKK22,
  author  = {Kuchibhotla, Arun K. and Kolassa, John E. and Kuffner, Todd A.},
  title   = {Post-selection inference},
  journal = {Annual Review of Statistics and Its Application},
  volume  = {9},
  number  = {1},
  pages   = {505--527},
  year    = {2022},
  doi     = {10.1146/annurev-statistics-100421-044639}
}

@book{LR05,
  author    = {Lehmann, E. L. and Romano, Joseph P.},
  title     = {Testing Statistical Hypotheses},
  series    = {Springer Texts in Statistics},
  edition   = {Third},
  publisher = {Springer},
  address   = {New York},
  year      = {2005},
  doi       = {10.1007/0-387-27605-X}
}

@article{PT23,
  author  = {Panigrahi, Snigdha and Taylor, Jonathan},
  title   = {Approximate selective inference via maximum likelihood},
  journal = {Journal of the American Statistical Association},
  volume  = {118},
  number  = {544},
  pages   = {2810--2820},
  year    = {2023},
  doi     = {10.1080/01621459.2022.2081575}
}

@article{Wai09,
  author  = {Wainwright, Martin J.},
  title   = {Sharp thresholds for high-dimensional and noisy sparsity recovery using {$\ell_1$}-constrained quadratic programming ({Lasso})},
  journal = {IEEE Transactions on Information Theory},
  volume  = {55},
  number  = {5},
  pages   = {2183--2202},
  year    = {2009},
  doi     = {10.1109/TIT.2009.2016018}
}

@article{LDT22,
  author  = {Le Duy, Vo Nguyen and Takeuchi, Ichiro},
  title   = {More powerful conditional selective inference for generalized lasso by parametric programming},
  journal = {Journal of Machine Learning Research},
  volume  = {23},
  number  = {300},
  pages   = {1--37},
  year    = {2022},
  url     = {https://jmlr.org/papers/v23/21-0494.html}
}

@book{SW08,
  author    = {Schneider, Rolf and Weil, Wolfgang},
  title     = {Stochastic and Integral Geometry},
  series    = {Probability and Its Applications},
  publisher = {Springer},
  address   = {Berlin},
  year      = {2008},
  doi       = {10.1007/978-3-540-78859-1}
}

@article{RY23,
  author  = {Garc{\'\i}a Rasines, Daniel and Young, G. Alastair},
  title   = {Splitting strategies for post-selection inference},
  journal = {Biometrika},
  volume  = {110},
  number  = {3},
  pages   = {597--614},
  year    = {2023},
  doi     = {10.1093/biomet/asac070}
}

@article{LDWR25,
  author  = {Leiner, James and Duan, Boyan and Wasserman, Larry and Ramdas, Aaditya},
  title   = {Data fission: splitting a single data point},
  journal = {Journal of the American Statistical Association},
  volume  = {120},
  number  = {549},
  pages   = {135--146},
  year    = {2025},
  doi     = {10.1080/01621459.2023.2270748}
}

@article{BBN18,
  author  = {Bachoc, Fran{\c c}ois and Blanchard, Gilles and Neuvial, Pierre},
  title   = {On the post selection inference constant under restricted isometry properties},
  journal = {Electronic Journal of Statistics},
  volume  = {12},
  number  = {2},
  pages   = {3736--3757},
  year    = {2018},
  doi     = {10.1214/18-EJS1490}
}

@inproceedings{LDT21,
  author    = {Le Duy, Vo Nguyen and Takeuchi, Ichiro},
  title     = {Parametric programming approach for more powerful and general {L}asso selective inference},
  editor    = {Banerjee, Arindam and Fukumizu, Kenji},
  booktitle = {Proceedings of the 24th International Conference on Artificial Intelligence and Statistics},
  series    = {Proceedings of Machine Learning Research},
  volume    = {130},
  pages     = {901--909},
  publisher = {PMLR},
  year      = {2021},
  url       = {https://proceedings.mlr.press/v130/nguyen-le-duy21a.html}
}

@article{TT17,
  author  = {Tian, Xiaoying and Taylor, Jonathan},
  title   = {Asymptotics of selective inference},
  journal = {Scandinavian Journal of Statistics},
  volume  = {44},
  number  = {2},
  pages   = {480--499},
  year    = {2017},
  doi     = {10.1111/sjos.12261}
}

@article{ZSE22,
  author  = {Zhao, Qingyuan and Small, Dylan S. and Ertefaie, Ashkan},
  title   = {Selective inference for effect modification via the lasso},
  journal = {Journal of the Royal Statistical Society. Series B},
  volume  = {84},
  number  = {2},
  pages   = {382--413},
  year    = {2022},
  doi     = {10.1111/rssb.12483}
}

@inproceedings{LiS18,
  author    = {Li, Yuanzhi and Singer, Yoram},
  title     = {The well-tempered {L}asso},
  editor    = {Dy, Jennifer and Krause, Andreas},
  booktitle = {Proceedings of the 35th International Conference on Machine Learning},
  series    = {Proceedings of Machine Learning Research},
  volume    = {80},
  pages     = {3024--3032},
  publisher = {PMLR},
  year      = {2018},
  url       = {https://proceedings.mlr.press/v80/li18f.html}
}

@misc{HT25,
  author        = {Hoff, Peter and Tokdar, Surya},
  title         = {Selective and marginal selective inference for exceptional groups},
  year          = {2025},
  note          = {arXiv:2509.13538},
  archivePrefix = {arXiv},
  eprint        = {2509.13538},
  url           = {https://arxiv.org/abs/2509.13538}
}

@misc{QBSL26,
  author        = {Qu, Bolun and Barrios, Erniel Bayhon and Siew, Eu-Gene and Lee, How Chinh},
  title         = {Inference on winners with hidden risk-taking: Stage records and reference data},
  year          = {2026},
  note          = {arXiv:2612.03263},
  archivePrefix = {arXiv},
  eprint        = {2612.03263},
  url           = {https://arxiv.org/abs/2612.03263}
}

@misc{HB25,
  author        = {Harris, Logan and Breheny, Patrick},
  title         = {A new perspective on high dimensional confidence intervals},
  year          = {2025},
  note          = {arXiv:2508.03504},
  archivePrefix = {arXiv},
  eprint        = {2508.03504},
  url           = {https://arxiv.org/abs/2508.03504}
}

@article{Pratt61,
  author  = {Pratt, John W.},
  title   = {Length of confidence intervals},
  journal = {Journal of the American Statistical Association},
  volume  = {56},
  number  = {295},
  pages   = {549--567},
  year    = {1961},
  doi     = {10.1080/01621459.1961.10480644}
}

@article{YH18,
  author  = {Yu, Chaoyu and Hoff, Peter D.},
  title   = {Adaptive multigroup confidence intervals with constant coverage},
  journal = {Biometrika},
  volume  = {105},
  number  = {2},
  pages   = {319--335},
  year    = {2018},
  doi     = {10.1093/biomet/asy009}
}

@article{WMS22,
  author  = {Woody, Spencer and {Madrid Padilla}, Oscar Hernan and Scott, James G.},
  title   = {Optimal post-selection inference for sparse signals: a nonparametric empirical {Bayes} approach},
  journal = {Biometrika},
  volume  = {109},
  number  = {1},
  pages   = {1--16},
  year    = {2022},
  doi     = {10.1093/biomet/asab014}
}

@book{Kal17,
  author    = {Kallenberg, Olav},
  title     = {Random Measures, Theory and Applications},
  series    = {Probability Theory and Stochastic Modelling},
  volume    = {77},
  publisher = {Springer},
  address   = {Cham},
  year      = {2017},
  doi       = {10.1007/978-3-319-41598-7}
}
\end{document}